\documentclass[11pt,a4paper]{amsart}
\usepackage[T1]{fontenc}
\usepackage{lmodern,amsmath,amssymb,amsthm,mathtools,mathrsfs}
\usepackage[margin=1in]{geometry}
\usepackage{microtype,xcolor,needspace}
\usepackage[colorlinks=true,linkcolor=blue!45!black,citecolor=blue!45!black,urlcolor=blue!45!black]{hyperref}
\numberwithin{equation}{section}
\newtheorem{theorem}{Theorem}[section]
\newtheorem{lemma}[theorem]{Lemma}
\newtheorem{proposition}[theorem]{Proposition}
\theoremstyle{remark}
\newtheorem{remark}[theorem]{Remark}
\newcommand{\R}{\mathbb R}
\newcommand{\dd}{\,\mathrm d}
\newcommand{\dz}{\dd x\dd v}
\newcommand{\Hc}{\mathcal H}
\newcommand{\supp}{\operatorname{supp}}
\newcommand{\poly}{\operatorname{poly}}
\newcommand{\doi}[1]{\href{https://doi.org/#1}{\nolinkurl{doi:#1}}}
\newcommand{\arxiv}[1]{\href{https://arxiv.org/abs/#1}{\nolinkurl{arXiv:#1}}}
\allowdisplaybreaks[1]
\title[Sharp nonuniqueness for Vlasov--Poisson]{Sharp nonuniqueness for the three-dimensional Vlasov--Poisson system}
\author[F.M. Huang]{Feimin Huang}
\address[F.M. Huang]{State Key Laboratory of Mathematical Sciences, Academy of Mathematics and Systems Science, Chinese Academy of Sciences, Beijing 100190, China; School of Mathematical Sciences, University of Chinese Academy of Sciences, Beijing 100049, China}
\email{fhuang@amt.ac.cn}

\author[J.P. Wu]{Jingpeng Wu}
\address[J.P. Wu]{Department of Applied Mathematics, Nanjing Forestry University, Nanjing 210000, China}
\email{jp.wu@njfu.edu.cn}

\author[H. Xiong]{Hang Xiong}
\address[H. Xiong]{School of Mathematics and Computational Science, Xiangtan University, Xiangtan 411105, China}
\email{hbear0810@amss.ac.cn}

\date{}

\begin{document}
\begin{abstract}
For the three-dimensional Vlasov--Poisson system with repulsive or attractive interaction, we consider nonnegative initial data \(f_0\in L^1\cap L^\infty(\R^6)\)
whose velocity moments satisfy
\(\bigl(\iint |v|^m f_0(x,v)\,\mathrm dx\,\mathrm dv\bigr)^{1/m}
\lesssim m^a\) as \(m\to\infty\).
For \(0\le a\le1/3\), we prove that every such datum admits at most one solution
in the natural class of finite-energy renormalized solutions.
For \(a>1/3\), we construct two distinct global energy-conserving
Lagrangian solutions with a common initial datum.
Both solutions propagate velocity moments of every order.
This negatively answers the longstanding uniqueness question for finite-energy weak
solutions.
\end{abstract}
\maketitle
\setcounter{tocdepth}{1}
\tableofcontents

\section{Introduction}\label{sec:intro}

\subsection{The system and the solution class}

The Vlasov--Poisson (VP) system describes the evolution of a
collisionless gas in its self-consistent field. The Cauchy problem reads
\begin{equation}\label{eq:vp-cauchy}
 \begin{gathered}
 \partial_t f+v\cdot\nabla_xf+E_f\cdot\nabla_vf=0,
 \qquad f|_{t=0}=f_0,\\
 \rho_f(t,x)=\int_{\R^3}f(t,x,v)\dd v,\qquad
 E_f=\gamma K*\rho_f,\qquad K(x)=\frac{x}{4\pi|x|^3}.
 \end{gathered}
\end{equation}
Here \(f(t,x,v)\ge0\) is the particle distribution at time \(t\ge0\)
on phase space \(\R^3\times\R^3\), where \(x\) denotes position and
\(v\) velocity. The convolution acts on the spatial
variable \(x\). We write \(\rho_f\) for the spatial density and \(E_f\)
for the self-consistent force field. The values \(\gamma=+1\) and \(\gamma=-1\) correspond to
repulsive Coulomb and attractive Newtonian interactions, respectively.

The velocity moments and total energy are
\begin{equation}\label{eq:moments-energy}
 M_m(f)=\iint|v|^m f\dz,\qquad
 \Hc_\gamma(f)=\frac12\bigl(M_2(f)+\gamma\|E_f\|_{L_x^2}^2\bigr),
 \qquad m\ge0.
\end{equation}

\noindent\emph{Solution class.}
A \emph{weak solution} satisfies \eqref{eq:vp-cauchy} in the sense of
distributions, with \(f_0\) included as the initial term in the weak
formulation.

A nonnegative \(f\in L^\infty(0,T;L^1(\R^6))\) is a
\emph{renormalized solution} of \eqref{eq:vp-cauchy} with datum \(f_0\) if
\begin{equation*}
 \int_0^T\!\!\iint_{\R^6}
 \beta(f)\bigl(\partial_t\varphi+v\cdot\nabla_x\varphi
       +E_f\cdot\nabla_v\varphi\bigr)\dz\dd t
 +\iint_{\R^6}\beta(f_0)\varphi(0,x,v)\dz=0
\end{equation*}
for every \(\beta\in C^1(\R)\cap L^\infty(\R)\) and every
\(\varphi\in C_c^1([0,T)\times\R^6)\).

In the finite-energy setting, we call \(f\) a \emph{Lagrangian solution}
on \([0,T]\) with datum \(f_0\) if the maximal regular flow
\((X_f,V_f)\) of \((v,E_f)\), starting from the identity at time zero,
is defined on \([0,T]\) for \(f_0\dz\)-almost every initial point and
\begin{equation*}
 f(t)\dz=(X_f(t),V_f(t))_\#(f_0\dz)
 \qquad\text{for every }t\in[0,T],
\end{equation*}
where \(\#\) denotes the pushforward of measures.

For \(T>0\), let \(\mathcal N_T(f_0)\) consist of nonnegative,
mass-preserving renormalized solutions of \eqref{eq:vp-cauchy} such that
\begin{equation}\label{eq:natural-class}
 \begin{gathered}
 f\in C([0,T];L^1(\R^6))\cap L^\infty(0,T;L^\infty(\R^6)),
 \qquad f(0)=f_0,\\
 \sup_{0\le t\le T}\bigl(M_2(f(t))+\|E_f(t)\|_{L_x^2}^2\bigr)<\infty.
 \end{gathered}
\end{equation}
Under the regularity and energy bounds in \eqref{eq:natural-class},
the weak, renormalized, and Lagrangian formulations are equivalent
for either interaction sign \cite[Theorems~2.2 and~2.3]{ACF17Lagrangian}.
We call a solution global in the natural class if it belongs to
\(\mathcal N_T(f_0)\) for every finite \(T\).

\subsection{Previous work}\label{subsec:previous-work}

The VP system has been studied extensively. We recall the results most
directly related to the present work. Global classical well-posedness for general compactly supported initial data was
established in~\cite{LP91VP,Pfa92Classical,Sch91Classical}; see  \cite{Rei07Survey} for a survey and further
references. 

Global weak existence in the
finite-energy setting goes back to Arsen'ev~\cite{Ars75Weak} for \(f_0\in L^1\cap L^{\infty}\).
Horst and Hunze~\cite{HH84Weak} subsequently obtained global weak
solutions for \(f_0\in L^1\cap L^p\), \(p\ge (12+3\sqrt{5})/11\).
For \(f_0(1+\log_+ f_0)\in L^1\), DiPerna and Lions introduced the celebrated renormalized solutions~\cite{DL88Weak}.
Furthermore, for $f_0\in L^1$, Bohun, Bouchut and
Crippa~\cite{BBC16Lagrangian} proved the global existence of
Lagrangian solutions, while Ambrosio, Colombo and
Figalli~\cite{ACF17Lagrangian} established the equivalence of the renormalized and Lagrangian formulations
under suitable integrability and continuity assumptions.
The question of uniqueness for these solutions has a long history~\cite{Hor81Open,DL88Weak,LMR08Stability,Ngu26Local}.

Uniqueness holds under suitable additional assumptions on the solutions themselves.
Robert~\cite{Rob97Uniqueness} proved uniqueness for compactly supported
weak solutions.
Loeper~\cite{Loe06Density} proved uniqueness among weak solutions with
$\|\rho_f(t)\|_{L_x^p}\lesssim 1$ for all $p\in[1,\infty]$. Miot~\cite{Mio16Uniqueness}
subsequently obtained uniqueness under the condition $\|\rho_f(t)\|_{L_x^p}\lesssim p$ for all $p\in[1,\infty]$.
Holding and Miot~\cite{HM18Orlicz} further established quantitative stability under  $\|\rho_f(t)\|_{L_x^p}\lesssim p^{\alpha}$ with $\alpha\in(0,1]$. Crippa, Inversi, Saffirio and Stefani~\cite{CISS24Yudovich} proved uniqueness for admissible Lagrangian weak solutions with finite first phase-space moments, allowing
in particular 
\(\sup_{y\in\mathbb R^3}\|\rho_f(t)\|_{L^p(B_1(y))}
\lesssim p(\log p)^2\) for large \(p\). For a survey of uniqueness criteria, see
Lafleche and Saffirio~\cite{LS24Semiclassical}.

For certain classes of initial data, these density bounds can be
established as part of the existence theory.
Lions and Perthame~\cite{LP91VP} obtained weak solutions with bounded
spatial density for nonnegative \(f_0\in L^1\cap L^\infty(\R^6)\) satisfying
\begin{equation*}
 \begin{gathered}
  M_k(f_0)<\infty\quad\text{for some }k>6,\\
  \operatorname*{ess\,sup}_{|y-x|\le Rt^2,\,|w-v|\le Rt}
  f_0(y-tv,w)
  \in L^\infty\bigl((0,T)\times\R^3_x;L^1_v\bigr)
  \quad\text{for all }R,T>0.
 \end{gathered}
\end{equation*}
Pallard~\cite{Pal12Moments} obtained the same conclusion under
\begin{equation*}
 \begin{gathered}
  M_k(f_0)<\infty\quad\text{for some }k>2,\\
  \operatorname*{ess\,sup}_{|y-x|\le Rt^{3/2},\,|w-v|\le Rt^{1/2}}
  f_0(y-tv,w)
  \in L^\infty\bigl((0,T)\times\R^3_x;L^1_v\bigr)
  \quad\text{for all }R,T>0.
 \end{gathered}
\end{equation*}
In dimensions \(d=2,3\), Miot~\cite{Mio16Uniqueness} showed that the
solutions furnished by the Lions--Perthame theory satisfy, for all $T>0$,
\begin{equation*}
 M_m(f_0)^{1/m}\lesssim m^{1/d}\quad(m\ge1)
 \quad\Longrightarrow\quad
 \sup_{0\le t\le T}\|\rho_f(t)\|_{L_x^p}\lesssim_T p
 \quad(1\le p<\infty).
\end{equation*}
For solutions furnished by the same existence theory, Holding and
Miot~\cite{HM18Orlicz} obtained an exponential Orlicz bound, which for
\(0<\alpha\le1\) reads
\begin{equation*}
 \iint e^{c|v|^{d/\alpha}} f_0\dz<\infty\quad\text{for some }c>0
 \quad\Longrightarrow\quad
 \sup_{0\le t\le T}\|\rho_f(t)\|_{L_x^p}\lesssim_T p^\alpha
 \quad(1\le p<\infty).
\end{equation*}
In dimensions \(d\ge2\), Nguyen~\cite{Ngu26Local} proved local
well-posedness in a Lagrangian class with \(E\in L^1_tC^1_x\)
for nonnegative \(f_0\in L^1(\R^{2d})\) satisfying
\begin{equation*}
 \begin{aligned}
 \operatorname*{ess\,sup}_{v\in\R^d}\langle v\rangle^m f_0(x,v)
 &\in L_x^p,\\
 \operatorname*{ess\,sup}_{v\in\R^d,\,0<|h|\le1}
 \langle v\rangle^m
 \frac{|f_0(x,v+h)-f_0(x,v)|}{|h|^\theta}
 &\in L_x^p
 \end{aligned}
\end{equation*}
for some \(p>d\), \(m>d+1\) and \(0<\theta\le1\), with
\(\langle v\rangle=(1+|v|^2)^{1/2}\).
It remains open in general how far these initial-data hypotheses can
be relaxed before the enlarged data classes contain examples of nonuniqueness.

However, examples of nonuniqueness are known in one dimension.
Majda, Majda and Zheng~\cite{MMZ94Concentrations}
constructed nonunique measure-valued solutions for the periodic
VP system, using the symmetric average of the field at
charge concentrations. Their examples include the following pair of
solutions for short times
\begin{equation*}
 \begin{gathered}
 f^1(t)=\delta_{(1/2,0)},\qquad
 f^2(t)=\frac12\sum_{\varepsilon=\pm1}
 \delta_{(1/2+\varepsilon q(t),\,\varepsilon\dot q(t))},\\
 q(t)=\frac{1-\cos t}{4},\qquad f^1(0)=f^2(0)=\delta_{(1/2,0)}.
 \end{gathered}
\end{equation*}
Subsequently, Binshati and Tudorascu~\cite{BT19Heteroclinic} obtained
analogous examples in a periodic weak formulation with the force
defined by barycentric projection.
For each \(1\le p<\infty\), Iacobelli~\cite{Iac26Forced} constructed
two distinct nonnegative weak solutions \(f_\pm\) on the line from
the same zero initial datum. Both solve the forced equation with the
same prescribed ion density \(\rho_{\mathrm i}\) and source \(S\)
and satisfy
\begin{equation*}
 \begin{gathered}
 \partial_t f_\pm+v\partial_x f_\pm+E_\pm\partial_v f_\pm=S,
 \qquad \partial_x E_\pm=\rho_{f_\pm}-\rho_{\mathrm i},\\
 f_+(0)=f_-(0)=0,\qquad
 f_\pm\in C([0,1];L^1(\R^2)),\qquad
 \rho_{f_\pm}\in L^\infty(0,1;L^p(\R)).
 \end{gathered}
\end{equation*}

The aim of this paper is to relate the growth of the initial velocity
moments to uniqueness in the natural class and to the existence of
nonunique energy-conserving Lagrangian solutions for the unforced
three-dimensional VP system.

\subsection{Main result}

\begin{theorem}
\label{thm:power-threshold}
Fix \(\gamma\in\{-1,+1\}\) and \(a\ge0\). Consider nonnegative data
\(f_0\in L^1\cap L^\infty(\R^6)\) satisfying the upper bound
\begin{equation*}
 M_m(f_0)^{1/m}\lesssim m^a\qquad(m\to\infty).
\end{equation*}
\begin{enumerate}
\item If \(0\le a\le1/3\), then for every datum satisfying this bound and every
\(T>0\), there is at most one solution in the class \(\mathcal N_T(f_0)\).
\item If \(a>1/3\), some datum satisfying this bound admits two distinct
global energy-conserving Lagrangian solutions in the natural class.
\end{enumerate}
\end{theorem}

\begin{remark}[Finite-energy nonuniqueness]\label{rem:finite-energy-nonuniqueness}
For either sign of the interaction, Theorem~\ref{thm:power-threshold} gives a
negative answer to the uniqueness question for finite-energy renormalized
solutions of the three-dimensional VP system.
The problem can be traced back at least to 1981, when Horst~\cite{Hor81Open}
identified the uniqueness of weak solutions as an open question.
DiPerna and Lions~\cite[p.~279, Remark~4]{DL88Weak} subsequently
emphasized that the question remained open even for renormalized solutions.
In the gravitational case, Lemou, M\'ehats
and Rapha\"el~\cite[Section~1.1]{LMR08Stability} posed it in the energy space. Nguyen~\cite[Section~7.3]{Ngu26Local} asked whether nonuniqueness can
occur among renormalized or regular Lagrangian solutions that satisfy
the natural energy and moment bounds and whose spatial densities fall
outside known uniqueness classes. 

For \(a>1/3\),
Theorem~\ref{thm:power-threshold} gives two distinct global solutions
\(f^1,f^2\) in the natural class with a common
initial datum \(\mathring{f}\). Each is transported by the maximal regular Lagrangian flow of its own
self-consistent field. The two solutions conserve the total energy,
\begin{equation*}
 \Hc_\gamma(f^1(t))=\Hc_\gamma(f^2(t))=\Hc_\gamma(\mathring{f})
 \qquad(t\ge0).
\end{equation*}
If the spatial densities of \(f^1\) and \(f^2\) satisfied any of the
uniqueness criteria in \cite{Loe06Density,Mio16Uniqueness,CISS24Yudovich} on an interval \([0,T]\),
the two solutions would coincide on that interval.
\end{remark}

\begin{remark}\label{rem:precise-moment-bounds}
Theorems~\ref{thm:critical-uniqueness} and~\ref{thm:finite-growth} give more precise
versions of the uniqueness and nonuniqueness statements in
Theorem~\ref{thm:power-threshold}, respectively.
For uniqueness, it suffices that \(M_{m_j}(f_0)^{1/m_j}\lesssim m_j^{1/3}\)
along some sequence \(m_j\to\infty\). For each \(1/3<a\le2/3\), the construction
gives a nonuniqueness example whose initial datum \(\mathring{f}\) has bounded
spatial density and satisfies \(M_m(\mathring{f})^{1/m}\sim m^a\).
For \(a>2/3\), the endpoint datum has \(M_m(\mathring{f})^{1/m}\sim m^{2/3}\)
and hence satisfies \(M_m(\mathring{f})^{1/m}\lesssim m^a\).
Thus the two results yield Theorem~\ref{thm:power-threshold}.
\end{remark}

\begin{remark}[The two-dimensional system]\label{rem:planar-problem}
The threshold in Theorem~\ref{thm:power-threshold} is the same for
repulsive and attractive interactions in three dimensions.
In two dimensions the sign of the interaction plays a decisive role
in uniqueness. We will discuss the planar problem in a separate paper.
\end{remark}

\subsection{Proof strategy}\label{subsec:proof-structure}

The proof of Theorem~\ref{thm:power-threshold} has two parts.
We first prove the uniqueness result (Theorem~\ref{thm:critical-uniqueness})
and then the nonuniqueness result (Theorem~\ref{thm:finite-growth}).

For uniqueness, we choose a sequence \(k_j\to\infty\) with
\(M_{k_j}(f_0)^{1/k_j}\lesssim k_j^{1/3}\).
The time-integrable field bound of Lemma~\ref{lem:moment-field-input}
controls the velocity increments, so the moment-root bound persists on
every finite time interval \([0,T]\). Set \(q_j=1+k_j/3\) and write
\(D(t)=\int |X^2(t,z)-X^1(t,z)|f_0(z)\dd z\) for the distance
between the two position flows integrated against the common datum.
Velocity interpolation (Lemma~\ref{lem:nu-interpolation}) and
Miot's second-order characteristic comparison give, respectively,
\begin{equation*}
 \begin{aligned}
 \max_{\iota=1,2}\|\rho_{f^\iota}\|_{L^\infty(0,T;L_x^{q_j})}
   &\le C_T q_j,\\
 D(t)&\le C_T q_j^2\int_0^t(t-s)D(s)^{1-3/q_j}\dd s .
 \end{aligned}
\end{equation*}
The constants are independent of \(j\). In
Section~\ref{sec:preliminaries}, a comparison on a short time interval
followed by \(q_j\to\infty\) gives \(D=0\) there. Repeating the
comparison gives equality of the two solutions throughout \([0,T]\).

For nonuniqueness, Sections~\ref{sec:reference-dynamics}--\ref{sec:comparison}
prove the finite-family criterion in Proposition~\ref{prop:nu-shooting}.
Section~\ref{sec:reference-dynamics} fixes the phases of the amplification
gates and constructs a reference trajectory with a positive margin
from the cell boundaries for each prescribed finite cell sequence.
In Section~\ref{sec:realization}, these sequences give disjoint
sets of surviving trajectories for the self-consistent flow.
A lower bound on their total phase volume lets us prescribe the packet masses
in Proposition~\ref{prop:fixed-point-retention}.

We form the second branch by translating the last packet in position.
The velocity difference at the end of a cycle train produces a spatial
dipole as the two copies of the packet drift. Its Coulomb field
perturbs the packet at the next coarser scale. Write \(G_j>1\) for the
leading gain from level \(j+1\) to level \(j\). Starting from a fixed
small positive target \(\bar\nu_1\) for the signed normalized velocity
difference averaged over the first packet, we set the targets at the
finer levels by
\begin{equation*}
 \bar\nu_j=\frac{\bar\nu_1}{\prod_{i<j}G_i}.
\end{equation*}
The linear response of the last train then determines the initial
translation at level \(J\) by \eqref{eq:nu-explicit-seed}. The transfer
errors relative to these targets are summable. This lets every packet
complete its train and gives a positive lower bound for the first
packet's signed mean velocity difference, uniform in \(J\).

The initial difference is controlled by the mass of the last packet.
At the comparison time a fixed test detects the velocity difference
of the first packet. Proposition~\ref{prop:nu-shooting} thus gives a
pair of global solutions for each \(J\) with
\begin{equation*}
 \|\mathring{f}_J^2-\mathring{f}_J^1\|_{L^1(\R^6)}\longrightarrow0,
 \qquad
 \iint \phi(f_J^2-f_J^1)(t_1^*)\dz\ge\delta_*>0 ,
\end{equation*}
where \(t_1^*>0\), \(\phi\in C_c^\infty(\R^6)\), and \(\delta_*\)
are independent of \(J\). The uniform bounds on the velocity
increments and the initial beam masses and supports yield tightness
and uniform higher moment bounds on compact time intervals.
In Subsection~\ref{subsec:limit} we extract a common diagonal
subsequence. The vanishing initial difference gives a common datum
\(\mathring{f}\), and the fixed test gap persists in the limit,
giving the two distinct solutions in Theorem~\ref{thm:finite-growth}.
The beam masses and supports give the moment growth and the joint tail
bound for \(\mathring{f}\). The uniform mass, phase density and seventh
moment bounds also give the energy convergence in
Lemma~\ref{lem:nu-interpolation}, so the two limiting solutions
conserve energy.

\subsection{Notation and conventions}\label{subsec:notation}

We denote a point in phase space by \(z=(x,v)\in\R^3\times\R^3\) and write
\(\dd z=\dd x\dd v\). Set \(L^1_k=L^1((1+|v|^k)\dd z)\).
The notation \(\|\cdot\|_p\) denotes the \(L^p(\R^3)\) norm for spatial
densities and fields and the \(L^p(\R^6)\) norm for phase-space distributions.
Unless otherwise indicated, these norms are taken at a fixed time.
We denote by \(d_{\rm BL}\) the distance between finite
measures defined by testing against functions of bounded Lipschitz norm
at most one.
For nonnegative quantities, \(A\lesssim B\) means \(A\le CB\), and
\(A\sim B\) means \(C^{-1}B\le A\le CB\) for a constant \(C\ge1\)
with the dependence specified in context.
Also, \(\log_+r=\max\{\log r,0\}\) for \(r>0\).
Unless stated otherwise, constants in the finite-family construction
are independent of the level \(j\), the cutoff \(J\), and the allowed
initial displacement of the last packet. The support bounds,
spatial-density bound, and continuity modulus in
Lemma~\ref{lem:finite-flow-continuity} are asserted for fixed \(J\)
and may depend on \(J\).

\section{Uniqueness under a subsequential moment bound}
\label{sec:preliminaries}

For uniqueness it suffices to control the velocity moments along a
single sequence of orders tending to infinity.

\begin{theorem}[Uniqueness]
\label{thm:critical-uniqueness}
Let \(\gamma\in\{-1,+1\}\) and let \(f_0\) be a nonnegative function
in \(L^1\cap L^\infty(\R^6)\). Assume that
\begin{equation}\label{eq:critical-moment-condition}
 \liminf_{m\to\infty}m^{-1/3}M_m(f_0)^{1/m}<\infty.
\end{equation}
Then for each \(T>0\), the class \(\mathcal N_T(f_0)\) contains at
most one solution.
\end{theorem}

\begin{remark}[A necessary condition for nonuniqueness]\label{rem:threshold-scope}
By Theorem~\ref{thm:critical-uniqueness}, any datum admitting two
distinct natural solutions must satisfy
\begin{equation*}
 m^{-1/3}M_m(f_0)^{1/m}\longrightarrow\infty.
\end{equation*}
Remark~\ref{rem:subsequence-uniqueness} gives an example in which the
moment roots have different growth rates along different subsequences.
\end{remark}

\subsection{Moment, density and energy bounds}

If \(g_n\ge0\) converge narrowly to \(g\) and
\(\|g_n\|_2\to\|g\|_2<\infty\), density of \(C_c^\infty\) gives
weak, hence strong, \(L^2\) convergence. For a weight \(w\ge0\)
with \(\int wg_n\to\int wg<\infty\), every subsequence admits a
further subsequence on which \(\min(wg_n,wg)\to wg\) almost everywhere.
Dominated convergence in
\(\int w|g_n-g|=\int wg_n+\int wg-2\int\min(wg_n,wg)\)
gives weighted \(L^1\) convergence of the full sequence. For
\(w=1+|v|^k\), a uniform higher velocity moment gives convergence
of the integrals by truncation.

\begin{lemma}[Velocity interpolation and energy bounds]
\label{lem:nu-interpolation}
Let $f\ge0$ belong to $L^1(\R^6)\cap L^\infty(\R^6)$.
The spatial density satisfies the following estimate with a constant
$C$ independent of $m\ge2$:
\begin{equation}\label{eq:velocity-interpolation}
 \|\rho_f\|_{1+m/3}
 \le C\|f\|_\infty^{m/(m+3)}M_m(f)^{3/(m+3)}.
\end{equation}
For every $r\in L^{6/5}(\R^3)$, the Coulomb kernel satisfies
\begin{equation}\label{eq:poisson-L2}
 \|K*r\|_2\le C\|r\|_{6/5}.
\end{equation}
If $M_2(f)<\infty$, then for either $\gamma=\pm1$ there is a
constant $C$, depending only on $M_0(f)$ and $\|f\|_\infty$, such that
\begin{equation}\label{eq:coercive}
 \Hc_\gamma(f)\ge\frac14M_2(f)-C.
\end{equation}
On sets of nonnegative densities with uniform bounds on mass, the
phase-space \(L^\infty\) norm and the seventh velocity moment,
for each fixed sign the maps \(f\mapsto E_f\in C_b(\R^3;\R^3)\) and
\(f\mapsto\Hc_\gamma(f)\) are uniformly continuous with respect to
\(d_{\rm BL}\).
\end{lemma}

\begin{proof}
\emph{Step 1. Velocity interpolation.}
For nonzero \(f\), set \(R(x)^3=\rho_f(x)/(2|B(0,1)|\|f\|_\infty)\).
The ball of radius \(R(x)\) contains at most half the local mass, so
\begin{equation*}
 \rho_f(x)R(x)^m\le2\int|v|^m f(x,v)\dd v .
\end{equation*}
Integration gives \eqref{eq:velocity-interpolation} with
\(C=\max\{2,2|B(0,1)|\}\), uniformly in \(m\).

\emph{Step 2. Field bound and energy coercivity.}
The Hardy--Littlewood--Sobolev inequality gives \eqref{eq:poisson-L2}.
To estimate the field energy, use \eqref{eq:velocity-interpolation}
with \(m=2\) and interpolate between the spatial \(L^1\) and
\(L^{5/3}\) norms:
\begin{equation*}
 \begin{aligned}
 \|E_f\|_2^2
 &\lesssim\|\rho_f\|_{6/5}^2
 \le\|\rho_f\|_1^{7/6}\|\rho_f\|_{5/3}^{5/6}
 \lesssim M_2(f)^{1/2},\\
 \Hc_\gamma(f)
 &\ge\frac12M_2(f)-C M_2(f)^{1/2}
 \ge\frac14M_2(f)-C.
 \end{aligned}
\end{equation*}
The final inequality follows from Young's inequality. The constants
depend only on the mass and \(\|f\|_\infty\), giving
\eqref{eq:coercive} for either sign.

\emph{Step 3. Continuity of the field and energy.}
Set \(Y=L^2\cap C_b\) with the sum norm. By \eqref{eq:velocity-interpolation},
\(\|\rho_f\|_2+\|\rho_f\|_{10/3}\lesssim1\). For \(0<r\le1\), cut
off \(K\) smoothly inside \(B(0,r)\) to obtain \(K_r\).
Young's inequality bounds \((K-K_r)*\rho_f\) in \(L^2\) and \(L^\infty\)
by \(C\|K-K_r\|_1\lesssim r\) and
\(C\|K-K_r\|_{10/7}\lesssim r^{1/10}\), respectively.
The split at \(r=1\) bounds \(\|E_f\|_Y\), and \(E_f\) is a uniform limit of continuous fields.
By scaling, \(\|K_r\|_Y+\|\nabla K_r\|_Y\lesssim r^{-3}\).
Testing \(f-g\) against \(y\mapsto\ell(K_r(\cdot-y))\) for
\(\ell\) in the unit ball of \(Y^*\) gives
\begin{equation*}
 \|E_f-E_g\|_Y\lesssim r^{1/10}+r^{-3}d_{\rm BL}(f,g).
\end{equation*}
First sending \(d_{\rm BL}(f,g)\) to zero and then \(r\) to zero gives
uniform continuity in \(Y\), hence also of the field energy by
\eqref{eq:poisson-L2}. Testing \(f-g\) against
\(\min\{|v|^2,R^2\}\), \(R\ge1\), gives
\begin{equation*}
 |M_2(f)-M_2(g)|\lesssim R^2d_{\rm BL}(f,g)+R^{-5}(M_7(f)+M_7(g)).
\end{equation*}
Letting \(R\to\infty\) after \(d_{\rm BL}(f,g)\to0\) proves the claim.
\end{proof}

\begin{lemma}[Moment propagation and an integrated field bound]
\label{lem:moment-field-input}
Let \(T>0\) and \(f\in\mathcal N_T(f_0)\), with either
interaction sign. For every \(k>2\) such that \(M_k(f_0)<\infty\),
\begin{equation}\label{eq:quoted-moment-propagation}
 \sup_{0\le t\le T}M_k(f(t))\le C_{T,k}.
\end{equation}
If \(M_5(f_0)<\infty\), then
\begin{equation}\label{eq:quoted-integrated-field}
 E_f\in L^{10/3}(0,T;L^\infty_x)
 \subset L^1(0,T;L^\infty_x).
\end{equation}
For fixed \(T\) and \(k\), these estimates are uniform over
solution families with common bounds for the mass, phase-space
density, kinetic energy and initial \(k\)-th moment; in
\eqref{eq:quoted-integrated-field}, take \(k=5\).
\end{lemma}

\begin{proof}
\emph{Step 1. Application of the moment and field estimates.}
We use \cite[Definition~1.1 and Theorem~1.2]{Wu26Moments} on
\([0,T]\) in the whole-space case with zero additional force,
friction, and diffusion. To match the Coulomb normalization,
set
\(\widetilde f=f/(4\pi)\), for which
\begin{equation*}
 \gamma\int_{\R^3}\frac{x-y}{|x-y|^3}\rho_{\widetilde f}(t,y)\dd y
 =E_f(t,x).
\end{equation*}
By \eqref{eq:natural-class}, the mass, phase-space density, and
kinetic energy are bounded. The field energy bound and boundedness
of the phase-space density give \(E_ff\in L^1_{\rm loc}\) by
Cauchy--Schwarz on compact sets. A renormalization equal to the
identity on the range of \(f\) gives the weak formulation with the
initial datum. The rescaled solution therefore satisfies
the cited weak-solution assumptions under the a priori bounds of
the natural class. For fixed \(k\), the weights \(1+|v|^k\)
and \((1+|v|^2)^{k/2}\) are equivalent. Estimate (1.10) of the
cited theorem gives \eqref{eq:quoted-integrated-field}, and (1.9)
gives the essential-supremum form of \eqref{eq:quoted-moment-propagation},
with the stated dependence of the constants.

\emph{Step 2. Extension to every time.}
For \(t\in[0,T]\), choose \(t_n\to t\) among the times for which
the moment bound holds. Strong convergence \(f(t_n)\to f(t)\)
in \(L^1\) and lower semicontinuity give
\begin{equation*}
 M_k(f(t))\le\liminf_{n\to\infty}M_k(f(t_n))\le C_{T,k}.
\end{equation*}
This proves \eqref{eq:quoted-moment-propagation} for all times.
\end{proof}

\subsection{Proof of Theorem~\ref{thm:critical-uniqueness}}

\begin{proof}
By \eqref{eq:critical-moment-condition}, choose \(k_j\to\infty\)
with \(k_j\ge9\) and \(M_{k_j}(f_0)^{1/k_j}\le C_0k_j^{1/3}\).
In particular \(M_7(f_0)<\infty\). Fix
\(f^1,f^2\in\mathcal N_T(f_0)\).

\emph{Step 1. Lagrangian representation and velocity increments.}
Lemma~\ref{lem:moment-field-input} propagates the seventh moment of both
solutions. By Lemma~\ref{lem:nu-interpolation} their Coulomb fields have
bounded continuous spatial representatives, uniformly for almost every
\(t\in[0,T]\). Put \(A_T=\max_\iota\int_0^T\|E_{f^\iota}(t)\|_\infty\dd t\).
The kinetic and field energies are integrable by \eqref{eq:natural-class}.
Hence \cite[Theorems~2.2 and~2.3]{ACF17Lagrangian} gives, for either sign,
\begin{equation*}
 f^\iota(t)\dd z=(X^\iota(t),V^\iota(t))_\#(f_0\dd z),
\end{equation*}
with trajectories defined on \([0,T]\) for \(f_0\dd z\)-almost every
label. Integrating the pointwise field bound on these trajectories yields
\begin{equation}\label{eq:uniqueness-velocity-increment}
 \sup_{t\le T}|V^\iota(t,z)-v|\le A_T,
 \qquad \iota=1,2.
\end{equation}
\emph{Step 2. Density bounds along the selected subsequence.}
Use the flow representation and Minkowski's inequality for the
moment bound. Velocity interpolation from Lemma~\ref{lem:nu-interpolation}
then gives the density estimate:
\begin{align*}
 \sup_{t\le T}M_{k_j}(f^\iota(t))^{1/k_j}
 &\le M_{k_j}(f_0)^{1/k_j}+A_TM_0(f_0)^{1/k_j}
 \le C_Tk_j^{1/3},\\
 q_j:=1+k_j/3,\qquad
 \max_{\iota=1,2}\|\rho_{f^\iota}\|_{L^\infty(0,T;L^{q_j}_x)}
 &\le C_Tq_j.
\end{align*}
The velocity interpolation constant is uniform in the moment
order. Since \(k_j/q_j<3\), the moment-root bound gives at most
linear growth of the density norms in \(q_j\), with a constant
independent of \(j\).

\emph{Step 3. Comparison of the characteristic flows.}
Write \(\dd\mu=f_0\dd z\) and set
\begin{equation*}
 D(t)=\int|X^2(t,z)-X^1(t,z)|\dd\mu(z).
\end{equation*}
The trajectories start at the same position and velocity. By
\eqref{eq:uniqueness-velocity-increment}, their position difference
is Lipschitz in time with constant at most \(2A_T\). Since the
initial measure is finite, \(D\) is finite and continuous.
Applying \cite[Proposition~2.1]{Mio16Uniqueness} at the single exponent
\(p=q_j\ge4\), we combine its factor \(q_j\) with the density
bound from Step~2 to obtain
\begin{equation*}
D(t)\le Cq_j^2\int_0^t(t-s)D(s)^{1-3/q_j}\dd s,
\end{equation*}
where \(C\) is independent of \(j\).
Choose \(L>0\) with \(L^2e^{-3}>C\). For \(q=q_j\), the function
\(S(t)=e^{q(Lt-1)}\) satisfies \(S''>Cq^2 S^{1-3/q}\), since
\(S^{3/q}\ge e^{-3}\). With \(S(0),S'(0)>0\), integration twice
rules out a first contact from below of \(D\) with \(S\).
Letting \(q_j\to\infty\) gives \(D=0\) on \([0,\min\{T,1/(2L)\}]\).
The past integrand then vanishes; restarting on successive intervals
of the same length proves \(D=0\) throughout. Equality of the position
paths at rational times extends by continuity to all times for
\(\mu\)-almost every label. Their continuous velocities agree by
differentiation, so the two pushforwards coincide.
\end{proof}

\subsection{Moment growth along subsequences}

\begin{remark}[Different growth rates along moment subsequences]\label{rem:subsequence-uniqueness}
For a single datum, the moment roots can grow like different
powers along different subsequences. For
\(0<a_1<a_2\), set \(q=a_2/a_1\), choose \(s_1\) large, and let
\(s_{j+1}=s_j^{2q}\). Take nonzero nonnegative
\(\phi,\psi\in C_c^\infty(\R^3)\), with \(\supp\psi\subset B(0,1)\),
and define
\begin{equation*}
 f_0(x,v)=\phi(x)\sum_{j\ge1}e^{-s_j}\psi(v-s_j^{a_2}e_1).
\end{equation*}
The velocity supports are disjoint and \(f_0\in L^1\cap L^\infty\).
For \(G(m)=M_m(f_0)^{1/m}\), one has
\begin{equation*}
 G(\lfloor s_j\rfloor)\sim \lfloor s_j\rfloor^{a_2},
 \qquad
 G(\lfloor s_j^q\rfloor)\sim \lfloor s_j^q\rfloor^{a_1}.
\end{equation*}
In fact \(G(m)\sim s_j^{a_2}\) throughout
\(\lfloor s_j\rfloor\le m\le\lfloor s_j^q\rfloor\), uniformly for large \(j\).
The \(j\)-th packet gives the lower bound since its speeds are at least
\(s_j^{a_2}/2\) and \(e^{-s_j/m}\) is bounded below. For the upper bound,
the first \(j\) packets have speeds at most \(2s_j^{a_2}\). On every
later packet \(i>j\) we have \(m\le s_i^{1/2}\), hence
\(m\log(2s_i^{a_2})\le s_i/2\) for large \(j\). Thus
\begin{equation*}
 M_m(f_0)\lesssim (2s_j^{a_2})^m M_0(f_0)+\sum_{i>j}e^{-s_i/2}.
\end{equation*}
Taking \(m\)-th roots proves the claim. The two endpoints give the
displayed rates since \(qa_1=a_2\). By Theorem~\ref{thm:critical-uniqueness},
this datum has at most one natural solution when \(a_1\le1/3\).

\end{remark}

\section{Nonuniqueness with prescribed moment growth}\label{sec:scales}

In the range \(1/3<a\le2/3\), the counterexamples realize the
prescribed growth rate from above and below.

\begin{theorem}[Nonuniqueness]
\label{thm:finite-growth}
Fix \(1/3<a\le2/3\) and \(\gamma\in\{-1,+1\}\). There exist a
nonzero datum \(0\le \mathring{f}\in L^1\cap L^\infty(\R^6)\) and two distinct
global solutions \(f^{1},f^{2}\) in the natural class with initial
datum \(\mathring{f}\). They have the following properties.
\begin{enumerate}
\item The initial density belongs to \(L^\infty(\R^3)\), and
\begin{equation}\label{eq:prescribed-moment-growth}
 \log M_m(\mathring{f})=am\log m+O(m),\qquad m\to\infty.
\end{equation}
Thus \(M_m(\mathring{f})^{1/m}\sim m^a\), with two-sided bounds uniform in \(m\).
\item The spatial support of \(\mathring{f}\) is unbounded, and there is a
constant \(c>0\) such that
\begin{equation}\label{eq:joint-tail-main}
 \iint\exp\!\left(c\bigl(|v|^{1/a}+|x|^{4/(a+1)}\bigr)\right)
 \mathring{f}(x,v)\dz<\infty.
\end{equation}
\item For each \(\iota\in\{1,2\}\), the solution
\(f^\iota\) is transported by its maximal regular Lagrangian flow
and satisfies
\begin{equation}\label{eq:main-solution-properties}
 \begin{gathered}
 \Hc_\gamma(f^\iota(t))=\Hc_\gamma(\mathring{f})\qquad(t\ge0),\\
 f^\iota\in C\bigl([0,\infty);L^1((1+|v|^m)\dd x\dd v)\bigr)
 \qquad(2\le m<\infty).
 \end{gathered}
\end{equation}
\end{enumerate}
\end{theorem}

\begin{proof}[Proof of Theorem~\ref{thm:power-threshold}]
For \(a\le1/3\), the moment bound implies
\eqref{eq:critical-moment-condition}, so Theorem~\ref{thm:critical-uniqueness}
gives uniqueness. For \(a>1/3\), apply Theorem~\ref{thm:finite-growth}
with exponent \(\min\{a,2/3\}\). Its two-sided moment estimate implies
the required upper bound.
\end{proof}

\subsection{Scales and trial data}\label{subsec:nu-scales}

Fix \(1/3<a\le2/3\) and \(\gamma\in\{-1,+1\}\). At each level
\(j\), a fast beam interacts near time \(T_j\) with a slow packet
initially located near \(c_j\). The beam windows are pairwise
disjoint, as are the initial packet supports. The beam masses
are summable.

Set \(\mathfrak h=(3a-1)/4\) and \(H=0.075\mathfrak h\). With \(n_1\)
to be chosen sufficiently large, define
\begin{equation*}
 n_j=n_1+(j-1)H,\qquad r_j=e^{n_j/\mathfrak h},\qquad
 T_j=e^{-n_j}=r_j^{-\mathfrak h},\qquad
 \delta=e^{0.075}-1 .
\end{equation*}
Choose a small constant \(\theta_0>0\) and put
\begin{equation*}
 d_j=(\sin\phi_j,\cos\phi_j,0),\qquad
 l_j=(\cos\phi_j,-\sin\phi_j,0),\qquad
 \phi_j=\frac{\theta_0}{1+n_j}.
\end{equation*}
The beam axis is \(d_j\), with transverse directions \(l_j\) and
\(e_3\). Choose \(c_\theta>0\) sufficiently small compared with
\(H\theta_0\), and set \(\theta_j=c_\theta/(1+n_j)^2\).
Fix \(\lambda_*=0.99\) and \(\omega=1/20\). For constants \(A_P,c_\Omega>0\)
chosen in Subsection~\ref{subsec:nu-parameters}, define
\begin{align*}
 R_j&=e^{-r_j}/r_j,& Q_j&=e^{-\lambda_* r_j},&
 D_j&=r_j^{10}Q_j,& c_j&=e_3\sum_{i\ge j}D_i,\\
 P_j&=A_Pr_j^a,&
 \sigma_j&=\theta_j^2P_j^3,&
 \Omega_j^2&=c_\Omega\theta_j^2\sigma_j r_j,&
 p_j&=\Omega_jR_j,&
 M_j&=R_j^3p_j^3e^{-\omega r_j}.
\end{align*}
For each slow packet, \(R_j\) is the position scale and \(p_j\)
is the velocity scale. For the fast beam, \(Q_j\) is the transverse
scale and \(P_j\) is the velocity scale. The separation between
consecutive packet centers is \(D_j\), and \(M_j\) is the prescribed
packet mass. Note that \(R_j\ll Q_j\ll D_j\) for large \(n_1\).
We also write \(\Delta r_j=r_{j+1}-r_j\) and \(\xi_j=e^{-12r_j}\).

Choose \(0<\eta<\min(1/1000,H/100)\). The beam windows
\begin{equation*}
 I_j=[L_j,U_j],\qquad
 L_j=(1-2\eta)T_j,\qquad U_j=(1+2\eta)T_j
\end{equation*}
are pairwise disjoint; beam \(j\) is called active on \(I_j\).
For a finite family with levels \(1,\ldots,J\), let \(m(t)\) be
the smallest index in this range for which \(L_{m(t)}\le t\),
when such an index exists. A block is an interval on which \(m(t)\) is constant.
We call level \(i\) future at time \(t\) if \(t<L_i\).

We use \(\poly(r_j)\) for a positive quantity bounded by a fixed
power of \(r_j\), up to a constant; its value may change from line
to line. The constants may depend on the fixed powers, \(a\), and
the source profiles, but not on \(j\) or the finite-family cutoff
\(J\). Exponential decay in \(r_j\) absorbs fixed powers of
\(T_j,P_j,r_j\). The first term therefore controls the tail of each
such sum. The remaining parameter choices are made in
Subsection~\ref{subsec:nu-parameters}.

Fix \(d_{\rm p}>0\), small enough for the packet separations below.
The initial phase-space density \(g_j\) of a trial slow packet satisfies
\(0\le g_j\le1\) and \(\int g_j\le M_j\), and is supported in
\(\{|x-c_j|\le d_{\rm p}D_j,\ |v|\le d_{\rm p}D_j/T_j\}\).
This upper bound is imposed on the trial family. The retained
phase volume at the fixed point will give \(\int g_j=M_j\).

We describe beam \(j\) in the positively oriented frame
\((e_3,d_j,-l_j)\). Its first transverse direction \(e_3\) is the
same at every level.
The initial beam density takes values in \([0,1]\), has mass
at most \(C_{\rm m}\sigma_jQ_j^2T_jP_j\), and is supported where
\begin{equation*}
 \begin{aligned}
 &|x_0|\le 3T_jP_j,\qquad
 (1-\eta)T_j\le -x_{0,2}/v_{0,2}\le(1+\eta)T_j,\\
 &(1-\eta)P_j\le v_{0,2}\le(1+2\eta)P_j,\qquad
 |v_{0,\perp}|\le 2\theta_jP_j .
 \end{aligned}
\end{equation*}
Here \(-x_{0,2}/v_{0,2}\) is the time at which the free trajectory
crosses the plane \(x_2=0\).

The beams have disjoint velocity shells. The slow packets are
separated in position and occupy a lower velocity range. Consequently
the beam and packet supports are pairwise disjoint in phase space.
Each finite trial family is compactly supported and has phase-space
density at most one. For a \(J\)-level trial family,
write \(m_{J,j}^{\rm tr}=\iint f_{j,0}^{\rm beam}\dz\) for the
physical mass of beam \(j\). For each fixed \(k\ge2\) we have
\begin{equation}\label{eq:nu-mass}
 \begin{aligned}
 m_{J,j}^{\rm tr}&\lesssim \sigma_jQ_j^2T_jP_j
       \lesssim e^{-2\lambda_* r_j}\poly(r_j),\\
 \iint |v|^k f_{j,0}^{\rm beam}\dd x\dd v
       &\lesssim e^{-2\lambda_* r_j}\poly(r_j).
 \end{aligned}
\end{equation}
For every fixed \(k\ge2\), the initial support boxes give
\(1+|x_0|\lesssim1+|v_0|\), also after the allowed translation of
the last packet. By \eqref{eq:nu-mass} and the slow packet mass caps,
the total trial datum \(f_0\) satisfies
\begin{equation*}
 \iint(1+|v_0|)^k f_0\dd x_0\dd v_0=o(1)
 \qquad(n_1\to\infty)
\end{equation*}
uniformly in the cutoff and in the choice of populations. We write \(m_j^{\rm out}\)
for the mass of the beam output in Lemma~\ref{lem:nu-crossing}.
For the finite solution \(f_J^1\) in Proposition~\ref{prop:nu-shooting},
\(m_{J,j}\) denotes the mass of its \(j\)-th beam. The packet mass
cap \(M_j\) is prescribed by the scales. At fixed \(J\) we suppress
the cutoff
in the notation for the population profiles and trajectories.

\subsection{The finite-family criterion and passage to the limit}
\label{subsec:limit}

Fix \(1/3<a\le2/3\) and \(\gamma\in\{-1,+1\}\), with the scales
of Subsection~\ref{subsec:nu-scales}. The proposition below reduces
the construction to pairs of finite-family solutions. As the cutoff
tends to infinity, their initial difference vanishes while a fixed
test function detects a uniform separation at a common positive
time. We use this separation and the density and mass bounds to
prove Theorem~\ref{thm:finite-growth} by passing to the limit. The
proof of the proposition occupies
Sections~\ref{sec:reference-dynamics}--\ref{sec:comparison} and
is completed in Subsection~\ref{subsec:nu-separation}.

\begin{proposition}[Finite families separated at a fixed time]
\label{prop:nu-shooting}
The fixed parameters can be chosen so that, for every $J\ge2$,
\eqref{eq:vp-cauchy} admits two global nonnegative weak solutions
$f_J^1,f_J^2$ with initial data $\mathring{f}_J^1,\mathring{f}_J^2$, respectively.
Both are narrowly continuous as finite measures and conserve
\(\Hc_\gamma\). Each is transported
by a volume-preserving characteristic flow $(X_J^\iota,V_J^\iota)$
satisfying, for every $T>0$,
\begin{equation*}
 \sup_{0\le t\le T}|V_J^\iota(t,x,v)-v|\le C_T
 \qquad ((x,v)\in\R^6),
\end{equation*}
with $C_T$ independent of $J$ and $\iota$.
The datum $\mathring{f}_J^1$ is the initial density of an admissible
$J$-level trial family of Subsection~\ref{subsec:nu-scales}.

For each fixed $J$, both spatial densities are bounded on
$[0,U_1]$. The bounds at $t=0$ and on $[\tau,U_1]$ for each
fixed $0<\tau<U_1$ are independent of $J$ and $\iota\in\{1,2\}$.

Uniformly in $J$, the beam masses satisfy
\begin{equation}\label{eq:finite-beam-mass}
 \log m_{J,j}=-2\lambda_*r_j+O(\log r_j)
 \qquad(1\le j\le J).
\end{equation}

To obtain $\mathring{f}_J^2$ from $\mathring{f}_J^1$, translate the last packet in
position by a vector of length at most $d_{\rm p}D_J$. If $g_J$
denotes the unshifted packet density, then for every fixed $k\ge2$,
\begin{equation}\label{eq:nu-initial-difference}
 \|\mathring{f}_J^{2}-\mathring{f}_J^{1}\|_{L^1_k}\le2\|g_J\|_{L^1_k}\longrightarrow0.
\end{equation}

Finally, there exist $t_1^*\in(0,U_1]$, $\delta_*>0$, and
$\phi\in C_c^\infty(\R^6)$, all independent of $J$, such that
\begin{equation}\label{eq:nu-fixed-test}
 \iint\phi(f_J^{2}-f_J^{1})(t_1^*)\dz\ge\delta_* .
\end{equation}
\end{proposition}

\begin{lemma}[Compactness of transported solutions]\label{lem:vp-compactness}
Let \(f_n\) be nonnegative weak solutions transported by their
characteristics on \([0,T]\), with fixed interaction sign and uniformly
bounded masses, phase-space densities and seventh velocity moments.
If \(\{f_n(t)\dd z:n\ge1,\ 0\le t\le T\}\) is uniformly tight,
a subsequence converges uniformly in \(d_{\rm BL}\) to a weak solution,
and its fields converge uniformly on \([0,T]\times\R^3\).
\end{lemma}

\begin{proof}
Integration along trajectories and Lemma~\ref{lem:nu-interpolation} give
\begin{equation*}
 d_{\rm BL}(f_n(t),f_n(s))
 \le \int_s^t\!\iint (|v|+|E_{f_n}|)f_n\dz\dd u\le C(t-s)
 \qquad(s\le t).
\end{equation*}
Tightness and Arzel\`a--Ascoli give uniform subsequential convergence
in \(d_{\rm BL}\). The limit inherits the density and moment bounds
at each time. Lemma~\ref{lem:nu-interpolation} gives uniform field
convergence to \(E_f\). In the weak formulation the error from replacing
\(E_{f_n}\) by \(E_f\) tends to zero by the mass bound. For each time
the remaining force test \(E_f\cdot\nabla_v\varphi\) is continuous and
compactly supported. Narrow convergence and dominated convergence in
time pass it to the limit, as well as the linear and initial terms.
\end{proof}
\begin{proof}[Proof of Theorem~\ref{thm:finite-growth} assuming Proposition~\ref{prop:nu-shooting}]
\emph{Step 1. Uniform bounds for the finite families.}
Fix \(T>0\). The allowed translation preserves the disjoint initial
supports, so \(0\le \mathring{f}_J^\iota\le1\). The volume-preserving flow
propagates this bound. By Proposition~\ref{prop:nu-shooting},
\begin{equation}\label{eq:finite-flow-bounds}
 |V(t)-v|\le C_T,\qquad |X(t)-x|\le T(|v|+C_T)
 \qquad(0\le t\le T).
\end{equation}
Put \(p_v=1/a\) and \(q=4/(a+1)\). On the initial support of beam \(j\),
\(|v|^{p_v}+|x|^q\lesssim r_j\), since \(P_j=A_Pr_j^a\) and
\(T_jP_j=A_Pr_j^{(a+1)/4}\). The slow packets lie in a fixed compact
set in both branches. Along every characteristic,
\begin{equation*}
 |X(t)-tV(t)-x|
 =\left|\int_0^t(V(s)-V(t))\dd s\right|\le 2TC_T .
\end{equation*}
Thus on beam \(j\) the transported quantity
\(|V(t)|^{p_v}+|X(t)-tV(t)|^q\) is at most \(C r_j+C_T'\).
By transport and the mass bound \eqref{eq:nu-mass}, for \(c>0\)
small enough that \(cC<2\lambda_*\),
\begin{equation*}
 \sup_{J,\iota,\,t\le T}
 \iint e^{c(|v|^{p_v}+|x-tv|^q)}f_J^\iota(t,x,v)\dz
 \lesssim_T 1+\sum_j e^{-(2\lambda_*-cC)r_j}\poly(r_j)<\infty .
\end{equation*}
Since \(|x|\le |x-tv|+T|v|\), this bounds every joint polynomial
moment uniformly on \([0,T]\).
\emph{Step 2. Compactness and passage to the limit.}
The first joint moment gives uniform tightness on \([0,T]\).
Lemma~\ref{lem:vp-compactness} applies to each branch.
Every subsequential limit inherits the joint exponential bound at
each time by lower semicontinuity.

\emph{Step 3. Common initial datum and fixed-time separation.}
Choose a common diagonal subsequence \(J_\ell\) for both branches
on all compact time intervals. The uniform \(d_{\rm BL}\) convergence
includes \(t=0\). By \eqref{eq:nu-initial-difference} the two initial
traces coincide:
\begin{equation*}
 \mathring{f}_{J_\ell}^\iota\dd z\xrightarrow[\ell\to\infty]{\rm narrowly}\mathring{f}\dd z
 \quad(\iota=1,2),\qquad f^{1}(0)=f^{2}(0)=\mathring{f} .
\end{equation*}
By testing the spatial marginals against nonnegative compactly
supported functions, the initial density bound in
Proposition~\ref{prop:nu-shooting} passes to \(\rho_{\mathring{f}}\). Both limits
solve the Vlasov--Poisson equation by Step~2. Passing to the
limit in \eqref{eq:nu-fixed-test} gives
\begin{equation*}
 \iint\phi(f^{2}-f^{1})(t_1^*)\dz\ge\delta_*>0 .
\end{equation*}
Hence the solutions are distinct. The convergence of the finite-family
solutions transfers the spatial-density bounds of
Proposition~\ref{prop:nu-shooting} on every \([\tau,U_1]\),
\(\tau>0\). By \cite{Loe06Density}, equality at an earlier positive time
would imply equality at \(t_1^*\).

\emph{Step 4. Tails and moment growth of the initial datum.}
At time zero the exponential bound of Step~1 passes to \(\mathring{f}\) by
lower semicontinuity, giving \eqref{eq:joint-tail-main}. Put
\(W=\min\{|v|^{1/a},|x|^{1/(a-\mathfrak h)}\}\).
On beam \(j\) the support boxes give \(|v|\gtrsim P_j\),
\(|x|\gtrsim T_jP_j\), hence \(W\ge c_*r_j\).
For real \(p\) large take \(r_j\le p<r_{j+1}\), so \(r_j\sim p\).
Test the narrow convergence at time zero with the bounded continuous
function \((W\wedge p)^p\). By \eqref{eq:finite-beam-mass}, for
some \(c,C>0\),
\begin{equation*}
 \int W^p \mathring{f}\dz\ge\lim_{\ell\to\infty}\int(W\wedge p)^p \mathring{f}_{J_\ell}^1\dz
 \ge (cp)^p e^{-Cp}.
\end{equation*}
Thus \(\|W\|_{L^p(\mathring{f}\dz)}\gtrsim p\), which forces unbounded spatial
support and, at \(p=am\), gives \(M_m(\mathring{f})^{1/m}\gtrsim m^a\).
For the reverse bound use
\(s^me^{-cs^{1/a}}\le (am/(ce))^{am}\) in \eqref{eq:joint-tail-main}.
This proves \eqref{eq:prescribed-moment-growth}.

\emph{Step 5. Lagrangian transport and weighted continuity.}
The moment bounds and Lemma~\ref{lem:nu-interpolation} give
\(\sup_{t\le T}(M_2(f^\iota(t))+\|E_{f^\iota}(t)\|_2^2)<\infty\).
By \cite[Theorems~2.2 and~2.3]{ACF17Lagrangian}, the bounded weak
solutions obtained in the limit are renormalized and are transported
by their maximal regular Lagrangian flows. The separate kinetic and field energy
bounds are integrable on each finite time interval, so these flows
are global for \(\mathring{f}\dd z\)-almost every initial label.
By \cite[Theorem~2.3(iii)]{ACF17Lagrangian}, \(\|f^\iota(t)\|_2=\|\mathring{f}\|_2\) at every
time. Applying the continuity observation preceding
Lemma~\ref{lem:nu-interpolation} with the velocity moments from Step~1
gives the weighted continuity in \eqref{eq:main-solution-properties}. The Lagrangian
representation gives mass preservation. Together with the energy
and phase-space bounds on each finite time interval, this places
both solutions in the global natural class.

Finally, the finite families of Proposition~\ref{prop:nu-shooting}
conserve \(\Hc_\gamma\). Their bounds in Step~1 and the uniform
\(d_{\rm BL}\) convergence in Steps~2--3 allow us to pass to the
limit on both sides by Lemma~\ref{lem:nu-interpolation}. Thus
\begin{equation}\label{eq:limit-energy-identity}
 \Hc_\gamma(f^\iota(t))=\Hc_\gamma(\mathring{f})\qquad(0\le t\le T).
\end{equation}
\end{proof}

\section{Reference cycles and amplification}
\label{sec:reference-dynamics}

At each level we repeat the same cycle, with the same cells at every
passage through the amplification gate. The field is affine in each
cell and has a common unstable direction. A scalar periodic equation
gives a bounded reference trajectory for every prescribed cell sequence.
Proposition~\ref{prop:reference-cycle} compares
the number of such sequences with the total expansion. This
comparison will give a lower bound on the volume retained by the
self-consistent flow in Section~\ref{sec:realization}.

Choose a fixed \(B_0>8\) and put
\begin{equation*}
 \mathfrak d=2\lfloor B_0/8\rfloor+1,\qquad
 \Lambda_\infty=B_0+\sqrt{B_0^2-1}.
\end{equation*}
Take \(B_0\) large enough that
\begin{equation*}
 5\,\frac{\log(\Lambda_\infty/\mathfrak d)}
              {\log\Lambda_\infty}<\frac{\omega}{2}.
\end{equation*}
This is possible since \(\Lambda_\infty/\mathfrak d\to8\) as
\(B_0\to\infty\). Fix \(0<\epsilon_{\rm cell}<1/128\).
Constants below may depend on these two choices.

\subsection{Nonnegative annular sources}\label{subsec:annular-controls}

We prescribe the reference field in the beam core using densities
that are constant along tilted lines. Section~\ref{sec:realization} compares these
reference fields with the fields of finite beams. Throughout this
subsection we suppress the level index and take \(x_2\) along the beam
axis. Write \(y=(x_1,x_3)\) and \(x_\parallel=x_2\). The reference length
scale \(R\) and the outer beam scale \(Q\) satisfy \(\log(Q/R)\sim r\).
The speed is \(P\) and the angular aperture is \(\theta\).

The velocity profile has a smooth axial factor supported where
\(u_2/P\) lies in a fixed subinterval of \((1,1+\eta/2)\).
Its slope factor is smooth, radial,
and supported in \(|w|\le\theta\), with
\(w=(w_1,w_3)=(u_1,u_3)/u_2\). The Jacobian
\(\dd u=u_2^2\dd u_2\dd w\) gives a velocity volume comparable to
\(\sigma=\theta^2P^3\). We choose
\begin{equation*}
 \Omega^2=c_\Omega\theta^2\sigma r,\qquad
 \mathsf S=\rho^{4n},\qquad \mathsf S^2\sim\theta^2r,
\end{equation*}
where the fixed dilation factor \(\rho>1\) is constructed in
Lemma~\ref{lem:single-reference-cycle}. Take
\(n=\lfloor\log(\theta^2r)/(8\log\rho)\rfloor\) for large \(r\)
and fix \(c_\Omega>0\) sufficiently small. As in Subsection~\ref{subsec:nu-scales},
we assume that \(\theta\) and \(\theta^{-1}\) are bounded by fixed
powers of \(1+\log r\). These bounds imply \(\mathsf S\to\infty\)
as \(r\to\infty\).

\begin{lemma}[Annular profiles]\label{lem:annular-profiles}
Fix either interaction sign and take \(r\) sufficiently large. For any
diagonal trace-free matrix of size \(O(\Omega^2)\), there exist smooth
nonnegative section densities \(g_w\) whose slope-averaged force has
the prescribed Jacobian in the common inner region of the tilted
cylinders. The densities are supported in the annuli
\begin{equation*}
 C\mathsf S R\le |A_w^{-1/2}y|\le Q,
 \qquad A_w=I+ww^{\mathsf T}.
\end{equation*}
The reference density at slope \(w\) is \(g_w(y-wx_\parallel)\).
The averaged field is linear in the common inner region and vanishes
at the origin. Uniformly in \(w\),
\begin{equation*}
 \|g_w\|_\infty\lesssim c_\Omega\sigma,\qquad
 \int_{\R^2}g_w(y)\dd y\sim c_\Omega\sigma Q^2 .
\end{equation*}
The first derivatives in the section and slope variables are bounded,
up to fixed constants, by \(R^{-1}\poly(r)\) and \(\poly(r)\),
respectively, times \(c_\Omega\sigma\).
\end{lemma}

\begin{proof}
\emph{Step 1. The field at a fixed slope.}
Write \(s=|A_w^{-1/2}y|\) and \(L_w=\operatorname{tr}(A_wD_y^2)\).
In the variables \(A_w^{-1/2}y\), \(L_w\) is the Laplacian.
We give a construction that will also be used for gate A. Set
\(R_{\rm in}=C\mathsf S R\). Take a smooth \(0\le h\le1\) supported
in \([R_{\rm in},Q]\), equal to one on \([2R_{\rm in},Q/2]\),
with \(|(s\partial_s)^i h|\lesssim1\) for \(i=1,2\). Put
\begin{equation*}
 I=\int_0^\infty h(t)^2\,\frac{\dd t}{t}\sim\log(Q/R_{\rm in})\sim r,
 \qquad \chi(s)=I^{-1}\int_s^\infty h(t)^2\,\frac{\dd t}{t}.
\end{equation*}
For a smooth potential \(\Phi=\Phi_w(y)\) with
\(\Phi(0)=0\) and \(\nabla_y\Phi(0)=0\), set
\(g_w=\gamma L_w(\chi\Phi)+B_*h\). Since \(\chi\Phi\) is compactly
supported and \(L_w\) has constant coefficients,
\begin{equation*}
 \int_{\R^2}g_w(y)\dd y
 =2\pi B_*\sqrt{\det A_w}\int_0^\infty h(s)s\dd s\sim B_*Q^2 .
\end{equation*}
This mass identity holds for every profile, including gate A.
Since \(s\chi'=-h^2/I\), the product rule gives, for \(s>0\),
\begin{equation*}
 L_w(\chi\Phi)=\chi L_w\Phi
 -\frac{2h}{I s^2}\bigl(sh'\Phi+h\,y\cdot\nabla_y\Phi\bigr).
\end{equation*}
The last term is bounded by \(Ch\|D_y^2\Phi\|_\infty/I\).
Thus if \(\gamma L_w\Phi\ge0\), taking
\(B_*\ge 2C\|D_y^2\Phi\|_\infty/I\) gives \(g_w\ge B_*h/2\).
In the disk \(s<R_{\rm in}\) the signed potential is \(\Phi\) up to a
constant. Indeed, convolution of the planar logarithmic kernel
\((2\pi)^{-1}\log|\cdot|\) with the Laplacian of the compactly
supported potential recovers \(\chi\Phi\), and the radial shell
\(h\) contributes a constant in the disk.

To recover the three-dimensional field, write the kernel in transverse
and axial components. For a transverse offset \(b\ne0\), set
\(d=\det A_w=1+|w|^2\). Completing the square gives
\begin{equation*}
 |b-sw|^2+s^2=d(s-w\cdot b/d)^2+b^{\mathsf T}A_w^{-1}b .
\end{equation*}
The odd part integrates to zero, and integration of the even part gives
\begin{equation*}
 \int_{\R}K(b-sw,-s)\dd s
 =\frac{(A_w^{-1}b,-w\cdot A_w^{-1}b)}
 {2\pi\sqrt d\,b^{\mathsf T}A_w^{-1}b}.
\end{equation*}
Its transverse component is the gradient of
\(\log|A_w^{-1/2}b|/(2\pi\sqrt d)\). Convolving with \(\gamma g_w\)
and changing transverse variables as above gives, in the inner region,
the field \((\nabla_y\Phi_w,-w\cdot\nabla_y\Phi_w)\) at \(y-wx_\parallel\).

\emph{Step 2. Prescribing the averaged field.}
Write \(\mathbb E\) for expectation under the radial slope density
\(\theta^{-2}\mu(w/\theta)\), and set \(c=w_1w_3,\ m=\mathbb E c^2\).
For a transverse potential \(\Psi\) and a scalar \(a_w\) even in each slope component, put
\begin{equation*}
 \Phi_w=\frac{c^2\Psi+c\,a_w y_1y_3}{m},\qquad
 L_w\Phi_w=\frac{c^2}{m}(L_w\Psi+2a_w).
\end{equation*}
When all tilted arguments lie in one convex quadratic cell of \(\Psi\), the averaged potential
\(\mathbb E\Phi_w(y-wx_\parallel)\) is
\begin{equation*}
 \Psi(y)+\tfrac12 x_\parallel^2
               \bigl(\mathbb E L_w\Phi_w-\Delta_y\Psi\bigr).
\end{equation*}
Indeed \(\mathbb E(ca_w)=0\), and simultaneous slope reversal kills
the term linear in \(x_\parallel\). The spatial Laplacian gives the
quadratic coefficient. For the target \(\operatorname{diag}(d_1,-d_1-d_3,d_3)\),
take \(\Psi=(d_1y_1^2+d_3y_3^2)/2\) and \(a_w=-L_w\Psi/2\).
Then \(L_w\Phi_w=0\), so the source is confined to the shell and the averaged potential has the required Hessian.
Write \(H_w=D_y^2\Phi_w\).

\emph{Step 3. Positivity and profile bounds.}
Rescaling the smooth radial slope density gives \(m\sim\theta^4\)
with positive coefficient. On \(|w|\le\theta\),
\(|c|+\theta|\nabla_wc|\lesssim\theta^2\).
Thus \(\|H_w\|+\theta\|\nabla_wH_w\|\lesssim\Omega^2\theta^{-2}\).
Step~1 permits a common \(B_*\sim\Omega^2/(\theta^2r)=c_\Omega\sigma\).
Since \(L_w\Phi=0\), Step~1 also gives \(B_*h/2\le g_w\le3B_*h/2\).
On the shell, the section derivatives of
\(\log s\) and \(y/s\) are \(O(1/s)\), and their slope derivatives
at fixed \(y\) are \(O(1)\). Differentiating the formula in Step~1
therefore costs at most \(C/R_{\rm in}\) in position or \(C/\theta\)
in slope relative to \(B_*\). Dividing by the velocity volume
comparable to \(\sigma\) gives the phase-space bound for small
\(c_\Omega\) and fixed bounded time amplitudes.
\end{proof}

\subsection{Reference cycles with an unstable direction}
\label{subsec:reference-cycles}

\begin{lemma}[A reference cycle]\label{lem:single-reference-cycle}
For either interaction sign, there exists a cycle
of smooth nonnegative section profiles with pairwise disjoint time
supports. The cell centers are fixed throughout the construction.
Constants may depend on \(B_0\) and on the fixed core width in units
of \(\mathsf S R\).
The cycle has duration \(\mathcal L\sim1+\log r\) in the time variable
\(s=\Omega t\), with fixed positive gaps before the first profile support and
after the last one.

In the coordinates \((x_i/R,V_i/(\Omega R))\), \(i=1,2,3\), the forward
squeeze acts by \(D_{\mathsf S}=\operatorname{diag}(\mathsf S,\mathsf S^{-1})\)
on each transverse block and by the identity on the axial block.
Both the prescribed prefix transformation and its inverse have norm
at most \(C\mathsf S\) through the entire cycle, including the inverse
squeeze.

Consider paths that stay in the core throughout the cycle and whose
tilted evaluations stay in the affine part of the prescribed
amplification cell during gate A. In the coordinates obtained by
undoing the prefix, the cycle map is affine with linear part
independent of the cell center. The amplification block has a
positive unstable eigenvalue tending to
\(\Lambda_\infty\) as \(r\to\infty\).
The associated eigenvector has positive position and velocity
components. The unstable projection of a displacement in the
positive position direction is a positive multiple of that eigenvector.
The other two blocks are uniformly elliptic, with traces in a fixed
compact subset of \((-2,2)\). In virtual coordinates, the homogeneous
partial propagators are uniformly bounded.
\end{lemma}

\begin{proof}
\emph{Step 1. A diagonal transverse map.}
Use scalar curvature times \(\operatorname{diag}(1,-2,1)\) in normalized time,
and write \(\zeta=1\) transversely and \(\zeta=-2\) axially. Set
\begin{equation*}
 F_t=\begin{pmatrix}1&t\\0&1\end{pmatrix},\qquad
 L(k)=\begin{pmatrix}1&0\\k&1\end{pmatrix},\qquad
 D_s=\operatorname{diag}(s,s^{-1}).
\end{equation*}
Use two pulses of duration \(\epsilon\), with integrals \(1/2\) and
\(-1/2\), separated by a unit free flight. For a pulse of integral
\(k\), take the curvature \(k\chi(s/\epsilon)/\epsilon\), where
\(\chi\in C_c^\infty(0,1)\) is nonnegative with unit integral.
In time \(s/\epsilon\) its propagator converges to \(L(\zeta k)\)
as \(\epsilon\downarrow0\), since the upper-right entry of the
rescaled generator is \(\epsilon\) and the lower-left entry is
\(\zeta k\chi\). Thus the two-pulse matrix
\(M_\zeta=\left(\begin{smallmatrix}a_\zeta&b_\zeta\\ c_\zeta&d_\zeta\end{smallmatrix}\right)\)
converges to \(L(-\zeta/2)F_1L(\zeta/2)\), giving
\begin{equation*}
 M_1\longrightarrow\begin{pmatrix}3/2&1\\-1/4&1/2\end{pmatrix},
 \qquad
 M_{-2}\longrightarrow\begin{pmatrix}0&1\\-1&2\end{pmatrix}.
\end{equation*}
Add free flights of lengths \(t_-=-d_1/c_1\) before the pulses and
\(t_+=-a_1/c_1\) after them. These lengths tend to \(2\) and \(6\).
For the actual smooth pulses, both diagonal entries of \(F_{t_+}M_1F_{t_-}\)
vanish exactly. The padded axial block \(F_{t_+}M_{-2}F_{t_-}\) tends to
\(\left(\begin{smallmatrix}-6&1\\-1&0\end{smallmatrix}\right)\).

Follow the padded block by a copy stretched in time by \(\rho>1\),
with curvature divided by \(\rho^2\). A block
\(\left(\begin{smallmatrix}a&b\\c&d\end{smallmatrix}\right)\) becomes
\(\left(\begin{smallmatrix}a&\rho b\\c/\rho&d\end{smallmatrix}\right)\).
All blocks have determinant one. The product \(P_1\) is therefore
\(-D_\rho\), and for the axial block the product \(P_{-2}\) has trace
\(a^2+d^2+(\rho+\rho^{-1})(ad-1)\).
Fix \(\epsilon>0\) small enough that \(t_-,t_+>0\) and
\((a^2+d^2)/(1-ad)>2\), since this ratio tends to \(36\).
Taking \(\rho+\rho^{-1}=(a^2+d^2)/(1-ad)\) gives
\(\operatorname{tr}P_{-2}=0\) exactly. The parameters are independent
of \(r\), and Lemma~\ref{lem:annular-profiles} realizes the signed
curvatures with nonnegative section densities.

\emph{Step 2. The squeeze and its inverse.}
The determinant and trace give \(P_{-2}^2=-I\). Repeating the pair
of blocks \(4n\) times yields
\begin{equation*}
 P_1^{4n}=D_{\mathsf S},\qquad P_{-2}^{4n}=I,\qquad
 \mathsf S=\rho^{4n}.
\end{equation*}
Within each repetition the partial propagators and their inverses
are uniformly bounded. At repetition endpoints the transverse
factors and their inverses have norm at most \(\mathsf S\), while
the axial factors have period four. Hence the forward prefix
and its inverse have norm at most \(C\mathsf S\).

Reverse the curvature profile in time to undo the squeeze.
Indeed, let \(M(s)\), \(0\le s\le s_f\), be the forward prefix
in either block and put \(J_{\rm v}=\operatorname{diag}(1,-1)\).
Velocity reversal gives the propagator
\(J_{\rm v}M(s_f-s)M(s_f)^{-1}J_{\rm v}\)
at elapsed time \(s\) in the reversed train. Since \(M(s_f)\)
commutes with \(J_{\rm v}\), the prefix continued from \(M(s_f)\)
equals \(J_{\rm v}M(s_f-s)J_{\rm v}\). It ends at \(I\) and
obeys the same bounds as the forward prefix. Each pulse vanishes near
its endpoints and \(s_f=4n(1+\rho)(2\epsilon+1+t_-+t_+)\sim1+\log r\).

\emph{Step 3. Gate A.}
Gate A occupies a unit interval in normalized time between the
squeeze and its inverse. Choose its time profile \(\vartheta\) smooth,
nonnegative, of unit integral, and supported strictly inside that
interval. For the spatial profile put \(L_x=\mathsf S R\) and
\(\kappa_{\rm A}=\Omega^2/\mathsf S^2\). Define \(\psi_{L_x}\) by
mollifying the centered sawtooth of period \(L_x\) with a smooth even
kernel of radius \(\epsilon_{\rm cell} L_x\). Here
\(\epsilon_{\rm cell}>0\) is a small cell-margin parameter.
The bound \(\psi'_{L_x}\le1\) holds everywhere, while
\(\psi_{L_x}\) is affine outside strips of width
\(\epsilon_{\rm cell} L_x\) at the cell boundaries.
We use the same cells in every cycle and set
\begin{equation*}
 F(y_1)=-y_1+B_0\psi_{L_x}(y_1),\qquad
 k_{\rm t}=1+\delta_{\rm p},\qquad \delta_{\rm p}=1/20.
\end{equation*}
In the affine interior of the cell centered at \(bL_x\),
\(b\in\mathbb Z\), we have
\(F(y_1)=(B_0-1)y_1-B_0bL_x\).
Apply Step~2 of Lemma~\ref{lem:annular-profiles} with
\begin{equation*}
 \Psi=\kappa_{\rm A}\left(\int_0^{y_1} F(u)\dd u-\tfrac12 k_{\rm t}y_3^2\right),
 \qquad a_w=\gamma\kappa_{\rm A}(\|F'\|_\infty+k_{\rm t}+1).
\end{equation*}
For \(\theta\le1\), \(|L_w\Psi|\le2\kappa_{\rm A}(\|F'\|_\infty+k_{\rm t})\), hence
\(\gamma L_w\Phi_w\ge0\) even in the transition strips.
The Hessian bound \(\|D_y^2\Phi_w\|_\infty\lesssim\kappa_{\rm A}\theta^{-2}\)
permits the shell construction with \(B_*\sim c_\Omega\sigma\) and the
tilted core inside the hole. On each common affine cell the averaged
potential formula gives transverse force
\(\nabla_y\Psi=\kappa_{\rm A}((B_0-1)y_1-B_0 bL_x,-k_{\rm t}y_3)\),
omitting \(\vartheta\). The axial curvature is independent of \(b\)
and \(O(\kappa_{\rm A})\), since both \(L_w\Phi_w\) and \(\Delta_y\Psi\)
have these properties there.

All section profiles are supported in \(|y|\le CQ\).
For gate A the density term satisfies
\(|\chi L_w\Phi_w|\lesssim\kappa_{\rm A}\lesssim c_\Omega\sigma\).
Its section and slope derivatives
are \(O(\kappa_{\rm A}/L_x)\) and \(O(\kappa_{\rm A}/\theta)\), since
\(|F''|\lesssim L_x^{-1}\) and \(\theta|\nabla_w(c^2/m)|\lesssim1\).
For the term containing \(h/I\) in Step~1 of
Lemma~\ref{lem:annular-profiles}, the same Hessian bound holds after one
scaled slope derivative \(\theta\nabla_w\), giving section and slope derivatives
\(O(B_*/R_{\rm in})\) and \(O(B_*/\theta)\) on the shell.
Thus all profiles satisfy the required derivative bounds.
Dividing by the velocity volume of order \(\sigma\) gives
phase-space density at most one if
\(c_\Omega\) is chosen sufficiently small after fixing \(B_0\),
\(\epsilon_{\rm cell}\) and the core width.
The mass identity of Lemma~\ref{lem:annular-profiles} applies with
this common shell amplitude to every gate.

\emph{Step 4. The cycle matrices.}
To complete the cycle, put a unit interval before the squeeze and
a unit interval of free evolution after its inverse. On the first
interval prescribe
\(\Omega^2\vartheta_0(s)\operatorname{diag}(0,-1,1)\) by an
annular source, with a smooth unit-mass pulse concentrated at \(s=1/2\).

During the squeeze and its inverse, define the virtual coordinates
by undoing the full prescribed prefix, including its axial part.
During gate A the transverse prefix is \(D_{\mathsf S}\) and
the axial prefix is the identity. Write \(Z=(x,v)^{\mathsf T}\)
for the virtual amplification coordinates. On this interval
\(x=y_1/L_x\), and in cell \(b\) the equations are
\begin{equation*}
 \dot x=\mathsf S^{-2}v,\qquad
 \dot v=\vartheta(s)\big[(B_0-1)x-B_0b\big].
\end{equation*}
The third block has the same first equation and
\(\dot v=-k_{\rm t}\vartheta(s)x\) in its own coordinates.
In the limit \(\mathsf S^{-2}=0\), the homogeneous gate maps are
\(L(B_0-1)\) and \(L(-k_{\rm t})\), respectively.
The two intervals on either side of the squeezes each act by
\(F_1\) on the amplification block. Its limiting cycle matrix is
\begin{equation*}
 F_1 L(B_0-1) F_1
 =\begin{pmatrix}B_0&B_0+1\\ B_0-1&B_0\end{pmatrix}.
\end{equation*}
Since \(\int\vartheta=1\), the limiting affine offset at the end
of the cycle is \(-B_0b(1,1)^{\mathsf T}\).
Duhamel's formula on the unit gate interval bounds the error in
the amplification matrix by \(O_{B_0}(\mathsf S^{-2})\) and that in the
offset by \(O_{B_0}(\mathsf S^{-2}|b|)\).
Both complementary blocks have zero offset.

The limiting eigenvalues are \(B_0\pm\sqrt{B_0^2-1}\).
The unstable projection of \((1,0)^{\mathsf T}\) is
\(\tfrac12(1,\sqrt{(B_0-1)/(B_0+1)})^{\mathsf T}\).
The eigenvalues are simple, so this projection has positive
components also for sufficiently large \(r\).
In the thin-pulse limit \(\vartheta_0\rightharpoonup\delta_{1/2}\)
of the first unit interval and at \(\mathsf S^{-2}=0\),
cyclic invariance of the trace gives the axial and third traces
\begin{equation*}
 \operatorname{tr}(F_3L(-1))=-1,\qquad
 \operatorname{tr}(F_{3/2}L(-k_{\rm t})F_{1/2}L(1))
       =4-\tfrac{11}{4}k_{\rm t}=\tfrac{89}{80}.
\end{equation*}
Fix the auxiliary pulse sufficiently narrow, then take \(r\) large.

The matrices of the two complementary blocks are bounded and have
determinant one. Their traces lie in a fixed compact subset of
\((-2,2)\), so their powers are uniformly bounded. The bounds for
each stage also control the partial propagators in virtual coordinates. For a trajectory that stays in the core and whose tilted
evaluations stay in the affine interior of the prescribed cell,
the cell center contributes only to the constant term of the force
during A. The homogeneous
matrices are thus common to all cells. The first profile starts
strictly after the initial endpoint, and the last free interval
provides the final gap.

For bounded virtual coordinates, the variation of the amplification
coordinate during A is \(O(\mathsf S^{-2})\), and the slope correction
is \(O(\theta/\mathsf S)\). For sufficiently large \(r\), the sum
of these errors is smaller than any fixed positive entry margin.
This keeps the trajectory in the same cell for all slopes.
\end{proof}

\subsection{Trajectories with prescribed cell sequences}
\label{subsec:reference-trajectories}

For a train of cycles, we use the following coordinates at each
level \(j\). Let \(\mathsf S_j\) denote the squeeze
factor and \(\mathcal L_j\) the normalized duration of a cycle. Thus
one cycle occupies physical time \(\mathcal L_j/\Omega_j\).
The packet mass is denoted by \(M_j\). Relative to a center
\(Y\in C^{1,1}\), define the normalized coordinates
\begin{equation}\label{eq:ref-normalized-coordinates}
 Z_Y=\left((X-Y)/R_j,\;(V-Y')/p_j\right),
 \qquad p_j=\Omega_jR_j,
\end{equation}
in the basis \((e_3,d_j,-l_j)\). In these coordinates \(e_{x,1}\) and
\(e_{v,1}\) are the first position and velocity coordinate vectors in
\(\R^6\), both associated with \(e_3\) in physical space.
We obtain the virtual coordinates by applying the inverses of
the prescribed transverse and axial prefixes during the squeeze
and its inverse. The transverse prefix is constant
through gate A, and the axial prefix is the identity there. At the
cycle nodes and before the first cycle all prefixes are the identity,
so the virtual coordinates reduce to \(Z_Y\). We use these conventions
for reference and actual trajectories, with a common center and
coordinate change for the two branches.

Let \(\mathcal A_j\) denote the linear part of the exact affine
cycle map within a prescribed cell, and let \(\Lambda_j\) be its
positive unstable eigenvalue. Set
\begin{equation}\label{eq:ref-cycle-parameters}
 \mathfrak b_j=\frac{(\mathsf S_j)^2\mathcal L_j}{\Omega_j^2},
 \qquad
 \mathfrak c_j=\frac{\mathsf S_j\mathcal L_j}{\Omega_j^2}.
\end{equation}
Lemma~\ref{lem:single-reference-cycle} gives
\(\|\mathcal A_j^m\|\le C\Lambda_j^m\) for \(m\ge0\),
bounded partial propagators in virtual coordinates, and uniformly
elliptic complementary blocks. By the prefix bounds and the normalization, a virtual displacement of size \(d\) corresponds to position and velocity
displacements bounded by \(C\mathsf S_jR_jd\) and
\(C\mathsf S_jp_jd\), respectively.

\begin{lemma}[A trajectory for each cell sequence]
\label{lem:reference-survivors}
For all sufficiently large \(r_j\), let \(N\ge1\) and prescribe
integers \(b_0,\ldots,b_{N-1}\) with \(|b_m|\le\lfloor B_0/8\rfloor\).
There is a reference trajectory starting in a fixed normalized
prism and remaining in a fixed virtual core throughout the train.
Its virtual position in the amplification block at the \(m\)-th
entrance to gate A differs from \(b_m\) by less than \(1/4\).
All tilted evaluations during this gate lie in the affine interior
of that cell. The prism and core can be chosen with positive
margins independent of the sequence, \(N\), and \(j\).
\end{lemma}

\begin{proof}
Suppress \(j\). First extend the affine force of each prescribed
cell to the whole space. Write the resulting recurrence for the
amplification block at the cycle nodes as
\begin{equation*}
 Z_{m+1}=A Z_m-d b_m,\qquad x_m=\ell Z_m,\qquad \ell=(1,1).
\end{equation*}
Indeed the first unit interval acts by \(F_1\) on this block, and
the virtual coordinates remove the squeeze, so \(x_m\) is the
position at the entrance to A. By Lemma~\ref{lem:single-reference-cycle},
\begin{equation*}
 A=\begin{pmatrix}B_0&B_0+1\\B_0-1&B_0\end{pmatrix}
       +O(\mathsf S^{-2}),\qquad
 d=B_0(1,1)^{\mathsf T}+O(\mathsf S^{-2}).
\end{equation*}
Extend the word periodically. The affine node recurrence has a unique
\(N\)-periodic orbit since \(I-A^N\) is invertible. Put \(h_m=x_m-b_m\)
and \(t=\operatorname{tr}A>2\). Using \(A+A^{-1}=tI\) gives, with cyclic indices,
\begin{equation}\label{eq:cell-recurrence}
 t h_m-h_{m-1}-h_{m+1}
 =(\ell d-t)b_m+(1-\ell A^{-1}d)b_{m-1}+b_{m+1}.
\end{equation}
The expansions give \(t=2B_0+O(\mathsf S^{-2})\) and
\(|\ell d-t|+|\ell A^{-1}d|\lesssim\mathsf S^{-2}\).
At an index maximizing \(|h_m|\), \eqref{eq:cell-recurrence} yields
\begin{equation*}
 \|h\|_\infty\le
 \frac{(2+O(\mathsf S^{-2}))\lfloor B_0/8\rfloor}{t-2}<\tfrac14 .
\end{equation*}
The rows \(\ell=(1,1)\) and \(\ell A^{-1}=(1,-1)+O(\mathsf S^{-2})\)
evaluate \(Z_m\) at \(x_m\) and \(x_{m-1}-\ell A^{-1}d\,b_{m-1}\),
respectively. They are uniformly independent, so \(|Z_m|\le C_{B_0}\).

 Set the other two blocks to zero. Their offsets vanish.
The partial propagators and the bounded cell offsets control the
orbit between nodes. During A the position variation and the slope
shift are \(O(\mathsf S^{-2}+\theta/\mathsf S)\), so every tilted
evaluation stays in the affine region.

Choose the initial prism around the bounded entrance states. In units of
\(\mathsf S R\), the physical core and the annular hole can contain
all the reference paths and their tilted evaluations with a fixed
margin, by the prefix bounds. Since \(\mathsf S R=o(Q)\), the profiles
can be cut off at these radii while preserving the interior fields.
The extended paths thus solve the reference equations. A sufficiently
small fixed neighborhood of each path in the uniform virtual norm
lies in the core and retains a positive margin in every prescribed
cell. Indeed, during gate A a virtual displacement of size \(d\)
changes a tilted amplification position, in cell units, by at most
\(C(1+\theta/\mathsf S)d\). These margins are uniform in the word,
its length and the level.
\end{proof}

\subsection{Stability under a residual force}
\label{subsec:reference-stability}

We compare the perturbed motion with the homogeneous propagator over
the full train, up to any stopping time within a cycle.

\begin{lemma}[Stability over one cycle and a cycle train]
\label{lem:nu-cycle-stability}
Take the cycles of Lemma~\ref{lem:single-reference-cycle} with
$N\le4r$ and $P\sim r^a$, $a>1/3$. Denote the cycle matrix by
$\mathcal A$ and its unstable eigenvalue by $\Lambda$.
Suppose the residual force satisfies the following bounds in the region under consideration:
\begin{equation*}
 |F_{\rm res}(t,x)|\le C\mathsf S R,\qquad
 |F_{\rm res}(t,x)-F_{\rm res}(t,x')|
      \le C(|x-x'|+\xi).
\end{equation*}

Fix a cell sequence and its associated affine equations. Put $\mathfrak b=\mathsf S^2\mathcal L/\Omega^2$ and
$\mathfrak c=\mathsf S\mathcal L/\Omega^2$. As long as these bounds and the prescribed affine law hold along a path,
the correction to the affine motion
in virtual coordinates is at most $C\mathfrak b$ on a complete or
partial cycle. For two trajectories with the same affine equation and
residual force, let \(\Delta Z\) denote the difference of their phase-space
states in virtual coordinates. The difference of the corrections is at most
\begin{equation}\label{eq:ref-cycle-stability}
 C\mathfrak b\left(\sup_{\rm cycle}|\Delta Z|+\xi/R\right).
\end{equation}
An extra physical force of size at most $F$ adds a correction of
size at most $C\mathfrak c F/R$. With these scales $N\mathfrak b=o(1)$.

In normalized time \(s\) measured from the train entrance, let
\(m(s)=\lfloor s/\mathcal L\rfloor\), and denote by \(U(s,u)\) the
homogeneous propagator in virtual coordinates. Let \(d(s)\) denote the virtual
displacement of a pair with this homogeneous part, and write
\(\|d(s)\|\) for the supremum over pairs at time \(s\).
Assume the displacements are uniformly bounded on the interval under
consideration. Suppose the
remaining physical acceleration has magnitude at most
\(C\mathsf S R\|d(s)\|+F\) along each pair, for a constant \(F\ge0\).
On any initial portion of the train, including a final partial cycle,
\begin{equation}\label{eq:cycle-train-stability}
 \begin{aligned}
 \sup_s\Lambda^{-m(s)}\|d(s)\|
   &\lesssim \|d(0)\|+\mathfrak c F/R,\\
 \sup_s\Lambda^{-m(s)}\|d(s)-U(s,0)d(0)\|
   &\lesssim N\mathfrak b\|d(0)\|+\mathfrak c F/R .
 \end{aligned}
\end{equation}
\end{lemma}

\begin{proof}
Write \(\mathcal B(u)\), \(0\le u\le\mathcal L\), for the homogeneous
propagator from one cycle entrance. Its norm is uniformly bounded by
Lemma~\ref{lem:single-reference-cycle}. Its inverse is uniformly
bounded as well, since \(\det \mathcal B(u)=1\) in the normalized Hamiltonian
coordinates and the prescribed prefixes also have determinant one.
The homogeneous part is common to all cells. Factoring at the cycle
entrances and using \(\|\mathcal A^k\|\lesssim\Lambda^k\) gives,
for \(0\le u\le s\le N\mathcal L\),
\begin{equation*}
 U(s,u)=\mathcal B(s-m(s)\mathcal L)\,\mathcal A^{m(s)-m(u)}
          \mathcal B(u-m(u)\mathcal L)^{-1},\qquad
 \|U(s,u)\|\lesssim\Lambda^{m(s)-m(u)}.
\end{equation*}
In normalized time, a physical acceleration of size \(F\) contributes
at most \(C\mathsf S F/(\Omega^2R)\) to the virtual equation, by the
inverse prefix bound. On one cycle Duhamel's formula thus bounds its
contribution by \(C\mathfrak c F/R\), also on partial cycles.
Inserting \(C\mathsf S R\) gives the absolute bound \(C\mathfrak b\).
For a difference of residuals insert
\(C(\mathsf S R\sup_{\rm cycle}|\Delta Z|+\xi)\) to obtain
\eqref{eq:ref-cycle-stability}, since \(\mathfrak c\le\mathfrak b\).

On the time interval reached, set \(D=\sup_s\Lambda^{-m(s)}\|d(s)\|\).
For a displacement with the stated acceleration error, Duhamel's
formula over \([0,s]\) gives
\begin{equation*}
 \begin{aligned}
 \Lambda^{-m(s)}\|d(s)-U(s,0)d(0)\|
 &\lesssim \frac{\mathsf S}{\Omega^2R}
    \int_0^s\Lambda^{-m(u)}
        \bigl(\mathsf S R\|d(u)\|+F\bigr)\dd u\\
 &\lesssim N\mathfrak b D+\mathfrak c F/R .
 \end{aligned}
\end{equation*}
Here \(s\le N\mathcal L\) and
\(\int_0^s\Lambda^{-m(u)}\dd u\le\mathcal L/(1-\Lambda^{-1})\).
Since \(N\mathfrak b\lesssim r\log r/(\theta^2 P^3)=o(1)\) for
\(a>1/3\), adding the homogeneous contribution and taking the supremum
allows us to absorb \(CN\mathfrak b D\). This gives the first bound in
\eqref{eq:cycle-train-stability}. Substituting it in the last display
gives the second.
\end{proof}

\subsection{Cycle counts and parameter choices}
\label{subsec:nu-parameters}

The number of cycles at each level is determined by the required
gain on the displacement transferred from the next level. For
\(k=j+1\), set
\begin{equation}\label{eq:nu-transfer-scales}
 \mathcal F_j=\frac{M_kp_kT_j}{D_j^3},
 \qquad w_j=\frac{T_j^2\mathcal F_j}{R_j}.
\end{equation}
At \(j=J\) the same definition uses the reference scales of level
\(J+1\). Given \(G>1\), take \(N_j\) to be the smallest positive
integer satisfying
\begin{equation}\label{eq:nu-gain}
 G\le\Lambda_j^{N_j}w_j.
\end{equation}
The resulting cycle train begins at \(T_j\) and ends at
\(t_j^*=T_j+N_j\mathcal L_j/\Omega_j\).

\begin{lemma}[Cycle counts and parameter bounds]
\label{lem:parameter-compatibility}
Fix \(a\in(1/3,2/3]\) and set \(\mathfrak h=(3a-1)/4\).
Use the reference profiles, margins, and core widths of
Lemmas~\ref{lem:single-reference-cycle} and~\ref{lem:reference-survivors}
with \(B_0\) fixed as above. Fix \(c_\Omega,A_P,C_{\rm m}\)
before choosing \(G>1\) and \(C_h>0\). Then for sufficiently large
\(n_1\) the cycle counts and scales obey
\begin{equation}\label{eq:ref-parameter-bounds}
 \begin{gathered}
 G\le\Lambda_j^{N_j}w_j<\Lambda_jG,\qquad
 N_j\le4r_j,\qquad N_j\log\Lambda_j<5r_j,\\
 N_j\mathcal L_j/\Omega_j=o(T_j),\qquad
 N_j\mathfrak b_j=o(1),\qquad
 \mathfrak c_j/T_j^2=o(1),\qquad
 (\Omega_jT_j)^{-1}=o(1),\\
 T_j^2\sigma_jQ_j^2/D_j^2=o(1).
 \end{gathered}
\end{equation}
As \(n_1\to\infty\), the little-o estimates hold uniformly in
\(j\) and the finite-family cutoff. In particular,
\(t_j^*\le(1+\eta/2)T_j\), and the assumptions on the cycle count and
scales in Lemmas~\ref{lem:reference-survivors}
and~\ref{lem:nu-cycle-stability} hold. The fixed exponents also satisfy
\begin{equation}\label{eq:ref-exponent-margins}
 \begin{gathered}
 7+\omega-3\lambda_*+(7+\omega+1/5)\delta<2+3\lambda_*,
 \qquad \lambda_*(1+2\delta)>1,\\
 (6+\omega)(1+\delta)\delta-(\delta+1-\lambda_*)>\delta/5,\\
 \min\left\{(2\lambda_*-1)(1+\delta),\,1+2\lambda_*-\delta,\,
 12-[7+\omega-3\lambda_*+(7+\omega)\delta]\right\}>\delta/5 .
 \end{gathered}
\end{equation}
\end{lemma}

\begin{proof}
\emph{Step 1. Choice of the cycle count.}
The relation \(r_{j+1}=(1+\delta)r_j\) gives the leading exponential
orders of the transfer scales:
\begin{equation*}
 \begin{aligned}
 \log(1/\mathcal F_j)&=
      [7+\omega-3\lambda_*+(7+\omega)\delta]r_j+O(\log r_j),\\
 \log(1/w_j)&=
      [6+\omega-3\lambda_*+(7+\omega)\delta]r_j+O(\log r_j).
 \end{aligned}
\end{equation*}
It follows that \(w_j<G\) once \(n_1\) is large. Since \(N_j\)
is the smallest integer giving the prescribed gain, both gain bounds
hold, and \(N_j\le1+\log(G/w_j)/\log\Lambda_j\).
The coefficient of \(r_j\) in the second line is less than
\(4\log3\) and \(5\). By Lemma~\ref{lem:single-reference-cycle},
\(\Lambda_j>3\) and \(\Lambda_j\) is bounded above. These margins
give \(N_j\le4r_j\) and \(N_j\log\Lambda_j<5r_j\) for sufficiently
large \(n_1\), since the overshoot in \(N_j\log\Lambda_j\) is at
most \(\log\Lambda_j=O_{B_0}(1)\).

\emph{Step 2. Train duration and smallness bounds.}
Write \(d=N_j\mathcal L_j/\Omega_j\). Since \(N_j\mathcal L_j\lesssim
r_j\log r_j\) and \(\Omega_jT_j/(r_j\log r_j)\sim
\theta_j^2r_j^{\mathfrak h}/\log r_j\to\infty\), we have \(d=o(T_j)\).
The scales give \(\mathsf S_j^2/\Omega_j\sim r_j^{(1-3a)/2}=T_j^2\)
and \(\mathsf S_jT_j\sim\theta_jr_j^{1/2-\mathfrak h}\to\infty\)
since \(0<\mathfrak h\le1/4\). Thus \eqref{eq:ref-cycle-parameters} gives
\begin{equation}\label{eq:ref-time-margin}
 \begin{gathered}
 N_j\mathfrak b_j\sim dT_j^2=o(T_j^2),\qquad
 \mathfrak c_j/T_j^2\lesssim d/\mathsf S_j=o(T_j^2),\\
 \mathsf S_j/(\Omega_jT_j)\sim T_j/\mathsf S_j=o(T_j^2).
 \end{gathered}
\end{equation}
The final estimate in \eqref{eq:ref-parameter-bounds} is exactly
\(T_j^2\sigma_jr_j^{-20}=o(1)\) after substituting the scales.
All bounds are uniform for \(r_j\ge r_1\).
Finally the train duration implies \(t_j^*\le(1+\eta/2)T_j\) and
leaves a positive gap \(1-t_k^*/T_j\ge1-(1+\eta/2)e^{-H}>0\) for
\(k=j+1\), by the choice of \(\eta\).

\emph{Step 3. Exponent margins.} The inequalities in
\eqref{eq:ref-exponent-margins} follow by substituting
\(\lambda_*=0.99\), \(\omega=1/20\), and
\(0.0778<\delta<0.078\).
\end{proof}

We fix the constants required in Lemma~\ref{lem:explicit-seed}
before making the final choice of \(n_1\). We choose the finite
cutoff \(J\) after fixing all parameters.

\subsection{Reference cycle trains}
\label{subsec:reference-trains}

\begin{proposition}[Cycle gains and the number of cell sequences]
\label{prop:reference-cycle}
For either interaction sign and the scales of
Subsection~\ref{subsec:nu-scales}, the parameters can be chosen
independently of the trial data so that, with all gate phases zero,
the train at every level \(j\) satisfies
\begin{equation*}
 G\le\Lambda_j^{N_j}w_j<\Lambda_jG,\qquad
 t_j^*\le(1+\eta/2)T_j .
\end{equation*}
Each of the \(\mathfrak d^{N_j}\) cell sequences in
Lemma~\ref{lem:reference-survivors} has a reference trajectory
with the margins stated there. Uniformly in \(j\) and the cutoff,
\begin{equation*}
 \mathfrak d^{N_j}\Lambda_j^{-N_j}\ge e^{-\omega r_j/2}.
\end{equation*}
\end{proposition}

\begin{proof}
Lemma~\ref{lem:parameter-compatibility} gives the gain and duration
bounds, and Lemma~\ref{lem:reference-survivors} applies to every
sequence of length \(N_j\). By the strict inequality in the choice
of \(B_0\) and the convergence \(\Lambda_j\to\Lambda_\infty\),
increasing \(n_1\) gives \(\Lambda_j>\mathfrak d\) and
\begin{equation*}
 N_j\log(\Lambda_j/\mathfrak d)
 \le 5r_j\,\frac{\log(\Lambda_j/\mathfrak d)}{\log\Lambda_j}
 \le \omega r_j/2 .
\end{equation*}
\end{proof}

\section{Self-consistent realization and packet retention}
\label{sec:realization}

We approximate the reference fields of Proposition~\ref{prop:reference-cycle}
by finite self-consistent families at the scales of Section~\ref{sec:scales}.
We first construct a fixed point with packet masses at most \(M_j\)
using the normalization \eqref{eq:nu-packet-output}. We establish the
localization and field comparison estimates for this capped family.
A lower bound on the survivor volume then shows that the normalization gives
mass \(M_j\) at every level. Proposition~\ref{prop:fixed-point-retention}
collects these conclusions and the estimates for the paired solution
obtained by translating the last packet.

\subsection{Field bounds and characteristic flows}\label{subsec:nu-force}

For a finite trial family, \(\rho_j\) and \(E_j\) denote the spatial
density and field of beam \(j\), and \(E_{\rm p}\) denotes the
passive field, generated by the slow packets and inactive beams.
The constituent populations all evolve under the total field.
We first give a priori estimates along the characteristics.
Lemma~\ref{lem:finite-flow-continuity} constructs the flow
independently of these estimates.

\begin{lemma}[Field and impulse bounds]\label{lem:nu-impulse}
On \([0,U_1]\), let \(f\) be a compactly supported solution
transporting a finite trial family by a volume-preserving
characteristic flow. We allow the last packet to be translated
by at most \(d_{\rm p}D_J\). Then
\begin{equation*}
 \sup_{0\le t\le U_1}\|(1+|x|)^2 E_f(t,x)\|_{L^\infty_x}=o(1)
 \qquad(n_1\to\infty),
\end{equation*}
uniformly over these families, and the same bound holds for \(E_{\rm p}\).
Along every fast trajectory of level \(j\), including trajectories
in the fixed enlargement of the velocity shell, the field satisfies
\begin{equation*}
 \int_0^{U_1}|E_f(t,X(t))|\dd t\le \epsilon_F/P_j,
 \qquad \epsilon_F\longrightarrow0\quad(n_1\to\infty).
\end{equation*}
For \(t\notin I_k\), beam \(k\) stays at axial distance at least
\(c_\eta\max(t,T_k)P_k\) from every path starting from rest at
the origin with bounded acceleration. The lower bound required
on \(n_1\) may depend on the acceleration bound.

Assume in addition the following focusing condition, with a constant
uniform in the level and cutoff. For each \(j\) there is a path
\(Y:[0,U_j]\to\R^3\) with \(\operatorname{Lip}(Y)\le1\) such
that every initial label \((x_0,v_0)\) of beam \(j\) satisfies
\begin{equation*}\tag{F}\label{eq:beam-focus}
 |x_0+s v_0-Y(s)|\le C T_j/P_j
 \qquad\text{for some } |s-T_j|\le\eta T_j .
\end{equation*}
Then \(\|\rho_j(t)\|_\infty\lesssim P_j^{-1}\) for \(t\notin I_j\).
The slow packets and inactive beams together have uniformly bounded
spatial density, and
\begin{equation}\label{eq:nu-impulse}
 \|\rho_f(t)\|_\infty\lesssim t^{-3a/\mathfrak h}\qquad(0<t\le U_1).
\end{equation}
\end{lemma}

\begin{proof}
\emph{Step 1. Uniform field bound.}
Volume preservation gives \(0\le f\le1\). Stop at the first time
a trajectory from the initial support satisfies \(|V(t)-v_0|=1\),
or at \(U_1\) if this never occurs. At fixed cutoff the support is
compact and the flow is continuous. Up to this time \(t\le U_1\le1\),
the initial support boxes give
\begin{equation*}
 1+|y|\lesssim 1+|x_0|+|v_0|\lesssim1+|v_0|
 \lesssim 1+|v|=:w .
\end{equation*}

Fix \(0\le g\le f(t)\) and put \(m(v)=\int g(y,v)\dd y\).
For each velocity slice the Coulomb mass--density bound gives
\(\||K|*g(\cdot,v)\|_\infty\lesssim m(v)^{1/3}\), since \(g\le1\).
Indeed, splitting at radius \(m(v)^{1/3}\) gives this estimate whenever
the slice has positive mass. On the support of \(g\),
\((1+|x|)^2\lesssim |x-y|^2+w^2\). Thus
\begin{equation*}
 \begin{aligned}
 \|(1+|x|)^2(|K|*\rho_g)\|_\infty
 &\lesssim M_0(g)+\int w^2m(v)^{1/3}\dd v\\
 &\lesssim M_0(g)+\left(\int w^{13}m(v)\dd v\right)^{1/3},
 \end{aligned}
\end{equation*}
by H\"older's inequality, since \(w^{-7/2}\) is integrable in three
dimensions. For \(g=f(t)\) the right-hand side is \(o(1)\) by the
initial moment bound and the velocity increment, and controls the sum
of the absolute population fields.
Integrating this field bound up to the stopping time gives
\(|V(t)-v_0|=o(1)<1\), so the estimate holds throughout \([0,U_1]\).
For one beam the same bound is \(O(Q_j^{2/3}\poly(r_j))\) by
\eqref{eq:nu-mass}. The fast shells satisfy \(V(t)\cdot d_j\ge cP_j\)
and \(|V(t)|\lesssim P_j\), hence \(\|\rho_j(t)\|_\infty\lesssim P_j^3\).

\emph{Step 2. Impulse on a fast characteristic.}
The axial coordinate \(s=X(t)\cdot d_j\) increases at speed at least
\(cP_j\). This also holds on characteristics specified by a terminal
velocity in the enlarged shell, by Step~1. Since \(|X(t)|\ge|s|\),
the weighted field bound gives
\begin{equation*}
 \int_0^{U_1}|E_f(t,X(t))|\dd t
 \le \frac{o(1)}{cP_j}\int_{\R}\frac{\dd s}{(1+|s|)^2}
 \le \frac{\epsilon_F}{P_j},\qquad \epsilon_F=o(1).
\end{equation*}
Integrating the characteristic equations gives
\begin{equation*}
 |V(t)-v_0|\le\frac{\epsilon_F}{P_j},
 \qquad
 |X(t)-x_0-tv_0|\le\frac{t\epsilon_F}{P_j}.
\end{equation*}

\emph{Step 3. Axial separation from a moving center.} Consider an
inactive beam \(k\) and a path \(B\) starting from rest at the
origin with bounded acceleration. For a beam label put
\(s_0=-x_{0,2}/v_{0,2}\) in the frame of level \(k\).
The impulse estimate and \(|B(t)|\lesssim t^2\) give
\begin{equation*}
 \big|(X(t)-B(t))\cdot d_k-(t-s_0)v_{0,2}\big|
 \lesssim t^2+t\epsilon_F/P_k .
\end{equation*}
Since \(|s_0-T_k|\le\eta T_k\),
\(|t-s_0|\gtrsim_\eta\max(t,T_k)\) for \(t\notin I_k\). Taking \(n_1\)
large makes the error less than half the leading term and
proves the axial gap. This separation will also control the
spatial derivatives of the inactive beam fields on the slow
localization balls, where their sum is bounded by
\(C_\eta\sum_km_{J,k}^{\rm tr}/(T_kP_k)^3=o(1)\).

\emph{Step 4. Density of inactive beams.}
Fix \(j\) and \(t\notin I_j\). By \eqref{eq:beam-focus} and
Step~2, each label reaching \((x,v)\) at time \(t\) satisfies
\begin{equation*}
 x=Y(s)+(t-s)v+O\bigl((t+T_j)/P_j\bigr),
 \qquad |s-T_j|\le\eta T_j .
\end{equation*}
We use a comparison which also applies to the true crossing paths.
Fix a unit axis \(d\). Let \(X_1,X_2\) reach the same point at \(t\) with velocities
\(v_1,v_2\) of equal axial component. Suppose they pass within
\(b\) of \(Y\) at \(s_1,s_2\), \((X_i'-Y')\cdot d\ge cP\), and \(|X_i'-Y'|\le CP\) almost
everywhere between the two impact times. Put \(W=|\Delta X(s_1)-(s_1-t)(v_1-v_2)|\).
Equality of the axial velocities gives \(|\Delta X(s_1)\cdot d|\le W\),
so \(P|s_1-s_2|\lesssim b+W\). The upper speed bound then gives
\(|\Delta X(s_1)|\lesssim b+W\), hence
\begin{equation*}
 |s_1-t|\,|v_1-v_2|\lesssim b+W.
\end{equation*}
Apply this to the straight paths \(X_i(s)=x+(s-t)v_i\), with
\(b=C(t+T_j)/P_j\) by the preceding estimate and \(W=0\).
Since \(|s_1-t|\gtrsim t+T_j\), each transverse velocity fiber
has diameter \(O(P_j^{-1})\). Its area times the \(O(P_j)\) axial
width is \(O(P_j^{-1})\), and \(f\le1\) gives
\(\|\rho_j(t)\|_\infty\le C/P_j\). These bounds are summable
in \(j\). Together with the velocity support and phase-space
density bounds for the slow packets, they control the spatial
density of all inactive populations. If beam \(j\) is active,
the disjointness of the time windows ensures that its
contribution, bounded by \(CP_j^3\), is the only additional term. Since
\(t\sim T_j\) on \(I_j\), the relation between \(P_j\) and
\(T_j\) yields \eqref{eq:nu-impulse}.
\end{proof}

\begin{lemma}[Finite-family flows]
\label{lem:finite-flow-continuity}
Fix \(J\). Each nonnegative trial datum, including those in the
fixed enlarged support boxes used below, gives rise to a global
weak solution \(f\in C([0,\infty);L^1(\R^6))\). The solution conserves \(\Hc_\gamma\).
All populations are transported by the same characteristic flow,
and both the flow and its inverse preserve volume. For every
\(T>0\) and every \((x,v)\in\R^6\),
\begin{equation*}
 \sup_{0\le t\le T}|V(t,x,v)-v|\le C_T
\end{equation*}
uniformly in \(J\) and in the trial datum. On \([0,T]\), there are
a compact set \(\mathcal K_J\subset\R^6\) and a constant \(C_J\),
both allowed to depend on \(T\), such that
\begin{equation*}
 \supp f(t)\subset\mathcal K_J,\qquad \|\rho_f(t)\|_\infty\le C_J.
\end{equation*}
On this interval the solution is unique among nonnegative, narrowly
continuous finite-mass measure-valued solutions with the same
datum and uniformly bounded spatial density.

For fixed \(J,T\), if each initial population converges narrowly,
then the forward and inverse flows converge locally uniformly in phase
space, uniformly in \(t\in[0,T]\). The field of each population
converges uniformly on \([0,T]\times\R^3\). The support and density
bounds and the moduli of continuity of the flows on compact sets
are uniform over the families in the enlarged boxes.
\end{lemma}

\begin{proof}
\emph{Step 1. Global flows and a uniform velocity bound.}
For either sign, apply Lions and Perthame~\cite[Theorem~1 and
Corollary~3]{LP91VP} to the compactly supported datum \(f_0\).
All initial velocity moments are finite. If the initial velocity support
lies in \(B(0,V_0)\), then for each \(R,T>0\) the essential supremum in
the corollary's free-transport condition is bounded by
\(\|f_0\|_\infty\mathbf 1_{\{|v|\le V_0+RT\}}\) for \(0<t<T\).
Thus the global solution is continuous in \(L^1\), and \(\rho_f\) is
bounded on each finite time interval.

Fix \(T>0\). The mass and density bounds give a bounded field on
\([0,T]\) with spatial modulus \(Cd(1+|\log d|)\) for \(d\le1/2\), by
splitting the Coulomb integral at \(2d\) and \(1\).
Carath\'eodory existence and Osgood uniqueness give a continuous flow
for every phase-space point in both time directions.
The flows of the spatially mollified fields preserve volume since their
phase-space vector fields are divergence free. The common spatial modulus
gives uniform convergence of the mollified fields, and Osgood's inequality
then gives local uniform convergence of their flows in both time directions.
The inverse images of compact sets stay in a common compact set by the
field bound, so volume preservation passes to the limit.
The characteristic representation in~\cite[(17)]{LP91VP} identifies
\(f\) with the transport of \(f_0\) by this flow. The equality holds at
every time by \(L^1\) continuity, which for the transported density follows
by approximating \(f_0\) in \(L^1\) by continuous compactly supported functions.
The bounded field propagates compact support on \([0,T]\).
Transport by this flow gives the renormalization property and preserves
the phase-space bound. Each initial population is evolved by the same flow.

To check energy in our normalization, put \(j=\int vf\dd v\) and let
\(P\) be the \(L^2_x\) orthogonal projection onto gradient fields.
Compact support on \([0,T]\) gives \(j\in L^\infty_tL^2_x\).
The continuity equation gives \(\partial_tE_f=-\gamma Pj\), and testing
the kinetic equation with \(|v|^2/2\) cut off outside the support gives
\begin{equation*}
 \tfrac12\partial_t M_2(f)=\int E_f\cdot j\dd x
                    =-\tfrac{\gamma}{2}\partial_t\|E_f\|_2^2 .
\end{equation*}
Both energies are continuous by the common support and
Lemma~\ref{lem:nu-interpolation}. The identity and \eqref{eq:coercive}
therefore bound them uniformly in \(J\) and in the trial datum.
The common initial fifth moment and Lemma~\ref{lem:moment-field-input}
give \(\int_0^T\|E_f\|_\infty\dd t\le C_T\). Integrating the velocity equation
gives \(|V(t)-v|\le C_T\) for every label. The support and density bounds
are now uniform at fixed \(J,T\).

\emph{Step 2. Continuous dependence at fixed \(J,T\).}
Consider a sequence with narrowly converging initial populations. The
common support gives tightness and a uniform seventh moment.
By Lemma~\ref{lem:vp-compactness}, every subsequence of the total solutions
has a further subsequence converging to a solution with the limiting
datum. The limit inherits \(\|\rho\|_\infty\le C_J\) by testing the spatial
marginals, so uniqueness in \cite{Loe06Density} identifies it. Thus the total
fields converge uniformly for the full sequence.
Write \(\Phi_{t,s}^n,\Phi_{t,s}\) for the flows from \(s\) to \(t\).
Uniform mass and density bounds give all fields the same spatial
modulus \(C_J d(1+|\log d|)\) for \(d\le1/2\), by splitting the
Coulomb integral at \(2d\) and \(1\). Osgood's inequality applied to
the characteristic equations in either time direction now gives
locally uniform convergence of the flows, uniformly in both times.
Indeed the distance between trajectories from a common label is
bounded by \(T\|E_n-E\|_\infty\) plus the integral of this modulus
and the velocity difference. The same Osgood estimate gives a common modulus of continuity in the initial label.

For any initial population \(g_0^n\rightharpoonup g_0\) and
\(t_n\to t\), the transported measures
\((\Phi^n_{t_n,0})_\#g_0^n\) converge narrowly to
\((\Phi_{t,0})_\#g_0\) by uniform convergence on the compact initial
support. Lemma~\ref{lem:nu-interpolation} gives convergence of the
population fields along every such sequence, hence uniformly on
\([0,T]\) by continuity of the limiting field.
\end{proof}

\subsection{Crossing map and the capped fixed point}\label{subsec:nu-pulses}

For each trial family, define \(B\) and \(C_j\) as the characteristics
of the passive field \(E_{\rm p}\) starting at the positions \(0\)
and \(c_j\), respectively, with zero velocity. Lemma~\ref{lem:nu-impulse}
bounds the sum of the absolute field contributions uniformly on
\([0,U_1]\), so \(|C_j'(s)|\lesssim s\) and
\(|C_j(s)-c_j|\lesssim s^2\). For fixed \(J\), the population fields
have a common spatial log-Lipschitz modulus by
Lemma~\ref{lem:finite-flow-continuity}. The passive field is a sum
of these fields over a set of indices depending only on time.
Hence the paths are unique, belong to \(C^{1,1}\) and depend
continuously in \(C^1\) on the initial populations under narrow
convergence, by the same Osgood estimate.
In \eqref{eq:ref-normalized-coordinates}, we use \(C_j\) as the
center \(Y\) in the normalized coordinates.

At level \(j\) we prescribe the phase-space density on the moving
section at \((C_j(s)+b,C_j'(s)+u)\) by
\begin{equation}\label{eq:nu-beam}
 \Gamma_j(s,b,u)=
 \sum_\nu \Theta_{j,\nu}(s)\,
 \frac{F_{j,\nu}(u)}{\int F_{j,\nu}(\bar u)\dd\bar u}\,
 g_{j,\nu,w}(b),
 \qquad w=u_\perp/u_2 ,
\end{equation}
Here \(b\perp d_j\), \(u_2=u\cdot d_j\), and \(\nu\) ranges over
the disjoint gates of the cycle train. Both the annular profiles
and the profiles for gate A are supported in \(|b|\le CQ_j\).
The normalized velocity factor gives the prescribed slope
distribution. The time profiles \(\Theta_{j,\nu}\) have support
in \([T_j,(1+\eta/2)T_j]\) and stay at distance at least
\(c/\Omega_j\) from the endpoints of the cycle train.

\Needspace{7\baselineskip}
\begin{lemma}[Crossing map and beam mass]
\label{lem:nu-crossing}
Fix a trial family as in Subsection~\ref{subsec:nu-scales} and
\(1\le j\le J\). Each characteristic meeting the support of
\(\Gamma_j\) crosses the moving section exactly once. The
pullback of \(\Gamma_j\) to time zero, extended by zero, is an
admissible beam density in physical phase space and satisfies
\eqref{eq:beam-focus} with \(Y=C_j\). At fixed \(J\) it depends
continuously on the initial populations in the narrow topology.
The phase-volume element on the crossing domain is
\begin{equation}\label{eq:nu-flux}
 \dd x_0\dd v_0=u_2\,\dd s\,\dd b\,\dd u .
\end{equation}
Consequently, the beam mass is independent of the trial flow and
of \(J\ge j\), and satisfies
\begin{equation}\label{eq:nu-beam-mass-lower}
 m_j^{\rm out}=\int u_2\Gamma_j(s,b,u)\,\dd s\,\dd b\,\dd u
 \ \gtrsim\ \frac{\sigma_j Q_j^2 P_j}{\Omega_j}
 \ \ge\ \frac{Q_j^2}{\poly(r_j)} .
\end{equation}
\end{lemma}

\begin{proof}
\emph{Step 1. Crossing coordinates.} By Lemma~\ref{lem:nu-impulse},
the relative axial speed along any characteristic through the
support of \(\Gamma_j\) is at least \(cP_j\). This proves uniqueness
of the crossing. Integrating the characteristic equations gives
\begin{equation*}
 v_0=C_j'(s)+u+O(\epsilon_F/P_j),\qquad
 x_0=C_j(s)+b-sv_0+O(T_j\epsilon_F/P_j).
\end{equation*}
Since \(s\in[T_j,(1+\eta/2)T_j]\), \(|b|\lesssim Q_j=o(T_j/P_j)\)
and \(\sup_{t\le U_j}|C_j'(t)|\lesssim T_j\), this proves
\eqref{eq:beam-focus}. The velocity lies in the trial shell since
\(T_j+P_j^{-1}=o(\theta_jP_j)\). Using \(c_j\cdot d_j=0\) and
\(|C_j(s)-c_j|\lesssim T_j^2\) gives
\begin{equation*}
 -\frac{x_0\cdot d_j}{v_0\cdot d_j}
 =s+O(T_j^2/P_j+T_j/P_j^2),\qquad |x_0|\le3T_jP_j.
\end{equation*}
Thus the pullback satisfies the initial support constraints.

\emph{Step 2. Flux through the section.}
For an initial label \(z\), let \(h_z(t)=(X(t,z)-C_j(t))\cdot d_j\),
with transverse displacement \(b_z(t)\) and relative velocity \(u_z(t)\).
For a continuous test \(\psi\) compactly supported in the enlarged
crossing domain and an axial unit-mass mollifier \(\eta_\epsilon\),
volume preservation at fixed \(t\) gives the exact identity
\begin{equation*}
 \iint \eta_\epsilon(h_z(t))h'_z(t)\psi(t,b_z(t),u_z(t))\dd t\dd z
 =\int u_2\psi(t,b,u)\dd t\dd b\dd u .
\end{equation*}
Indeed, in section coordinates \((h,b,u)\) one has \(h'=u_2\).
On each contributing trajectory change variables from \(t\) to \(h_z(t)\);
the axial speed is at least \(cP_j\). The time integral tends to
\(\psi\) at the unique crossing, extended by zero for other labels.
It is bounded by \(\|\psi\|_\infty\) on a common compact label set;
compact time support excludes endpoint terms. Dominated convergence
therefore proves \eqref{eq:nu-flux}.

\emph{Step 3. Continuity and mass.}
The initial beam measure is thus the pushforward of
\(u_2\Gamma_j\,\dd s\,\dd b\,\dd u\) by
\((s,b,u)\mapsto\Phi_{0,s}(C_j(s)+b,C_j'(s)+u)\).
These maps converge uniformly on the fixed section support by
Lemma~\ref{lem:finite-flow-continuity} and \(C^1\) convergence of the
centers. This gives narrow continuity and the mass formula.
In \eqref{eq:nu-beam} take each \(\Theta_{j,\nu}\ge0\), assigning the sign of the prescribed curvature to the spatial profile. Each velocity factor has unit mass,
\(u_2\sim P_j\), and every transverse profile has mass comparable
to \(c_\Omega\sigma_jQ_j^2\) by the shell mass identity. Hence
\begin{equation*}
 m_j^{\rm out}\sim P_j c_\Omega\sigma_jQ_j^2
             \sum_\nu\int\Theta_{j,\nu}(s)\dd s .
\end{equation*}
The sum is \(O(T_j)\) by boundedness and disjointness of the gates,
and is at least \(\Omega_j^{-1}\) from one unit-integral normalized
gate A. This gives both mass bounds. The phase-space cap follows
from the profile bounds and the choice of \(c_\Omega\).

\end{proof}

For each level \(j\) and each of its \(\mathfrak d^{N_j}\) cell
sequences \(\nu\), fix a reference path \(\widehat Z_\nu(t)\) from
Lemma~\ref{lem:reference-survivors} in virtual coordinates. These
paths depend only on the reference data. For a trial trajectory
with initial label \(z\), write \(Z_j(t,z)\) for its virtual state
in the frame of \(C_j\). The prescribed linear prefixes define these
coordinates for every trial path, including outside the core. Put
\begin{equation*}
 \operatorname{dist}_j(z)=\min_\nu\max_{T_j\le t\le t_j^*}
         |Z_j(t,z)-\widehat Z_\nu(t)|.
\end{equation*}
By Lemma~\ref{lem:reference-survivors}, choose \(d_0>0\) uniformly so
each closed \(3d_0\)-tube starts in the enlarged prism, stays in the
core and preserves every tilted cell margin.
Take a continuous \(0\le\chi\le1\) equal to one on \([0,d_0]\)
and zero on \([2d_0,\infty)\). Define
\begin{equation*}
 g_j^{\rm raw}(z)=\chi_j^0(z)\chi(\operatorname{dist}_j(z)),
\end{equation*}
where the smooth cutoff \(0\le\chi_j^0\le1\) is supported in the initial packet box
and equals one on the concentric box of half its radii.
The mass-capped packet output is
\begin{equation}\label{eq:nu-packet-output}
 g_j^{\rm out}=
 \frac{g_j^{\rm raw}}{\max\{1,M_j^{-1}\iint g_j^{\rm raw}\dz\}} .
\end{equation}

\begin{lemma}[A fixed point with capped packet masses]
\label{lem:provisional-fixed-point}
For every \(J\) there is a trial family whose beams are their
crossing outputs and whose packets are given by
\eqref{eq:nu-packet-output}. Each beam satisfies
\eqref{eq:beam-focus} with \(Y=C_j\). Let \(m_{J,j}\)
be the physical mass of beam \(j\). At the fixed point,
\(m_{J,j}=m_j^{\rm out}\) by \eqref{eq:nu-beam-mass-lower}. The
packet profiles satisfy \(0\le g_j\le1\), are initially supported
in their trial boxes, and have masses \(\iint g_j\dz\le M_j\).
\end{lemma}

\begin{proof}
At fixed \(J\), use the narrow topology on each compact initial
support \(K\). The measures \(0\le\mu\le\mathbf1_K\dd z\) satisfying
the mass cap form a nonempty convex metrizable compact set. The inequalities
are closed under testing against continuous nonnegative functions,
and bounded sets of positive measures on \(K\) are relatively compact.

The crossing outputs and \eqref{eq:nu-packet-output} define a
self-map of the finite product of these sets. Its beam components
are continuous by Lemma~\ref{lem:nu-crossing}. For the packet
components, Lemma~\ref{lem:finite-flow-continuity} and the \(C^1\)
convergence of the centers give uniform convergence of the virtual
paths on the fixed label boxes and train intervals. Distance to the finite
set of reference paths is \(1\)-Lipschitz in the uniform norm. Thus
the raw densities and their normalizations converge uniformly. The
Schauder--Tychonoff fixed point theorem gives the desired family.
\end{proof}

\subsection{Beam impulses and packet localization}\label{subsec:nu-slow-localization}

\begin{lemma}[Impulse and support of a crossing beam]
\label{lem:nu-section-force}
Let \(Y\) be a target path on an interval \(\mathcal I\subset[0,U_1]\).
For the source labels of beam \(i\), assume that the relative
coordinate \(e\cdot(X_i-Y)\) is monotone on \(\mathcal I\) with
speed at least \(cP_i\) along each trajectory, with a single unit
direction \(e\) shared by all source labels.
If the beam has trial mass \(m_{J,i}^{\rm tr}\), its impulse
along the target path satisfies
\begin{equation}\label{eq:nu-slow-impulse}
 \int_{\mathcal I}|E_i(t,Y(t))|\dd t
 \le C|\mathcal I|P_i^3Q_i+\frac{Cm_{J,i}^{\rm tr}}{P_iQ_i}.
\end{equation}
This hypothesis holds for paths \(Y\) of uniformly bounded speed
and for fast trajectories of level \(j<i\). At a capped fixed
point, the support of the beam lies in
\(|y|\le C(Q_i+\theta_i|x_\parallel|)\) for \(t\le U_i\), where
\(x=C_i(t)+x_\parallel d_i+y\) and \(y\perp d_i\).
\end{lemma}

\begin{proof}
\emph{Step 1. Impulse bound.}
If the projection \(y\mapsto e\cdot y\) of a positive measure \(\mu\)
has density bounded by \(A\), then for \(p>1\) and \(h>0\)
\begin{equation*}
 \int\max\{h,|x-y|\}^{-p}\dd\mu(y)
 \le A\int_\R\max\{h,|s|\}^{-p}\dd s
 =\frac{2pA}{p-1}h^{1-p}.
\end{equation*}
For each source trajectory take the time measure of \(X_i-Y\);
monotonicity gives \(A=(cP_i)^{-1}\). At \(p=2,h=Q_i\) the
far impulse is \(O(m_{J,i}^{\rm tr}/(P_iQ_i))\).
The near field is \(O(P_i^3Q_i)\) by the velocity support and
\(\int_{|y|<Q_i}|y|^{-2}\dd y=4\pi Q_i\).
We also record that if \(z\) is monotone with speed at least \(p>0\)
on an interval \(I\), then
\begin{equation*}
 \int_I |z(t)|^{-2/3}\dd t\lesssim p^{-2/3}|I|^{1/3}.
\end{equation*}
Indeed, at a point \(t_0\) minimizing \(|z|\) on the closed interval,
\(|z(t)|\ge p|t-t_0|\).

\emph{Step 2. Verification of the relative-speed condition.} For \(Y\) of uniformly
bounded speed, take \(e=d_i\). The source speed in this direction
dominates the bounded target speed for sufficiently large levels.
For a fast target of level
\(j<i\), take \(e=e_2\). The axial speed gap is
\(\gtrsim P_i\), by \(P_i/P_j\ge e^{0.075a}\), the
small shell widths and rotations, and Lemma~\ref{lem:nu-impulse}.

\emph{Step 3. Conical support at the fixed point.}
At the fixed point, Lemma~\ref{lem:nu-crossing} puts all transverse
impacts within \(O(Q_i)\) of the section center. Let \(s\) be the
crossing time. Axial monotonicity controls the time difference from the crossing.
The bound on the transverse speed then gives
\begin{equation*}
 |t-s|\lesssim |x_\parallel|/P_i,\qquad
 |y|\le C Q_i+\left|\int_s^t(V-C_i')_\perp\dd u\right|
       \lesssim Q_i+\theta_i|x_\parallel|.
\end{equation*}
This holds before and after the crossing.
\end{proof}

\begin{lemma}[Packet localization and the passive field]
\label{lem:nu-localization}
On \([0,U_1]\), for any trial family, every trajectory of a packet \(i\) that is
future at time \(t\) satisfies
\begin{equation*}
 |X(t)-B(t)-c_i|\le4d_{\rm p}D_i,\qquad
 |V(t)-B'(t)|\le4d_{\rm p}D_i/T_i .
\end{equation*}
On block \(m\), every nonfuture packet trajectory satisfies
\begin{equation*}
 |X(t)-B(t)|+T_m|V(t)-B'(t)|\le K D_m
\end{equation*}
with a fixed \(K\) independent of \(m\) and the cutoff \(J\).

Fix \(C_0\). For \(0\le t<L_{j-1}\) if \(j>1\), and for
\(0\le t\le U_1\) if \(j=1\), the passive field on
\(|x-B(t)|,|x'-B(t)|\le C_0D_j\) obeys
\begin{equation}\label{eq:nu-local-gradient}
 |E_{\rm p}(t,x)-E_{\rm p}(t,x')|
 \le o(1)|x-x'|+
 e^{-3\lambda_* r_j}\poly(r_j)(|x-x'|+\xi_j).
\end{equation}
Consequently, the section paths satisfy
\begin{equation}\label{eq:nu-center-localization}
 \sup_{t\le U_j}
 \bigl(|C_j(t)-B(t)-c_j|+T_j|C_j'(t)-B'(t)|\bigr)
 \le C T_j^2D_j .
\end{equation}
All these conclusions remain valid after an initial translation of
the last packet by \(h=o(D_J)\).
\end{lemma}

\begin{proof}
On each block \(m\) put \(\mathcal R_m=|X-B|+T_m|V-B'|\).
Stop at the first future-packet threshold in the statement or when a
nonfuture label reaches \(\mathcal R_m=K D_m\), for a fixed large \(K\).
At entry, packet \(m\) is in its future box, so its entry value is
\(O(D_m)\) independently of \(K\); all earlier nonfuture labels
contribute at most \(e^H K D_{m+1}=o(D_m)\). Before \(L_J\) all labels
are future. A last-packet translation \(o(D_J)\) fits within these margins.

\emph{Step 1. Passive force on the stopped interval.}
Fix \(i\) while all levels \(k<i\) are future. On any fixed ball
\(|x-B|\le C_0D_i\), the inactive beams have total field gradient
\(o(1)\) by the axial gaps in Lemma~\ref{lem:nu-impulse}.
The coarser packets are at distances \(\gtrsim D_k\), giving
\(\sum_{k<i} CM_k/D_k^3=o(1)\). The remaining packets have mass
\(O(M_i)\) and velocities within \(C_KD_i/T_i\) of \(B'\), by the
future boxes and the stopped block bound (the current index is at
least \(i\), if present). The sum of their spatial densities is
therefore at most \(e^{-3\lambda_*r_i}\poly(r_i)\). The bounded-density
Coulomb increment estimate with cutoff \(\xi_i=e^{-12r_i}\) gives
\eqref{eq:nu-local-gradient} on this ball: its logarithmic factor
\(1+|\log\xi_i|\) is absorbed by \(\poly(r_i)\).
This holds up to the entrance of block \(i-1\) if \(i>1\), and on
\([0,U_1]\) for \(i=1\), subject to the stopping time.

\emph{Step 2. Future packets.}
For a future label at level \(i\), \(|X-B|\lesssim D_i\);
thus the passive acceleration relative to \(B\) is \(o(D_i)\) by Step~1.
The active beam impulses before \(L_i\) total at most
\(\sum_{k>i}CT_kP_k^3Q_k=o(D_i/T_i)\) by
\eqref{eq:nu-slow-impulse}. Integrating up to \(t\le T_i\) gives
\begin{equation*}
 |V-B'|\le(d_{\rm p}+o(1))D_i/T_i,\qquad
 |X-B-c_i|\le(2d_{\rm p}+o(1))D_i,
\end{equation*}
strictly within both thresholds.

\emph{Step 3. Nonfuture packets and section centers.}
On block \(m\), take \(C_0\ge K\) in Step~1. The relative
acceleration is the passive increment plus the active beam field.
Over the part of the block reached, of length \(O(T_m)\),
\eqref{eq:nu-slow-impulse} and integration give
\begin{equation*}
 \sup\mathcal R_m
 \lesssim \mathcal R_m(L_m)+T_m^2P_m^3Q_m
 +\xi_m+o(1)T_m^2\sup\mathcal R_m .
\end{equation*}
The last term is absorbed, and \(T_m^2P_m^3Q_m=o(D_m)\).
The coefficient of the entry value is bounded independently of \(K\)
by direct integration. With \(K\) fixed sufficiently large and then
\(n_1\) large, no threshold can be reached. This also proves
\eqref{eq:nu-local-gradient} on its asserted interval.

Compare \(C_j\) and \(B\) while \(|C_j-B-c_j|\le D_j/10\).
Choose \(C_0\) so that both paths stay in the ball in
\eqref{eq:nu-local-gradient} throughout this interval. Their
acceleration difference is bounded by \(CD_j\). Integrating
from \((c_j,0)\) yields \eqref{eq:nu-center-localization} and
strictly improves the stopping bound, so the estimate holds
on the whole time interval.
\end{proof}

\subsection{Conical density and reference-field estimates}
\label{subsec:nu-cone-reference}

We take branch \(1\) to be the capped fixed point from
Lemma~\ref{lem:provisional-fixed-point}, with centers \(B,C_j\).
In comparisons, branch \(2\) has the same initial beams and
may include the last-packet translation of
Lemma~\ref{lem:nu-localization}. For \(\iota=1,2\), let
\(E^\iota\) and \(E_{\rm p}^\iota\) be the total and passive
fields. Write \(\rho_j^\iota,E_j^\iota\) for the density
and field of beam \(j\), and use
\(\rho_i^{\iota,\rm packet},E_i^{\iota,\rm packet}\) for the
density and field of packet \(i\). We use the section centers \(C_j=C_j^1\) and the normalized coordinates
of branch \(1\) for both branches. For paired initial labels write
\(\delta X=X^{2}-X^{1}\) and \(\delta V=V^{2}-V^{1}\); write
\(\Delta X\) and \(\Delta V\) for differences between two
labels within one family.

\begin{lemma}[Field estimates for a conical density]\label{lem:nu-angular-kernel}
Fix a time and choose coordinates in which the section is centered
at the origin and the beam axis is along \(x_2\). Suppose that \(\rho_j\) is supported in
an axial slab of length \(O(T_jP_j)\) about the section and that
\begin{equation}\label{eq:nu-envelope}
 \rho_j(t,x)\lesssim
 \frac{\sigma_jQ_j^2}{(Q_j+\theta_j|x_2|)^2}
 \mathbf 1_{\{|x_\perp|\le C(Q_j+\theta_j|x_2|)\}}.
\end{equation}
Set \(\ell_j(x)=Q_j+\theta_j|x_2|+|x_\perp|\).
For every \(0<\tau<1/2\),
\begin{equation}\label{eq:nu-angular}
 \begin{aligned}
 |E_j(x)|&\lesssim\frac{\sigma_jQ_j^2}{\ell_j(x)},\\
 \int_{|x-y|>\tau}\frac{\rho_j(y)}{|x-y|^3}\dd y
 &\lesssim \frac{\sigma_jQ_j^2}{\ell_j(x)^2}
 \bigl(1+|\log\tau|+\log(2+T_jP_j)\bigr).
 \end{aligned}
\end{equation}
For every \(s>0\), the mass in a ball satisfies
\begin{equation}\label{eq:nu-ball}
 \int_{B(x,s)}\rho_j(y)\dd y
 \lesssim \sigma_j Q_j^2\min\{s,s^3/\ell_j(x)^2\}.
\end{equation}
The constants are uniform when \(Q_j\) is replaced throughout by
any width in \((0,1]\). These bounds are invariant under translation
and rotation.
\end{lemma}

\begin{proof}
Write \(A=\sigma Q^2\), suppressing \(j\). By \eqref{eq:nu-envelope}
the axial marginal is \(O(A)\). For \(y\) in the support,
\(\ell(x)\lesssim Q+\theta|y_2|+|x-y|\); hence
\(\rho(y)\lesssim A/\ell(x)^2\) when \(|x-y|<c\ell(x)\) for a
fixed small \(c\). This proves \eqref{eq:nu-ball}: the marginal
gives \(O(As)\) at all radii, and the local density bound gives the
cubic estimate for \(s<c\ell(x)\).

For \(p=2,3\), integration over the level sets of the kernel bounds the integral on \(\{|x-y|>h\}\) by
\(p\int_h^\infty\mu(B(x,s))s^{-p-1}\dd s\), with \(h=0,\tau\),
respectively and \(\mu=\rho\,\dd y\). Splitting \eqref{eq:nu-ball}
at \(s=\ell(x)\) gives \(CA/\ell(x)\) and
\(CA\ell(x)^{-2}(1+\log_+(\ell(x)/\tau))\).
If \(\ell(x)>C(1+TP)\), the slab and cone put the support outside
\(B(x,c\ell(x))\); the linear ball bound then gives \(CA/\ell(x)^2\)
without the logarithm. This proves \eqref{eq:nu-angular}.

\end{proof}

We prove \eqref{eq:nu-envelope} by bounding the diameter of each transverse velocity fiber
in terms of the crossing coordinates.

\begin{lemma}[Conical density bound for a crossing beam]
\label{lem:nu-hit-fiber}
In any capped fixed point of Lemma~\ref{lem:provisional-fixed-point},
beam \(j\), \(1\le j\le J\), satisfies \eqref{eq:nu-envelope}
in the section coordinates centered at \(C_j(t)\) for
\(0\le t\le U_j\), and has axial support of length \(O(T_jP_j)\).
\end{lemma}

\begin{proof}
For \(t\in[0,U_j]\), all crossing times are at distance
\(O(T_j)\) from \(t\), and the relative axial speed is at most
\(CP_j\). The axial support therefore has length \(O(T_jP_j)\),
and the support cone follows from Lemma~\ref{lem:nu-section-force}.

\emph{Step 1. Force decomposition.}
Along two trajectories of beam \(j\), the force from levels
\(i<j\) has a difference bounded by \(H_j|\Delta X|\), where
\begin{equation*}
 H_j\lesssim\sum_{i<j}
 \left(\frac{(1+n_i)^6 m_{J,i}}{(T_iP_i)^3}
       +\frac{M_i}{D_i^3}\right)=o(1).
\end{equation*}
Write \(\zeta_k=(X_k-C_k)\cdot d_k\) for a beam trajectory.
The support cone of Lemma~\ref{lem:nu-section-force} and
\eqref{eq:nu-center-localization} give, for \(t\le U_k\),
\begin{equation*}
 X_k=B+c_k+\zeta_k d_k+
 O\bigl(Q_k+T_k^2D_k+\theta_k|\zeta_k|\bigr).
\end{equation*}
For a source in beam \(i<j\), the axial speed relative to \(C_i\) is
at least \(cP_i\) and its crossing time is at least \(T_i\).
Since \(t\le U_j\le(1+2\eta)e^{-H}T_i\), we have
\(|\zeta_i|\gtrsim T_iP_i\). Put \(\alpha=|\phi_i-\phi_j|<\pi/2\).
For any signed axial coordinates, squaring gives
\begin{equation*}
 |\zeta_i d_i-\zeta_j d_j|
 \ge \sin(\alpha/2)(|\zeta_i|+|\zeta_j|).
\end{equation*}
Projecting onto the horizontal plane removes \(c_i-c_j\).
Since \(\alpha\gtrsim H\theta_0/(1+n_i)^2\), the choice of \(c_\theta\)
absorbs the two aperture errors. The widths \(Q_k+T_k^2D_k\),
\(k=i,j\), are \(o(\alpha T_iP_i)\) by the scale definitions.
This gives separation \(\gtrsim T_iP_i/(1+n_i)^2\).

For a source in packet \(i<j\), the future-packet bound of
Lemma~\ref{lem:nu-localization} places it within \(4d_{\rm p}D_i\)
of \(B+c_i\). Since \(c_i-c_j\perp d_j\) and \(|c_i-c_j|\ge D_i\),
\begin{equation*}
 |c_i-c_j-\zeta_j d_j|\ge (D_i+|\zeta_j|)/\sqrt 2 .
\end{equation*}
Subtracting \(4d_{\rm p}D_i\) and the level-\(j\) error above gives
separation \(\gtrsim D_i\), since \(Q_j+T_j^2D_j=o(D_i)\). With \(x,x'\) the two target positions
relative to a source, use the Coulomb kernel inequality
\begin{equation*}
 |K(x)-K(x')|\lesssim |x-x'|\bigl(|x|^{-3}+|x'|^{-3}\bigr).
\end{equation*}
Indeed, if \(|x-x'|\le\tfrac12\min(|x|,|x'|)\), use the kernel
derivative along the segment; otherwise use the absolute kernel bound.
Integrating over the sources with the preceding separation bounds
gives the stated coefficient \(H_j\).

For finer beams \(i>j\), use absolute impulse bounds.
Summing \eqref{eq:nu-slow-impulse} along a fast trajectory of
level \(j\) over \(0\le t\le U_j\) gives
\begin{equation*}
 T_j\sum_{i>j}\int_0^{U_j}|E_i(t,X_j(t))|\dd t
 \le e^{-\lambda_*r_{j+1}}\poly(r_j)=o(Q_j).
\end{equation*}
The integral also accounts for times after the source windows.
The total impulse from packets of index at least \(j\) is
\(o(Q_j/T_j)\), by the mass and velocity bounds used in
\eqref{eq:nu-local-gradient}.

\emph{Step 2. Comparison of crossing coordinates.}
Fix two labels with the same position and axial velocity at time
\(t\). Denote their crossing times by \(s,s'\) and put
\(\ell=|s-t|\). On the interval \(\mathcal I\) between \(s\) and
\(t\), write \(H_j|\Delta X|+F\) for the acceleration bound of
Step~1, with \(F\ge0\) the sum of the absolute force contributions.
With \(D=\sup_{\mathcal I}|\Delta X|\), integration gives
\begin{equation*}
 \sup_{u\in\mathcal I}|\Delta X(u)-(u-t)\Delta V_\perp(t)|
 \le \ell^2 H_jD+\ell\int_{\mathcal I} F=:W .
\end{equation*}
Apply the crossing comparison in Step~4 of Lemma~\ref{lem:nu-impulse}
with \(Y=C_j\), \(b=CQ_j\) and the error bounded by \(W\) above.
Both relative axial speeds are at least \(cP_j\), and the relative
speeds are at most \(CP_j\). Hence
\(\ell|\Delta V_\perp(t)|\lesssim Q_j+W\).
Since \(D\le\ell|\Delta V_\perp(t)|+W\) and \(\ell^2H_j=o(1)\),
we can absorb the term containing \(D\) and obtain
\begin{equation}\label{eq:nu-crossing-comparison}
 \ell|\Delta V_\perp(t)|\lesssim Q_j+\ell\int_{\mathcal I}F .
\end{equation}

\emph{Step 3. Recovering the prescribed width.}
If the right-hand side of \eqref{eq:nu-crossing-comparison} is \(O(q)\)
uniformly, \(Q_j\le q\le1\), then \(P_j\ell\sim|x_\parallel|\)
and the velocity aperture give
\begin{equation*}
 |\Delta V_\perp(t)|\lesssim
 \frac{\theta_j P_j q}{q+\theta_j|x_\parallel|}.
\end{equation*}
This also holds at the section by the aperture alone. Squaring the
diameter bound, multiplying by the \(O(P_j)\) axial velocity width,
and using the support cone gives \eqref{eq:nu-envelope} at width \(q\).

By Step~1 and the single-beam field bound
\(\|E_j^1\|_\infty\lesssim Q_j^{2/3}\poly(r_j)\) from
Lemma~\ref{lem:nu-impulse}, such a width is
\(q=Q_j^{2/3}\poly(r_j)\), with the polynomial chosen large enough.
At this width Lemma~\ref{lem:nu-angular-kernel} gives
\begin{equation*}
 |E_j^1(t,x)|\lesssim \frac{\sigma_j q^2}{q+\theta_j|x_\parallel|}
 \le \sigma_j q^{5/3}(\theta_j|x_\parallel|)^{-2/3}
\end{equation*}
up to a fixed factor. The axial speed along a beam trajectory is
at least \(cP_j\). The time integral estimate of
Lemma~\ref{lem:nu-section-force} therefore bounds its self-impulse,
multiplied by \(T_j\), by \(Q_j^{10/9}\poly(r_j)=o(Q_j)\).
Step~1 bounds the remaining impulses. The same diameter estimate now
applies with \(q=Q_j\), proving \eqref{eq:nu-envelope}.

\end{proof}

In the section coordinates \(x=C_j(t)+y+x_\parallel d_j\),
write \(u\) for velocity relative to \(C_j'(t)\) and set
\(w=u_\perp/u_2\) on the velocity support of the beam. Define the
reference density and its Coulomb field on all of \(\R^3\) by
\begin{equation*}
 \rho_{j,\rm ref}(t,x)=\int_{\R^3}\Gamma_j(t,y-wx_\parallel,u)\dd u,
 \qquad E_{j,\rm ref}(t,x)=\gamma(K*\rho_{j,\rm ref}(t,\cdot))(x).
\end{equation*}
The integrand is extended by zero off the velocity support. The density
is bounded and its mass per unit axial length is \(O(\sigma_jQ_j^2)\)
by transverse translation in each velocity section. Local integrability
of \(K\) and integration of the axial tail against \(|x_\parallel-x'_\parallel|^{-2}\)
give absolute convergence. In the common inner region the tilted fields
are given by the potentials of Lemmas~\ref{lem:annular-profiles}
and~\ref{lem:single-reference-cycle}. Their average gives the prescribed
cycle law on each common affine cell.

\begin{lemma}[Comparison with the reference field]
\label{lem:nu-reference-error}
In the capped fixed point of Lemma~\ref{lem:provisional-fixed-point},
fix \(1\le j\le J\) and \(t\in I_j\). For any \(x,x'\) with
\begin{equation*}
 |(x-C_j(t))\cdot d_j|,\ |(x'-C_j(t))\cdot d_j|
 \le \tfrac12 e^{-3r_j/4},
\end{equation*}
we have
\begin{equation}\label{eq:nu-tilt}
 |E_j^{1}-E_{j,\rm ref}|\le C e^{-6r_j/5},\qquad
 |\Delta_{x,x'}(E_j^{1}-E_{j,\rm ref})|
 \le C e^{-r_j/5}(|x-x'|+\xi_j),
\end{equation}
where \(\Delta_{x,x'}F=F(x)-F(x')\). For \(t\in I_j\setminus(T_j,t_j^*)\),
the time profiles vanish and \eqref{eq:nu-tilt} applies
directly to \(E_j^1\). The residual \(\mathcal E_j=E^1-C_j''-E_{j,\rm ref}\)
satisfies, for almost every \(t\in I_j\) and
\(|x-C_j(t)|,|x'-C_j(t)|\le C\mathsf S_jR_j\),
\begin{equation}\label{eq:nu-ref}
 |\mathcal E_j(t,x)|\le C\mathsf S_jR_j,\qquad
 |\mathcal E_j(t,x)-\mathcal E_j(t,x')|
 \le C(|x-x'|+\xi_j).
\end{equation}
\end{lemma}

\begin{proof}
\emph{Step 1. Density error in the slab.} Set \(L=e^{-3r_j/4}\) and
restrict to \(|x_\parallel|\le L\). By
Lemma~\ref{lem:nu-crossing}, the true beam factor is
\(\Gamma_j(s,b,u_s)\) in the crossing variables. Along the trajectory
put \(U(\tau)=V(\tau)-C_j'(\tau)\), so \(u=U(t)\), \(u_s=U(s)\).
Since the axial coordinate vanishes at the crossing,
\begin{equation*}
 b-(y-wx_\parallel)
   =\int_t^s \bigl(U_\perp(\tau)-wU_2(\tau)\bigr)\dd\tau .
\end{equation*}
The integrand vanishes at \(t\) by the definition of \(w\). The bounded
relative acceleration and the axial speed bound \(|U_2|\gtrsim P_j\)
of Lemma~\ref{lem:nu-impulse} therefore give
\begin{equation*}
 |s-t|+|u_s-u|\lesssim L/P_j,\qquad
 |b-(y-wx_\parallel)|\lesssim (L/P_j)^2.
\end{equation*}
The comparison applies where either factor is nonzero. When
only the reference factor is nonzero, there is a crossing
within \(O(L/P_j)\) of \(t\) by axial monotonicity, and it is
inside the enlarged time interval. Use the smooth zero
extensions in the independent variables \((s,b,u)\). At fixed \(b\), the time and velocity derivatives are bounded
by polynomial factors. The transverse impact derivatives are bounded by
\(R_j^{-1}\poly(r_j)\). The crossing estimates give
\begin{equation*}
 \begin{aligned}
 A&:=\sup_{y,\,|x_\parallel|\le L}\left|\int\bigl(\Gamma_j(s,b,u_s)
                  -\Gamma_j(t,y-wx_\parallel,u)\bigr)\dd u\right|\\
 &\lesssim \poly(r_j)\left(\frac{L}{P_j}
                      +R_j^{-1}\frac{L^2}{P_j^2}\right)
 \le e^{-r_j/2}\poly(r_j).
 \end{aligned}
\end{equation*}
The polynomial factor includes the velocity integration volume.
In the slab both supports lie in a ball of radius \(CL\) about the
section center. Uniformly in the target, integrating the absolute
Coulomb kernel on this ball costs \(O(L)\). Splitting its difference
at \(\max\{\xi_j,2|x-x'|\}\) gives an increment bounded by
\(CA(1+|\log\xi_j|)(|x-x'|+\xi_j)\); the field itself is \(O(AL)\).

\emph{Step 2. Field estimate outside the slab.}
Both axial marginals are \(O(\sigma_jQ_j^2)\), by
\eqref{eq:nu-envelope} for the true beam and transverse translation
of each velocity section for the reference beam. The entire
inner half-slab is at distance at least \(L/2\) from the exterior
sources. Lemma~\ref{lem:nu-section-force} with \(h=L/2\) and
\(p=2,3\) gives the far field and gradient bounds
\(C\sigma_jQ_j^2/L\) and \(C\sigma_jQ_j^2/L^2\). Thus
\begin{equation*}
 \begin{aligned}
 |E_j^1-E_{j,\rm ref}|&\lesssim AL+\sigma_jQ_j^2/L\\
 &\lesssim\poly(r_j)\left(e^{-5r_j/4}
                         +e^{-(2\lambda_*-3/4)r_j}\right),\\
 |\Delta_{x,x'}(E_j^1-E_{j,\rm ref})|
 &\lesssim\bigl[A(1+|\log\xi_j|)+\sigma_jQ_j^2/L^2\bigr]
                        (|x-x'|+\xi_j)\\
 &\lesssim\poly(r_j)\left(e^{-r_j/2}
                         +e^{-(2\lambda_*-3/2)r_j}\right)
                        (|x-x'|+\xi_j).
 \end{aligned}
\end{equation*}
The strict inequalities \(2\lambda_*-3/4>6/5\) and
\(2\lambda_*-3/2>1/5\) give \eqref{eq:nu-tilt}.

\emph{Step 3. Residual field in the moving frame.} On \(I_j\), the
center satisfies \(C_j''=E_{\rm p}^{1}(t,C_j)\) almost
everywhere. The residual is therefore the sum of the beam
error and the passive-field increment from \(C_j\) to the
target point. By \eqref{eq:nu-center-localization}, the core
lies inside the ball of \eqref{eq:nu-local-gradient}.
Combining that estimate with \eqref{eq:nu-tilt} and
\(\xi_j=o(R_j)\) proves \eqref{eq:nu-ref}.
\end{proof}

\subsection{Survivor sets and prescribed packet masses}
\label{subsec:nu-survivor-volume}

Use the normalized coordinates \eqref{eq:ref-normalized-coordinates}
centered at \(C_j\), with the prescribed prefix removed within each
cycle. At a cycle node the phase-volume factor is \(R_j^3p_j^3\).
A displacement of norm \(d\) in virtual coordinates bounds the
physical position and velocity differences by \(C\mathsf S_jR_jd\)
and \(C\mathsf S_jp_jd\), respectively. By \eqref{eq:ref-parameter-bounds}, \(N_j\mathfrak b_j=o(1)\).

\begin{lemma}[Survivor volume for the self-consistent flow]
\label{lem:survivor-volume-transfer}
In any capped fixed point of Lemma~\ref{lem:provisional-fixed-point},
for each \(1\le j\le J\) there is a measurable set \(\mathcal G_j\)
of physical phase-space states at time \(T_j\) with volume at least
\(cR_j^3p_j^3e^{-\omega r_j/2}\). Each trajectory from this set
lies within \(d_0\) of a single reference path in the uniform
virtual norm. Its path cutoff equals one, and it stays in the
core with a positive cell margin during every passage through gate A.
\end{lemma}

\begin{proof}
\emph{Step 1. Shooting along the unstable fibers.}
Fix a cell sequence \(\nu\) and its reference path \(\widehat Z_\nu\). Write
\(e_{\rm u}\pi_{\rm u}\) for the projection onto the unit unstable
direction along the invariant complement. For \(\zeta\in\ker\pi_{\rm u}\),
\(|\zeta|\le\delta_0\), start at displacement \(\zeta+qe_{\rm u}\),
\(|q|\le2\delta_0\). After each true cycle from the current node,
clip only the unstable coordinate of the displacement from
\(\widehat Z_\nu\) to \([-2\delta_0,2\delta_0]\).

The complementary displacement through node \(m\) is
\(O(\delta_0+m\mathfrak b)\): the complement has bounded powers and
each cycle adds \(O(\mathfrak b)\) by \eqref{eq:nu-ref} and
Lemma~\ref{lem:nu-cycle-stability}. Inductively these bounds hold
throughout the train, since the bounded partial propagators keep the
next cycle within \(C(\delta_0+N\mathfrak b)<d_0\) up to any first
exit. Here we choose \(\delta_0\) small and then \(n_1\) large.

Before clipping, the unstable update is \(u\mapsto\Lambda u+O(\mathfrak b)\).
Since \(\Lambda>3\), either clipped endpoint persists at every later node.
The final coordinate is continuous in \(q\) and takes opposite endpoint
values at \(q=\pm2\delta_0\). Between its last hit of \(-\delta_0\)
before its first hit of \(+\delta_0\) and that first hit, it lies in
\([-\delta_0,\delta_0]\). Denote this interval by \(\mathcal I_N\).
No path from it was clipped, so all are true trajectories.

\emph{Step 2. Width and volume.}
All paths from \(\mathcal I_N\) follow the prescribed cells. For the two
endpoint paths the residual difference is bounded by
\(C(\mathsf S R|\Delta Z|+\xi)\) by \eqref{eq:nu-ref}. Let \(\Delta Z_N\)
denote their virtual phase-space difference at the final cycle node.
Then \eqref{eq:cycle-train-stability} gives
\begin{equation*}
 2\delta_0=|\pi_{\rm u}\Delta Z_N|
 \le C\Lambda^N\bigl(|\mathcal I_N|+\mathfrak c\,\xi/R\bigr).
\end{equation*}
Here \(\|\pi_{\rm u}\|\) is uniformly bounded by transversality, and
\(\Lambda^N\mathfrak c\,\xi/R=o(1)\) since \(N\log\Lambda<5r\),
\(\xi=e^{-12r}\), \(R=e^{-r}/r\) and \(\mathfrak c\) is at most polynomial in \(r\). Thus
\(|\mathcal I_N|\ge c\Lambda^{-N}\), uniformly in \(\zeta\) and the cell sequence.

Let \(\mathcal G_\nu\) consist of the normalized states at \(T_j\)
whose true trajectories stay within \(d_0\) of \(\widehat Z_\nu\)
in the uniform virtual norm. This set is closed by continuity of the
flow on the compact train interval. In the coordinates
\(\widehat Z_\nu(T_j)+\zeta+q e_{\rm u}\), the volume element is
\(\|\pi_{\rm u}\|^{-1}\dd\zeta\dd q\), with \(\dd\zeta\) Euclidean
volume on \(\ker\pi_{\rm u}\). The stable and unstable directions
are uniformly transverse by Lemma~\ref{lem:single-reference-cycle},
so \(\|\pi_{\rm u}\|\) is uniformly bounded.
On each fiber over the five-dimensional ball of Step~1,
the section of \(\mathcal G_\nu\) has length at least
\(c\Lambda^{-N}\). Fubini's theorem applied to this measurable set
gives \(|\mathcal G_\nu|\ge c\Lambda^{-N}\).

Distinct sequences prescribe different cells at some entrance,
so the sets \(\mathcal G_\nu\) are pairwise disjoint. There are
\(\mathfrak d^N\) sequences.
By Proposition~\ref{prop:reference-cycle},
\begin{equation*}
 \Bigl|\bigcup_\nu\mathcal G_\nu\Bigr|
 \ge c(\mathfrak d/\Lambda)^N\ge c e^{-\omega r/2}.
\end{equation*}
Let \(\mathcal G_j\) be the physical phase-space image of
\(\bigcup_\nu\mathcal G_\nu\) under the inverse of the normalization
\eqref{eq:ref-normalized-coordinates} at \(t=T_j\) with center \(C_j\).
The prefixes are the identity at entry, so the phase-volume factor
\(R_j^3p_j^3\) gives the stated lower bound on \(|\mathcal G_j|\).
\end{proof}

For the paired comparison, fix the cutoff $J$ and choose $C_h>0$
as in Lemma~\ref{lem:parameter-compatibility}. Set
\begin{equation}\label{eq:nu-seed-range}
 s_j=\gamma^{j-1},\qquad \varepsilon_j=r_j^{-1},\qquad
 0\le h\le C_hR_J\Lambda_J^{-N_J}\varepsilon_J.
\end{equation}
For an unshifted family with packet profiles $g_j$, translate
the last packet by replacing $g_J(x,v)$ with $g_J(x-hs_Je_3,v)$.
Keep every other initial profile fixed. When both flows are defined,
pair the trajectories of packet $J$ by shifting its initial
labels by $hs_Je_3$. Write $\delta Z_j(t,z)$ for the difference
of the paired trajectories in the virtual coordinates of the
unshifted frame $C_j$.
Use the normalization and common prefixes of
\eqref{eq:ref-normalized-coordinates}, with the identity
prefix before $T_j$. Define the maximum displacement and
stopping time by
\begin{equation}\label{eq:nu-packet-stop}
 \begin{aligned}
 a_j(t)&=\sup_{\substack{z\in\supp g_j\\0\le u\le t}}|\delta Z_j(u,z)|,\\
 \tau_j&=\min\!\left\{t_j^*,\,
       \inf\{t\in[0,t_j^*]:a_j(t)\ge\varepsilon_j\}\right\},
 \end{aligned}
\end{equation}
where $\inf\varnothing=+\infty$.

\begin{proposition}[Self-consistent families with prescribed packet masses]
\label{prop:fixed-point-retention}
For each cutoff $J$, there is an unshifted fixed-point
family $f_J^{1}$ as in Lemma~\ref{lem:provisional-fixed-point}
on $[0,U_1]$ with the prescribed beam crossing values and
packet masses $\iint g_j\dz=M_j$ for $1\le j\le J$.
The core residual satisfies \eqref{eq:nu-ref}, and every
retained label of packet $j$ obeys
\begin{equation}\label{eq:nu-packet-preparation}
 \sup_{0\le t\le T_j}\bigl(|X(t)-C_j(t)|
        +T_j|V(t)-C_j'(t)|\bigr)\lesssim R_j+T_jp_j.
\end{equation}
During the cycles every retained trajectory stays within
$C\mathsf S_jR_j$ of $C_j(t)$ and has a positive cell margin
in each passage through gate A. At $t_j^*$ the velocity of each retained trajectory differs from
$C_j'(t_j^*)$ by at most $Cp_j$.

For every $h$ in \eqref{eq:nu-seed-range}, the translated data
admit a self-consistent solution $f_J^{2}$ on $[0,U_1]$.
For sufficiently large $n_1$ we have $a_j(0)<\varepsilon_j$
for all $j\le J$. If $\tau_j\ge T_j$, the paired trajectories
stay within $C\mathsf S_jR_j$ of $C_j(t)$ on $[T_j,\tau_j]$
and occupy the same cell for every slope during each passage
through gate A. If $\tau_j=t_j^*$, the endpoint velocity
bound at $t_j^*$ holds for both.

Once the design parameters, $G$, and $C_h$ have been fixed, the
constants and the lower bound required on $n_1$ are independent of
$j$, $J$, and the allowed $h$.
\end{proposition}

\Needspace{5\baselineskip}
\begin{proof}
Take the unshifted family from
Lemma~\ref{lem:provisional-fixed-point}. Its residual satisfies
\eqref{eq:nu-ref} by Lemma~\ref{lem:nu-reference-error}.

\emph{Step 1. Backward localization.} Evolve the states in the enlarged
normalized prism at \(T_j\) backward in the frame of \(C_j\).
Stop the backward flow at the boundary of the ball of radius
\(D_j/10\) about the same center. In the ball, \eqref{eq:nu-local-gradient} bounds
the passive relative force by \(C(|X-C_j|+\xi_j)\).
For the earlier active beams, use the density bound of
Lemma~\ref{lem:nu-hit-fiber} and transverse separation in
\eqref{eq:nu-angular} to obtain the field bound
\(\sum_{k>j}C\sigma_kQ_k^2/D_j\le e^{-\lambda_*(1+2\delta)r_j}
\poly(r_j)=o(R_j)\). On \(I_j\) before \(T_j\),
\(D_j=o(e^{-3r_j/4})\), so \eqref{eq:nu-tilt} gives
\(|E_j^1|\lesssim e^{-6r_j/5}=o(R_j)\) throughout the stopping ball.
We use the following elementary estimate here and in
the two drift estimates below. On an interval of length \(d\)
with endpoint \(t_0\), take suprema over labels and times, using the essential supremum
in time for accelerations. If
\(\|W''-P\|\le L\|W\|+F\) and \(Ld^2\le1\), Taylor's formula
from \(t_0\) gives
\begin{equation*}
 \|W''-P\|\le 2F+2L\bigl(\|W(t_0)\|+d\|W'(t_0)\|
                               +\tfrac12 d^2\|P\|\bigr).
\end{equation*}
Indeed, the double integral of \(W''\) has norm at most
\(\tfrac12d^2(\|P\|+\|W''-P\|)\). Apply the estimate backwards
with \(W=X-C_j\), \(P=0\), \(F=o(R_j)+O(\xi_j)\), and \(d\le T_j\).
The endpoint bounds \(O(R_j)\), \(O(p_j)\) for position and velocity
give \(\|W''\|\lesssim R_j+T_jp_j\), hence
\(\|W\|+T_j\|W'\|\lesssim R_j+T_jp_j\). The bound
\(R_j+T_jp_j=o(D_j)\) rules out exit. At time zero the center
satisfies \(C_j(0)=c_j\) and \(C_j'(0)=0\), so the preimages
lie in the interior box where the initial cutoff is one.
This applies to the states in Lemma~\ref{lem:survivor-volume-transfer}
and to every retained label, since its path starts in the enlarged prism.

\emph{Step 2. Exact packet masses.}
Pull \(\mathcal G_j\) back to time zero by the characteristic flow.
The path cutoff equals one by Lemma~\ref{lem:survivor-volume-transfer},
and the initial cutoff equals one on the preimage by Step~1. Hence the
raw packet density is one there. Phase-volume
preservation gives
\begin{equation*}
 \frac{1}{M_j}\iint g_j^{\rm raw}\dz
 \ge\frac{cR_j^3p_j^3e^{-\omega r_j/2}}
          {R_j^3p_j^3e^{-\omega r_j}}
 =ce^{\omega r_j/2}>1
\end{equation*}
for large \(n_1\). Hence \eqref{eq:nu-packet-output} gives
\(\iint g_j\dz=M_j\) at the fixed point.

On the support of \(g_j\) the distance to a reference path is at most
\(2d_0\), including at boundary labels by continuity. Hence all
retained paths stay in the core with the chosen cell margins.
Their virtual states are uniformly bounded, so their physical
positions stay within \(C\mathsf S_jR_j\) of \(C_j(t)\). The identity
prefix at \(t_j^*\) gives \(|V(t_j^*)-C_j'(t_j^*)|\le Cp_j\).

\emph{Step 3. Paired trajectories up to the stopping time.}
The seed range \eqref{eq:nu-seed-range} gives \(h=o(D_J)\).
Thus the translated datum is in the enlarged trial boxes and
obeys the same mass and phase-space density bounds. Apply
Lemma~\ref{lem:finite-flow-continuity} for its self-consistent
solution on \([0,U_1]\). Both branches have the same initial
beam densities. By Lemma~\ref{lem:nu-crossing} they satisfy
\eqref{eq:beam-focus} with the same path \(Y=C_j^1\) at each
level, so the inactive density estimate of
Lemma~\ref{lem:nu-impulse} holds in both branches.

Initially the only displacement is \(h/R_J\le
C_h\Lambda_J^{-N_J}\varepsilon_J<\varepsilon_J/2\).
Continuity of the flows and prefixes on the compact label support gives
\(a_j(t)\le\varepsilon_j\) through \(\tau_j\), hence
\(|\delta X|\le C\mathsf S_jR_j\varepsilon_j\).
The retained label is within \(2d_0\) of its reference path, so on the reached part of the train both
labels lie in its \(3d_0\)-tube since \(\varepsilon_j<d_0\).
This preserves the same cell for every slope up to stopping.
At a completed endpoint the identity prefix and bounded reference state
give \(|V^\iota(t_j^*)-C_j'(t_j^*)|\le Cp_j\) in both branches.
\end{proof}

\section{Cross-scale transfer and fixed-time separation}
\label{sec:comparison}

Starting from the family of Proposition~\ref{prop:fixed-point-retention},
we translate only the initial density of the last packet. To follow
this perturbation from level \(J\) to level \(1\), we first bound the
change in the beam fields and then identify the leading Coulomb force
on each receiving packet. The transfer estimates determine a
translation for which the first packet's mean velocity difference
has a positive lower bound at \(t_1^*\),
uniformly in the cutoff \(J\).
Testing the two solutions against a single compactly supported
function then proves Proposition~\ref{prop:nu-shooting}.

\subsection{Comparison of the two self-consistent fields}\label{subsec:nu-paired}

Fix \(J\) and let \(h\) satisfy \eqref{eq:nu-seed-range}. Let
\(f_J^1,f_J^2\) be the two solutions in Proposition~\ref{prop:fixed-point-retention}.
In the second datum the last packet is translated by \(hs_Je_3\),
with \(s_j,\varepsilon_j\) as in \eqref{eq:nu-seed-range}.
All other initial profiles agree. In the notation for individual populations,
trajectories, fields, and stopping times, we suppress \(J\) and \(h\).
The two solutions are defined on \([0,U_1]\). Under the label pairing
of that proposition,
\(\delta X,\delta V\) denote the position and velocity differences,
respectively. For each beam \(b\) and each packet \(i\), denote by
\(\delta_b^{\rm beam}(t)\) and \(\delta_i^{\rm packet}(t)\) the
suprema of \(|\delta X(t,z)|\) over the paired labels of the
respective populations.

Write \(B^\iota\) and \(E^\iota\) for the passive center and
total field in branch \(\iota=1,2\). We set \(B=B^1\) and use
the unshifted section centers \(C_j=C_j^1\) for the reference
coordinates in both branches. The beam fields are \(E_j^\iota\);
the packet densities and fields are \(\rho_i^{\iota,\rm packet}\)
and \(E_i^{\iota,\rm packet}\). Set \(\mathcal D=E^2-E^1\),
and denote its contributions from all beams and from packet \(i\)
by \(\mathcal D_{\rm beams}\) and \(\mathcal D_i^{\rm packet}\),
respectively. Define
\(\mathfrak e_n=e^{-\Delta r_n/10}\),
\(S_n=\sup_{0\le t\le U_n}\|\mathcal D(t)\|_\infty\), and
\begin{equation*}
 \widehat U_1=U_1,\qquad \widehat U_n=L_{n-1}\quad(n>1).
\end{equation*}
The comparison interval is \([0,U_1]\) when \(n=1\) and
\([0,\widehat U_n)\) when \(n>1\). On the latter interval,
all packets with index less than \(n\) are still future, and
active beams have index at least \(n\). We use this time ordering
to group the packet contributions in the field estimates.

\begin{lemma}[Comparison of the two fields]\label{lem:nu-paired-response}
Let the paired families be as in Proposition~\ref{prop:fixed-point-retention},
with \(h\) satisfying \eqref{eq:nu-seed-range}. The following estimates
hold independently of the packet stopping times. For the paired
trajectories of every beam of level \(1\le j\le J\),
\begin{equation}\label{eq:nu-pair-bootstrap}
 |\delta X|+T_j|\delta V|\le Q_j\quad(0\le t\le U_j).
\end{equation}
For \(1\le n\le J\),
\begin{equation}\label{eq:nu-response}
 \begin{aligned}
  \sup_t\|\mathcal D(t)\|_\infty
   &\lesssim (R_n^2 Q_n^2/T_n^3)\poly(r_n),\\
  \sup_t\left\|\mathcal D_{\rm beams}(t)
             +\sum_{i<n}\mathcal D_i^{\rm packet}(t)\right\|_\infty
   &=o(\mathcal F_n \mathfrak e_n^2),
 \end{aligned}
\end{equation}
with the suprema taken over \([0,U_1]\) if \(n=1\) and over
\([0,L_{n-1})\) if \(n>1\). The first line controls \(S_n\)
because the disjoint beam windows give \(U_n<L_{n-1}\) for \(n>1\).
The position and velocity differences of the passive centers satisfy
\begin{equation}\label{eq:nu-center-close}
 \sup_{0\le t\le\widehat U_n}
 \bigl(|B^{2}(t)-B^{1}(t)|+|(B^{2})'(t)-(B^{1})'(t)|\bigr)
 \le e^{-(2+2\lambda_*-o(1))r_n}.
\end{equation}
On the interval in \eqref{eq:nu-response}, the sum of the densities
of packets with \(i\ge n\) is at most \((Q_n/T_n)^3\poly(r_n)\)
in each branch, and the sum of the magnitudes of their fields is
bounded by
\begin{equation}\label{eq:nu-tail-field}
 F_n^{\rm tail}=(R_n^2Q_n^2/T_n^3)\poly(r_n).
\end{equation}
All constants and error bounds are uniform in \(J\) and in the
allowed values of \(h\).
\end{lemma}

\begin{proof}
\emph{Step 1. Packet localization in each branch.}
Since \(h=o(D_J)\), apply Lemma~\ref{lem:nu-localization} to both branches on the comparison interval at level \(n\). The future packets
\(i<n\) lie within \(4d_{\rm p}D_i\) of \(B^\iota+c_i\).
For \(i\ge n\) the future bounds and the block bound in
Lemma~\ref{lem:nu-localization} give
\begin{equation*}
 |X-B^\iota|+T_n|V-(B^\iota)'|\le A_n:=CD_n.
\end{equation*}
Indeed \(D_i/T_i\) decreases with \(i\), and every block reached
has index at least \(n\). These packets have total mass \(O(M_n)\).
By volume preservation and the velocity bound above, the sum of their
spatial densities is \(O((D_n/T_n)^3)\).
The mass--density estimate therefore bounds
\(\sum_{i\ge n}|E_i^{\iota,\rm packet}(t,x)|\) pointwise by
\(CM_n^{1/3}(D_n/T_n)^2\le F_n^{\rm tail}\) as in \eqref{eq:nu-tail-field}.

For the weighted comparison, take all beam labels with weight
\(w_{\rm tar}=1\) and the labels of packets \(i<n\) with weight
\(w_{\rm tar}=D_i^2\). Set
\begin{equation*}
 \mathcal Z_n(t)=\sup_{\rm tar}\;\sup_{0\le s\le t}
 w_{\rm tar}\bigl(|\delta X(s)|+T_n|\delta V(s)|\bigr),
\end{equation*}
where only the populations just listed enter the supremum.
Their paired initial states agree, since only packet \(J\ge n\) is
translated. The packet weights account for separation from the sources
of indices \(i\ge n\) in Step~3.

\emph{Step 2. Kernel increments for paired sources and targets.}
Let \(\mu^\iota=\rho^\iota\dd y\) be the two images of the common
source label measure, with masses and density norms at most \(A\).
For paired target points \(x^1,x^2\), set
\(\Delta E=\gamma[(K*\rho^2)(x^2)-(K*\rho^1)(x^1)]\).
If the source displacement is at most \(d\), set
\(q=|x^2-x^1|+d+\xi_n\). Suppose that for some \(0<u\le1\),
\(\mu^1(B(x^1,s))\lesssim Au s^3\) at every radius. Then
\begin{equation*}
 |\Delta E|\lesssim A q(1+|\log\xi_n|)u^{1/3}.
\end{equation*}
Indeed, the labels within \(2q\) of \(x^1\) in branch~1 have
mass \(O(Auq^3)\); the mass--density bound gives \(O(Aqu^{1/3})\)
for their force in either branch. For other labels the paired
kernel increment is \(O(q|x^1-y|^{-3})\). Integration over level sets bounds the far contribution by
\begin{equation*}
 CAq\int_{2q}^\infty\min(1,us^3)s^{-4}\dd s
 \lesssim A q u\bigl[1+\log_+(u^{-1/3}/(2q))\bigr].
\end{equation*}
Since \(q\ge\xi_n\) and \(u|\log u|\lesssim u^{1/3}\), this proves
the claim for every \(q\); \(u=0\) implies zero source mass.
Taking \(u=1\) gives the bounded-density estimate.

For the active beam \(k\ge n\), take \(d=\delta_k^{\rm beam}\) and
write \(\Delta E_k=E_k^2(t,x^2)-E_k^1(t,x^1)\). Set
\begin{equation*}
 \ell_k(x)=Q_k+\theta_k|(x-C_k)\cdot d_k|+|(x-C_k)_\perp|,
 \qquad H_k(x)=Cr_k\sigma_k\bigl(Q_k/\ell_k(x)\bigr)^{2/3}.
\end{equation*}
The aperture and Lemma~\ref{lem:nu-impulse} bound both densities
by \(C\sigma_k\), which also bounds the beam mass by
\eqref{eq:nu-mass}. The ball estimate \eqref{eq:nu-ball} for
branch~1 gives the preceding hypothesis with
\(u=(Q_k/\ell_k(x^1))^2\). Since \(r_n\le r_k\), we obtain
\begin{equation}\label{eq:nu-increment}
 |\Delta E_k|\le qH_k(x^1).
\end{equation}
Pairing the source with itself
and taking \(n=k\) bounds the spatial increment of \(E_k^1\) on
\(I_k\) by \(H_k(x)(|x-x'|+\xi_k)\).
In particular, wherever \(\ell_k(x)\gtrsim D_k\),
\begin{equation*}
 H_k(x)\lesssim r_k\sigma_k(Q_k/D_k)^{2/3}
      \lesssim r_k^{1+3a-20/3}=o(1).
\end{equation*}

By \eqref{eq:beam-focus} and Lemma~\ref{lem:nu-impulse},
the inactive beams have uniformly bounded total mass and spatial
density in both branches. For each future packet \(i<n\), a common
bound on the mass and spatial-density norm in the two branches
is \(A_i^{\rm fut}\le e^{-3\lambda_*r_i}\poly(r_i)\). Dividing by the
weights \(D_i^2\) used to control the packet displacements still
gives a summable sequence:
\begin{equation*}
 \sum_i\frac{A_i^{\rm fut}}{D_i^2}
 \lesssim\sum_i e^{-\lambda_*r_i}\poly(r_i)<\infty .
\end{equation*}
The displacement of a beam source is bounded by \(\mathcal Z_n\)
and that of packet \(i<n\) by \(D_i^{-2}\mathcal Z_n\). A target
displacement times its weight is also at most \(\mathcal Z_n\), and
both weights are at most one.
The preceding summability and the bounded-density kernel estimate
therefore control the weighted field increment from the inactive
beams and packets \(i<n\) by \(Cr_n(\mathcal Z_n+\xi_n)\), uniformly
in \(J\). For a fixed spatial target this gives
\begin{equation}\label{eq:nu-passive-paired}
 \left\|\sum_{k:\,t\notin I_k}(E_k^{2}-E_k^{1})
            +\sum_{i<n}\mathcal D_i^{\rm packet}\right\|_\infty
 \le Cr_n(\mathcal Z_n+\xi_n).
\end{equation}

\emph{Step 3. Integrating the active-beam and fine-packet contributions.}
On \(I_k\), the preceding bound makes \(H_k=o(1)\) uniformly where
\(\ell_k\gtrsim D_k\). A packet target \(i<n\le k\) stays in this region:
by Step~1 and \eqref{eq:nu-center-localization},
\begin{equation*}
 \ell_k(X_i^1)\ge |(X_i^1-C_k)\cdot e_3|
 \ge (1-4d_{\rm p})D_i-CT_k^2D_k\gtrsim D_k.
\end{equation*}
Along a beam target \(b\), the axial coordinate
\(z=(X_b^1-C_k)\cdot d_k\) has speed at least \(cP_b\) on \(I_k\)
by Lemma~\ref{lem:nu-impulse}. Since \(\ell_k\ge\theta_k|z|\),
the time integral estimate of Lemma~\ref{lem:nu-section-force} gives
\begin{equation*}
 \sum_{k\ge n}\int_{I_k}H_k(X_b^1)\dd t
 \lesssim \sum_{k\ge n} r_k\sigma_k
       (Q_k/(\theta_kP_b))^{2/3}|I_k|^{1/3}=o(1).
\end{equation*}
Together with the packet bound and disjointness of the windows this gives
\(\sup_{\rm tar}\int_0^{\widehat U_n}H_{\rm tar}(s)\dd s=o(1)\),
where \(H_{\rm tar}=H_k(X^1)\) on \(I_k\) and is zero between windows.
In \eqref{eq:nu-increment}, \(w_{\rm tar}q\le2\mathcal Z_n+\xi_n\).

For a beam target in branch \(\iota\), its axial coordinate relative
to \(B^\iota\) has speed at least \(cP_b\). The packet group \(i\ge n\)
lies within \(A_n\) of this center. Its field is bounded by
\(F_n^{\rm tail}\) in the axial slab of width \(4A_n\) and by
\(CM_n\) times the inverse square of the axial coordinate outside.
Integration in this coordinate gives impulse at most
\begin{equation*}
 CP_b^{-1}(F_n^{\rm tail} A_n+M_n/A_n)
 \le e^{-(2+3\lambda_*)r_n}\poly(r_n),
\end{equation*}
where \(6+\omega-\lambda_*>2+3\lambda_*\). For \(n>1\),
\(A_n=o(D_{n-1})\), so in each branch a target in packet \(i<n\)
is at distance \(\gtrsim D_i\) from this group. Its weighted force
is therefore at most \(CM_n\), with decay exponent greater than
\(2+3\lambda_*\).

\emph{Step 4. Trajectory bounds.}
Integrate each weighted acceleration difference once for the velocity
and twice for the position. Since \(\widehat U_n\lesssim T_n\),
both terms in \(\mathcal Z_n\) cost at most \(CT_n\) times the
integrated weighted acceleration difference. For each target bound
the integral of \(H_{\rm tar}(s)\mathcal Z_n(s)\) up to \(t\)
by \(\mathcal Z_n(t)\int_0^t H_{\rm tar}(s)\dd s\).
Taking the suprema in the definition of \(\mathcal Z_n\) gives
\begin{equation}\label{eq:nu-response-volterra}
 \mathcal Z_n(t)\le A_n^{\rm err}
 +Cr_nT_n\int_0^t\mathcal Z_n(s)\dd s
 +CT_n\mathcal Z_n(t)\sup_{\rm tar}\int_0^t H_{\rm tar}(s)\dd s .
\end{equation}
Here \(A_n^{\rm err}\le e^{-(2+3\lambda_*)r_n}\poly(r_n)\)
includes the impulses from the packets \(i\ge n\) and the terms
bounded by \(\xi_n\poly(r_n)\). By Step~3 we can absorb the
last term in \eqref{eq:nu-response-volterra}. Gronwall's inequality
and \(T_n\to0\) give
\begin{equation*}
 \sup_t\mathcal Z_n(t)\le 2A_n^{\rm err}\exp(Cr_nT_n^2)
 \le e^{-(2+3\lambda_*-o(1))r_n}.
\end{equation*}

For beam \(b\) take \(n=b\). Since \([0,U_b]\) lies in the
comparison interval, the last bound gives
\(|\delta X|+T_b|\delta V|=o(Q_b)\), proving
\eqref{eq:nu-pair-bootstrap}.

For \(b=B^2-B^1\), work first up to \(|b|=D_n\).
The passive increment at the two centers is \(O(|b|+\xi_n)\)
by \eqref{eq:nu-local-gradient} throughout this
comparison interval. At the common point the field difference is
bounded by \eqref{eq:nu-passive-paired} and \eqref{eq:nu-tail-field}.
The Taylor estimate in Step~1 of Proposition~\ref{prop:fixed-point-retention},
applied to \(b(0)=b'(0)=0\), absorbs the term \(O(T_n^2)\|b''\|\) and gives
\begin{equation*}
 \|b''\|\lesssim r_n(\sup_t\mathcal Z_n+\xi_n)+F_n^{\rm tail}
 \le e^{-(2+2\lambda_*-o(1))r_n}.
\end{equation*}
Integration excludes exit since the bound is \(o(D_n)\), and gives
\eqref{eq:nu-center-close} up to the endpoint by continuity.

\emph{Step 5. The field estimates on the full intervals.}
When beam \(k\) is active, apply \eqref{eq:nu-increment} with
\(n=k\) and keep the target point fixed. The cutoff is \(\xi_k\)
and the source displacement satisfies \(\delta_k^{\rm beam}\le\mathcal Z_k\).
Since \(\sup_xH_k(x)\le Cr_k\sigma_k\), we obtain
\begin{equation*}
 \|E_k^2(t)-E_k^1(t)\|_\infty
 \le Cr_k\sigma_k\bigl(\mathcal Z_k(t)+\xi_k\bigr)
 \le e^{-(2+3\lambda_*-o(1))r_k}.
\end{equation*}
On the interval for level \(n\), an active index satisfies \(k\ge n\).
Adding the inactive contributions in \eqref{eq:nu-passive-paired},
we bound the field difference from all beams and the packets \(i<n\)
by \(e^{-(2+3\lambda_*-o(1))r_n}\), independently of \(J\).
The exponent inequality in Lemma~\ref{lem:parameter-compatibility}
makes this bound \(o(\mathcal F_n\mathfrak e_n^2)\), which proves the
second line of \eqref{eq:nu-response}. Adding the contribution from packets
\(i\ge n\), whose field in each branch is bounded by
\(F_n^{\rm tail}\), gives the first line.
\end{proof}

\subsection{Transfer between adjacent packets}\label{subsec:nu-transfer}

We localize the packets relative to the passive center \(B\).
As in \eqref{eq:nu-packet-stop}, \(\delta Z_j\) is the displacement
in the common virtual coordinates, \(a_j(t)\) is its running
amplitude, and \(\tau_j\) is the stopping time of packet \(j\).
When \(\tau_j=t_j^*\), we set
\begin{equation*}
 a_j=a_j(t_j^*),\qquad
 \mu_j=\frac{1}{M_jp_j}\int g_j(z)\delta V(t_j^*,z)\dd z.
\end{equation*}
The prefix is the identity at \(t_j^*\), which gives \(|\mu_j|\lesssim a_j\).
We use the endpoint quantities \(a_j\) and \(\mu_j\) only if
packet \(j\) completes its train, and use \(a_j(t)\) up to the
stopping time. The field bounds of Lemma~\ref{lem:nu-paired-response}
hold on their stated intervals for all packet stopping times.
We use the following summable coefficients in the transfer estimates:
\begin{equation}\label{eq:nu-rate}
 \kappa_j=T_j^2,
 \qquad \sum_{j\ge1}\kappa_j=o(1).
\end{equation}
Indeed, \(T_{j+1}=e^{-H}T_j\), so the sum is exactly
\(T_1^2/(1-e^{-2H})\), which tends to zero as \(n_1\to\infty\).

For \(j<J\), let \(k=j+1\) be the adjacent source level. When
the adjacent packet completes its train (\(\tau_k=t_k^*\)), its mean
endpoint velocity difference produces the following dipole force
during the subsequent drift. The matrix and \(\mu_k\) are expressed
in the fixed physical coordinates, whose vertical axis is \(e_3\):
\begin{equation*}
 \mathcal P_j(s)=
 -\frac{\gamma\mathcal F_j}{4\pi T_j}
       (s-t_k^*)_+\operatorname{diag}(1,1,-2)\mu_k .
\end{equation*}
At level \(J\), put \(\mathcal P_J=0\) and \(a_{J+1}=0\).

\begin{lemma}[Dipole approximation of the transferred force]\label{lem:postcycle-dipole}
Let the two solutions be as in Lemma~\ref{lem:nu-paired-response}.
For \(j<J\), the finer packets in both branches are localized by
\begin{equation}\label{eq:nu-source-localization}
 |X_i^\iota(s,z)-B(s)-c_i|\le C\kappa_jD_j
 \qquad(i>j,\quad 0\le s\le U_j,\quad z\in\supp g_i).
\end{equation}
Fix \(1\le j\le J\). If \(j<J\), assume \(\tau_{j+1}=t_{j+1}^*\)
and \(a_{j+1}\le\varepsilon_{j+1}\). For each label of packet \(j\),
the paired trajectories remain within \(C\kappa_jD_j\) of \(B+c_j\)
for \(0\le s\le\tau_j\). When evaluated along the trajectory in
branch \(2\), the difference of the fields from all other populations
satisfies
\begin{equation}\label{eq:nu-dipole}
 (\mathcal D-\mathcal D_j^{\rm packet})(s,X_j^{2}(s,z))
   =\mathcal P_j(s)+O\bigl(\mathcal F_j(\kappa_j a_{j+1}+\mathfrak e_j^2)\bigr)
       \qquad (0\le s\le\tau_j).
\end{equation}
\end{lemma}

\begin{proof}
\emph{Step 1. Separation of the finer packets from the target.}
For \(j<J\) and \(k=j+1\), Step~1 of Lemma~\ref{lem:nu-paired-response} at level
\(k\) gives \(|X_i^\iota-B^\iota|+T_j|V_i^\iota-(B^\iota)'|\lesssim
D_k\) up to \(L_j\) for every \(i>j\), since \(T_j/T_k=e^H\).
Using this entry value in Step~3 of Lemma~\ref{lem:nu-localization}
bounds the same quantity on \(I_j\) by
\begin{equation*}
 C(D_k+T_j^2P_j^3Q_j+\xi_j)=o(T_j^2D_j)
\end{equation*}
because \(P_j^3Q_j/D_j\lesssim r_j^{3a-10}\).
As \(|c_i|\lesssim D_k\) and \eqref{eq:nu-center-close} gives
\(|B^2-B|=o(T_j^2D_j)\), this proves \eqref{eq:nu-source-localization}.

By \eqref{eq:nu-packet-preparation}, \eqref{eq:nu-center-localization}
and Proposition~\ref{prop:fixed-point-retention},
\begin{equation*}
 \begin{aligned}
 |X_j^1-B-c_j|&\lesssim T_j^2D_j+R_j+T_jp_j+\mathsf S_jR_j,\\
 |X_j^2-B-c_j|&\le |X_j^1-B-c_j|+C\mathsf S_jR_j\varepsilon_j
                 \lesssim\kappa_jD_j,
 \qquad t\le\tau_j.
 \end{aligned}
\end{equation*}
The same bound holds in branch \(1\). Since \(|c_j-c_i|\ge D_j\)
for \(i>j\), \eqref{eq:nu-source-localization} separates every
such source from the targets by at least \(cD_j\).

\emph{Step 2. Motion of the adjacent source packet.}
Suppose \(j<J\) and \(k=j+1\). Before its endpoint \(t_k^*\), the
stopping bound gives, uniformly in the paired labels,
\begin{equation*}
 |\delta X|\lesssim\mathsf S_kR_k a_k
      \lesssim T_j p_k\kappa_j a_k .
\end{equation*}
Indeed \(T_k=e^{-H}T_j\), so \eqref{eq:ref-time-margin} gives
\(\mathsf S_k/(\Omega_kT_j)=o(T_j^2)\).

Put \(\tau=t_k^*\). Throughout \([\tau,U_j]\), both positions of
packet \(k\) lie within \(C_0D_j\) of \(B\) by
\eqref{eq:nu-source-localization}. The passive-field increment in
branch \(1\) is therefore bounded by \(C(|\delta X|+\xi_j)\) by
\eqref{eq:nu-local-gradient}. Only beams \(k\) and \(j\) can be
active during this drift. On \([\tau,U_k]\) both positions have axial
height \(O(D_j)=o(e^{-3r_k/4})\) relative to \(C_k\), since
\(r_k=(1+\delta)r_j\) and \(\lambda_*>3(1+\delta)/4\).
Thus \eqref{eq:nu-tilt} gives a beam-\(k\) increment bounded by
\(Ce^{-r_k/5}(|\delta X|+\xi_k)\). On \(I_j\) the source
packet is separated vertically from \(C_j\) by at least \(D_j/2\),
by \eqref{eq:nu-source-localization} and \eqref{eq:nu-center-localization}.
Hence \(\ell_j(X_k^1)\gtrsim D_j\), and the spatial increment bound
following \eqref{eq:nu-increment} applies to \(E_j^1\).

Adding the field difference at the common point \(X_k^2\) gives
\(|\delta X''|\lesssim|\delta X|+S_j+\xi_j\).
By \eqref{eq:nu-response},
\(T_j(S_j+\xi_j)/p_k=o(\mathfrak e_j^2)\), since
\(1+2\lambda_*-\delta>\delta/5\) and \(\xi_j=e^{-12r_j}\).
At \(\tau\) the prefix is the identity, so the endpoint position and
velocity differences are \(O(R_k a_k)\) and \(O(p_k a_k)\).
The Taylor estimate in Step~1 of
Proposition~\ref{prop:fixed-point-retention}, with \(W=\delta X\),
\(P=0\), and \(d\lesssim T_j\), yields
\(\|\delta X''\|\lesssim T_jp_k a_k+S_j+\xi_j\), since
\(\Omega_kT_j\to\infty\). The integral remainder has size at most
\(\tfrac12(s-\tau)^2\|\delta X''\|\). Thus, for \(\tau\le s\le U_j\),
\begin{equation}\label{eq:nu-drift}
 \delta X(s)=\delta X(\tau)+(s-\tau)\delta V(\tau)
       +O\bigl((s-\tau)p_k(T_j^2a_k+\mathfrak e_j^2)\bigr).
\end{equation}

\emph{Step 3. Expansion about the separation of the centers.}
Combining the pre-endpoint bound in Step~2 with \eqref{eq:nu-drift}
gives, uniformly for \(0\le s\le U_j\),
\begin{equation*}
 \delta X_k(s,z)=(s-\tau)_+\delta V_k(\tau,z)
          +O\bigl(T_jp_k(\kappa_j a_k+\mathfrak e_j^2)\bigr).
\end{equation*}
Here \(|\delta X_k(\tau)|\lesssim R_ka_k\) and
\((\Omega_kT_j)^{-1}+T_j^2\lesssim\kappa_j\).
In particular \(|\delta X_k(s,z)|\lesssim T_jp_k(a_k+\mathfrak e_j^2)\).
For \(x=X_j^2(s,z')\), \(s\le\tau_j\), Step~1 puts the whole segment
between the two kernel arguments in \(D_je_3+B(0,C\kappa_jD_j)\).
There \(D_j^3\nabla K=(4\pi)^{-1}\operatorname{diag}(1,1,-2)
+O(\kappa_j)\). The mean-value formula thus gives
\begin{equation*}
 \mathcal D_k^{\rm packet}(s,x)
 =-\frac{\gamma(s-\tau)_+}{4\pi D_j^3}\operatorname{diag}(1,1,-2)
       \int g_k(z)\delta V_k(\tau,z)\dd z
   +O\bigl(\mathcal F_j(\kappa_j a_k+\mathfrak e_j^2)\bigr),
\end{equation*}
since \(M_kT_jp_k/D_j^3=\mathcal F_j\). The integral is
\(M_kp_k\mu_k\), giving \(\mathcal P_j(s)\) for the entire interval.

\emph{Step 4. Remainder from the other populations.}
On \([0,\tau_j]\), all beams, together with the packets with indices \(<j\),
contribute a combined field difference \(o(\mathcal F_j \mathfrak e_j^2)\)
by \eqref{eq:nu-response}. For packets \(i\ge j+2\), bounding the
fields absolutely in the two branches gives
\(CM_{j+2}/D_j^2=o(\mathcal F_j \mathfrak e_j^2)\). After division by
\(\mathcal F_j\), the decay exponent is
\((6+\omega)(1+\delta)\delta-\delta-(1-\lambda_*)>\delta/5\)
for the chosen parameters, by \eqref{eq:ref-exponent-margins}.
At level \(J\) the same target localization applies. The finer
packet terms are absent, and \eqref{eq:nu-response} controls the
contribution of all sources other than packet \(J\). Hence
\eqref{eq:nu-dipole} holds with \(\mathcal P_J=0\).
\end{proof}

\begin{lemma}[Position and velocity at cycle entry]\label{lem:nu-transfer-input}
Let the two solutions be as in Lemma~\ref{lem:nu-paired-response}.
For \(1\le j<J\), set \(k=j+1\) and assume that
\(\tau_k=t_k^*\) and \(a_k\le\varepsilon_k\).
For \(0\le t\le\min\{T_j,\tau_j\}\), we have
\begin{equation*}
 a_j(t)\lesssim w_j a_k+\Lambda_j^{-N_j}\mathfrak e_j.
\end{equation*}
If \(\tau_j\ge T_j\), the entry differences satisfy
\begin{align}
 \frac{\delta X(T_j)}{R_j}
 &=-\frac{\gamma \beta_j w_j}{4\pi}\operatorname{diag}(1,1,-2)\mu_k
          +O\bigl(\kappa_j w_j a_k+\Lambda_j^{-N_j}\mathfrak e_j\bigr),\notag\\
 \frac{|\delta V(T_j)|}{p_j}
 &\lesssim(\Omega_jT_j)^{-1}w_j a_k+\Lambda_j^{-N_j}\mathfrak e_j,
 \label{eq:nu-input}
\end{align}
where
\begin{equation*}
 \beta_j=\frac{1}{T_j^3}\int_{t_k^*}^{T_j}(T_j-s)(s-t_k^*)\dd s
 =\frac16\left(1-\frac{t_k^*}{T_j}\right)^3
 \ge\frac16\bigl(1-(1+\eta/2)e^{-H}\bigr)^3>0.
\end{equation*}
The same formula defines \(\beta_j\) for every \(j\ge1\), with
\(k=j+1\); at \(j=J\), it uses the reference time \(t_{J+1}^*\).
At level \(J\), for \(0\le t\le\min\{T_J,\tau_J\}\),
\begin{equation*}
 a_J(t)\lesssim h/R_J+\Lambda_J^{-N_J}\mathfrak e_J.
\end{equation*}
If \(\tau_J\ge T_J\), then
\begin{equation*}
 \delta Z_J(T_J)=(s_Jh/R_J)e_{x,1}
          +O\bigl(\kappa_J h/R_J+\Lambda_J^{-N_J}\mathfrak e_J\bigr).
\end{equation*}
\end{lemma}

The vectors in \eqref{eq:nu-input} are written in physical
coordinates. We use the frame \((e_3,d_j,-l_j)\) to apply the cycle
matrix. The position displacement supplies the leading input to
that matrix, and the leading bound for the normalized velocity has
the additional factor \((\Omega_jT_j)^{-1}\).

\begin{proof}
\emph{Step 1. Self-field difference at a common position.}
On \([0,U_j]\), apply Lemma~\ref{lem:nu-paired-response} at level
\(j\) to bound the spatial density of packet \(j\) by
\((Q_j/T_j)^3\poly(r_j)\) in each branch. The packet mass bound and
the paired kernel decomposition at scale \(\xi_j\) then give, for
every \(x\) and \(0\le s\le U_j\),
\begin{equation}\label{eq:nu-self}
 |\mathcal D_j^{\rm packet}(s,x)|
 \lesssim (Q_j/T_j)^3\poly(r_j)\bigl(\delta_j^{\rm packet}(s)+\xi_j\bigr).
\end{equation}
The factor \(1+|\log\xi_j|\) is included in \(\poly(r_j)\).
The coefficient multiplying the packet displacement is exponentially
small. The term from the kernel cutoff is \(o(\mathcal F_j \mathfrak e_j^2)\).

\emph{Step 2. Integrating the transmitted force up to entry.}
For \(s\le\min(T_j,\tau_j)\), the target localization in
Lemma~\ref{lem:postcycle-dipole} allows us to apply
\eqref{eq:nu-local-gradient} to the passive-field increment in
branch \(1\). If a finer beam \(i>j\) is active, packet \(j\) is
future and \(\ell_i(X_j^1)\gtrsim D_j\ge D_i\) by Step~3 of
Lemma~\ref{lem:nu-paired-response}. The spatial increment bound
following \eqref{eq:nu-increment} applies with \(\xi_i\le\xi_j\).
On \(I_j\) before entry, \eqref{eq:nu-packet-preparation} and the
stopping bound put both targets within \(o(D_j)\) of \(C_j\), so
\eqref{eq:nu-tilt} bounds the beam-\(j\) increment by
\(Ce^{-r_j/5}(|\delta X|+\xi_j)\). The entire common-field
increment is therefore \(O(|\delta X|+\xi_j)\).
Put \(u=\delta X(0)\). The initial velocity difference vanishes.
By \eqref{eq:nu-dipole}, \eqref{eq:nu-self}, and the preceding
increment bound, on any stopped pre-entry interval we have
\begin{equation*}
 \|\delta X''-\mathcal P_j\|
 \lesssim \|\delta X\|+
           \mathcal F_j(\kappa_j a_{j+1}+\mathfrak e_j^2),
 \qquad \|\mathcal P_j\|\lesssim\mathcal F_j a_{j+1},
\end{equation*}
where \(\xi_j=o(\mathcal F_j \mathfrak e_j^2)\). Applying the Taylor estimate in
Step~1 of Proposition~\ref{prop:fixed-point-retention} from time zero
and using \(T_j^2\lesssim\kappa_j\), we get
\begin{equation*}
 \|\delta X''-\mathcal P_j\|
 \lesssim |u|+\mathcal F_j(\kappa_j a_{j+1}+\mathfrak e_j^2).
\end{equation*}
After integration, the errors in position divided by \(R_j\) and in
velocity multiplied by \(T_j/R_j\) are both bounded by
\begin{equation*}
 C T_j^2|u|/R_j+C w_j(\kappa_j a_{j+1}+\mathfrak e_j^2).
\end{equation*}
Here \(w_j\mathfrak e_j^2\lesssim\Lambda_j^{-N_j}\mathfrak e_j\) by
\eqref{eq:ref-parameter-bounds}, and \(R_j/(T_jp_j)=(\Omega_jT_j)^{-1}\).
For \(j<J\), \(u=0\). The two integrals of \(\mathcal P_j\) have
weighted size \(O(w_j a_k)\) in these same norms, and
\(R_j^{-1}\int_0^{T_j}(T_j-s)\mathcal P_j(s)\dd s\) equals the
leading term in \eqref{eq:nu-input}. This gives the position,
velocity, and pre-entry bounds since the prefix is the identity.
For \(j=J\), \(\mathcal P_J=0\), and the initial displacement in
normalized coordinates is \((s_Jh/R_J)e_{x,1}\).
The preceding error bound gives both terminal estimates.
\end{proof}

\subsection{Amplification and the choice of the initial displacement}
\label{subsec:nu-amplification}

Let \(\Pi_j^{\rm u}\) be the spectral projection onto the unstable
line of the exact cycle matrix. We use the coordinate vectors of
Subsection~\ref{subsec:reference-trajectories} to define the projection
coefficient, the gain, and the signed mean velocity difference:
\begin{equation}\label{eq:nu-linear-gain}
 q_j=e_{v,1}\cdot \Pi_j^{\rm u}e_{x,1},\qquad
 G_j=\frac{2\beta_jq_j}{4\pi}\Lambda_j^{N_j}w_j,\qquad
 \nu_j=s_j e_3\cdot\mu_j .
\end{equation}
The signed normalized mean velocity difference \(\nu_j\) is
defined when \(\tau_j=t_j^*\).
By Lemma~\ref{lem:single-reference-cycle}, the unstable projection
on the amplification block is
\((A-\Lambda_j^{-1}I)/(\Lambda_j-\Lambda_j^{-1})\), where \(A\)
is the restriction of \(\mathcal A_j\) to that block. Hence
\begin{equation*}
 q_j\longrightarrow\frac{B_0-1}{2\sqrt{B_0^2-1}}>0 .
\end{equation*}
The cycle count from \eqref{eq:nu-gain}, together with the bounds
on \(\beta_j\), gives \(cG\le G_j\le CG\). The coefficients \(q_j\)
and \(G_j\) depend only on the reference cycles and the level parameters.

\begin{proposition}[Amplification through a cycle train]
\label{prop:nu-transfer-gain}
Let the two solutions be as in Proposition~\ref{prop:fixed-point-retention},
with \(h\) satisfying \eqref{eq:nu-seed-range}. For \(j<J\), set
\(k=j+1\) and assume \(\tau_k=t_k^*\) and \(a_k\le\varepsilon_k\).
The displacement amplitude of the receiving packet satisfies
\begin{equation}\label{eq:nu-amplitude-upper}
 a_j(t)\le CG|\nu_k|+C\kappa_jG a_k+C\mathfrak e_j
 \qquad(0\le t\le\tau_j).
\end{equation}
If the receiving packet completes its train, so that \(\tau_j=t_j^*\),
then the signed endpoint means satisfy
\begin{equation}\label{eq:nu-mean-transfer}
 |\nu_j-G_j\nu_k|\le C\kappa_jG a_k+C\mathfrak e_j.
\end{equation}
At level \(J\), define \(\widehat h_J=\Lambda_J^{N_J}h/R_J\). The
corresponding estimates for the translated packet are
\begin{equation}\label{eq:nu-terminal-transfer}
 \begin{aligned}
 a_J(t)&\le C\widehat h_J+C\mathfrak e_J
       &&(0\le t\le\tau_J),\\
 |\nu_J-q_J\widehat h_J|&\le C\kappa_J\widehat h_J+C\mathfrak e_J
       &&(\tau_J=t_J^*).
 \end{aligned}
\end{equation}
All constants are uniform in \(j,J\) and the allowed displacement
\(h\). In addition, the constants multiplying \(G|\nu_k|\) in
\eqref{eq:nu-amplitude-upper} and \(\widehat h_J\) in the first
line of \eqref{eq:nu-terminal-transfer} are independent of \(G\).
Take \(n_1\) sufficiently large after fixing \(G\) and \(C_h\).
\end{proposition}

\begin{proof}
\emph{Step 1. Comparison with one homogeneous orbit.}
Write \(L=\Lambda_j^{N_j}\) and put
\(A_*=G a_{j+1}\) for \(j<J\), \(A_*=\widehat h_J\) for \(j=J\).
Let \(d_*\) be the label-independent leading position term in
Lemma~\ref{lem:nu-transfer-input}, written in level coordinates and
with zero velocity component. In particular \(d_*=(s_Jh/R_J)e_{x,1}\)
at the last level. Since \(Lw_j\sim G\), \(L^{-1}\lesssim\kappa_j\),
and \((\Omega_jT_j)^{-1}\lesssim\kappa_j\), that lemma gives
\(a_j(t)\lesssim L^{-1}(A_*+\mathfrak e_j)\) before entry.
If \(\tau_j\ge T_j\), use the normalized time \(s=\Omega_j(t-T_j)\) and write
\(d(s,z)=\delta Z_j(T_j+s/\Omega_j,z)\) for
\(0\le s\le\Omega_j(\tau_j-T_j)\). With \(\|\cdot\|\) denoting the
supremum over packet labels, we have
\begin{equation*}
 L|d_*|\lesssim A_*,\qquad
 L\|d(0)-d_*\|\lesssim\kappa_jA_*+\mathfrak e_j .
\end{equation*}

Up to stopping the affine offsets cancel because the two labels of
each pair use the same cell at every slope
(Proposition~\ref{prop:fixed-point-retention}). Subtracting the homogeneous
linear term from the paired acceleration difference leaves
\begin{equation*}
 \mathcal E_j(t,X^2)-\mathcal E_j(t,X^1)
 +\mathcal D_j^{\rm packet}(t,X^2)
 +(\mathcal D-\mathcal D_j^{\rm packet})(t,X^2).
\end{equation*}
By \eqref{eq:nu-ref}, \eqref{eq:nu-self} and \eqref{eq:nu-dipole},
its magnitude is bounded by
\begin{equation*}
 C\mathsf S_jR_j\|d(s)\|+F,\qquad
 F=C\mathcal F_j(a_{j+1}+\mathfrak e_j^2).
\end{equation*}
Here the packet displacement is at most \(C\mathsf S_jR_j\|d(s)\|\),
the self-field coefficient \((Q_j/T_j)^3\poly(r_j)\) is bounded,
\(\xi_j\lesssim\mathcal F_j \mathfrak e_j^2\), and \(a_{J+1}=0\).
By \eqref{eq:cycle-train-stability} and \(\|U(s,0)\|\lesssim L\),
\begin{equation*}
 \|d(s)-U(s,0)d_*\|
 \lesssim L\bigl(\|d(0)-d_*\|+N_j\mathfrak b_j\|d(0)\|
                                   +\mathfrak c_j F/R_j\bigr)
 \lesssim\kappa_jA_*+\mathfrak e_j.
\end{equation*}
Indeed, \eqref{eq:ref-time-margin} bounds \(N_j\mathfrak b_j\) and
\(\mathfrak c_j/T_j^2\) by \(O(\kappa_j)\). Since \(Lw_j\lesssim G\)
and \(G\mathfrak e_j\le1\) for large \(n_1\), the amplified force error satisfies
\begin{equation*}
 \frac{L\mathfrak c_jF}{R_j}
 \lesssim \frac{\mathfrak c_j}{T_j^2}(Lw_j)(a_{j+1}+\mathfrak e_j^2)
 \lesssim \kappa_j A_*+\mathfrak e_j .
\end{equation*}
At \(j=J\) the term containing \(a_{J+1}\) vanishes.

\emph{Step 2. Unstable projection.}
The complementary powers of \(\mathcal A_j\) and all partial
propagators are uniformly bounded, so the complementary part of the orbit
of \(d_*\) has norm bounded by \(C|d_*|\lesssim\kappa_jA_*\).
Set \(m=s_jL e_{v,1}\cdot\Pi_j^{\rm u}d_*\).
On the unstable line the velocity component controls the norm uniformly:
\(\Pi_j^{\rm u}e_{x,1}\) spans the line, is bounded, and has velocity
component \(q_j\gtrsim1\). Thus the unstable orbit is bounded by
\(C|m|\) throughout the stopped train, and its signed velocity component
at the full endpoint is exactly \(m\). For \(j<J\), use the identity
\(e_3\cdot\operatorname{diag}(1,1,-2)\mu_{j+1}=-2e_3\cdot\mu_{j+1}\)
in physical coordinates and \(s_j\gamma s_{j+1}=1\). For \(j=J\), use
the explicit \(d_*\). The entry formulas give
\begin{equation*}
 m=G_j\nu_{j+1}\quad(j<J),\qquad m=q_J\widehat h_J\quad(j=J).
\end{equation*}
Before entry \(L^{-1}A_*\lesssim\kappa_j A_*\); together with the orbit
bound this gives the asserted amplitudes.
At a completed endpoint the prefix is the identity; averaging the
uniform error \(O(\kappa_jA_*+\mathfrak e_j)\) against \(g_j/M_j\)
gives the two endpoint estimates. The coefficient of \(|m|\) depends
only on the reference blocks.
\end{proof}

We choose the last-packet translation by prescribing the signed
endpoint velocity that the leading transfer law would give at the
first packet. The remainder estimates will keep all intermediate
displacements below their stopping thresholds.

\begin{lemma}[Choice of the initial displacement]\label{lem:explicit-seed}
For each cutoff \(J\), one can choose \(h_J\) in the range
\eqref{eq:nu-seed-range}, using only the reference cycles and the
level parameters, so that
\begin{equation*}
 \tau_j=t_j^*,\qquad a_j(t_j^*)<\varepsilon_j/4
 \qquad(1\le j\le J).
\end{equation*}
Moreover,
\begin{equation}\label{eq:nu-first}
 \frac{1}{M_1p_1}\int g_1(z)e_3\cdot\delta V(t_1^*,z)\dd z
 \ge c\varepsilon_1,
\end{equation}
where \(c>0\) is independent of \(J\).
\end{lemma}

\begin{proof}
\emph{Step 1. The target sequence and normalized estimates.}
Use the uniform lower bound \(cG\) to choose \(G\) so that
\(\inf_jG_j>1+\delta\) for sufficiently large \(n_1\). Keep
\(C_h>0\) fixed and let \(q_*>0\) be a uniform lower bound for \(q_j\).
For \(s_*>0\) to be chosen below, set
\begin{equation}\label{eq:nu-explicit-seed}
 \bar\nu_j=\frac{s_*\varepsilon_1}{\prod_{i<j}G_i},
 \qquad h_J=\frac{R_J\Lambda_J^{-N_J}}{q_J}\bar\nu_J .
\end{equation}
Since \(G_i>1+\delta\), we have \(\bar\nu_j\le s_*\varepsilon_j\);
thus \(s_*\le C_hq_*\) ensures \eqref{eq:nu-seed-range}.
Also \(G_i\le CG\) and \(r_j/r_1=(1+\delta)^{j-1}\). For fixed \(G,s_*\),
\begin{equation*}
 \frac{\mathfrak e_j}{\bar\nu_j}
 \le s_*^{-1}r_1(CG)^{j-1}e^{-\delta r_j/10}
 \le C_{s_*}r_j^{C_G}e^{-\delta r_j/10}\le\kappa_j
\end{equation*}
uniformly in \(j\) for large \(n_1\), since \(\kappa_j=r_j^{-2\mathfrak h}\).

\emph{Step 2. Completion of the trains.}
Write \(A_j=a_j(\tau_j)/\bar\nu_j\) and, only at completed endpoints,
\(u_j=\nu_j/\bar\nu_j\). With \(u_{J+1}=A_{J+1}=1\), the three
bounds in Proposition~\ref{prop:nu-transfer-gain} give
\begin{equation*}
 A_j\le C|u_{j+1}|+C\kappa_j(A_{j+1}+1),\qquad
 |u_j-u_{j+1}|\le C\kappa_j(A_{j+1}+1).
\end{equation*}
The first holds once all finer trains have completed below threshold,
the second once level \(j\) also completes. Here
\(G_j\bar\nu_{j+1}=\bar\nu_j\) for \(j<J\) and
\(q_J\widehat h_J=\bar\nu_J\).

Fix \(C_*=4\max(C,1)\), decrease \(s_*\) so that \(C_*s_*<1/4\),
and choose \(n_1\) with \(C(C_*+1)\sum_j\kappa_j<1/4\) by
\eqref{eq:nu-rate}. Descend from \(J\). If the finer trains have
completed with \(A_i\le C_*\), summing their endpoint increment bounds gives
\(|u_{j+1}-1|<1/4\). The first bound then gives
\(A_j\le 5C/4+1/4<C_*\). Thus \(a_j(\tau_j)<\varepsilon_j/4\),
so continuity excludes stopping before \(t_j^*\) and the second
bound applies. This proves the induction. Summing down to level one
gives \(u_1>3/4\); since \(s_1=1\) and \(\bar\nu_1=s_*\varepsilon_1\),
we obtain \eqref{eq:nu-first}.
\end{proof}

\subsection{Proof of Proposition~\ref{prop:nu-shooting}}\label{subsec:nu-separation}

\begin{proof}
\emph{Step 1. Finite families and uniform bounds.}
For each \(J\ge2\), use Proposition~\ref{prop:fixed-point-retention}
to choose the unshifted family and Lemma~\ref{lem:explicit-seed}
to select the translation \(h_J\) used for the paired datum. Set \(h=h_J\). Denote the initial beam and packet densities of
the unshifted family by \(f_{j,0}^{\rm beam}\) and \(g_j\),
respectively. The paired initial data are
\begin{equation*}
\begin{aligned}
 \mathring{f}_J^{1}(x,v)
   &=\sum_{j=1}^{J} f_{j,0}^{\rm beam}(x,v)
     +\sum_{j=1}^{J}g_j(x,v),\\
 \mathring{f}_J^{2}(x,v)
   &=\sum_{j=1}^{J} f_{j,0}^{\rm beam}(x,v)
     +\sum_{j=1}^{J-1}g_j(x,v)
     +g_J(x-h_Js_Je_3,v).
\end{aligned}
\end{equation*}
By Proposition~\ref{prop:fixed-point-retention}, the unshifted
densities satisfy the constraints of Subsection~\ref{subsec:nu-scales}.
By \eqref{eq:nu-seed-range}, \(h_J=o(D_J)\), so for large \(n_1\)
the last packet is translated by at most \(d_{\rm p}D_J\) in the
initial datum.
By Lemma~\ref{lem:finite-flow-continuity}, both families evolve
globally by volume-preserving flows, conserve \(\Hc_\gamma\), and satisfy
the asserted uniform velocity increment bound. The solutions are narrowly continuous
and retain the phase-space density bounds of their initial data.
For fixed \(J\), their spatial densities are bounded on \([0,U_1]\).
Both branches satisfy \eqref{eq:beam-focus}. At time zero all beams
are inactive, so Lemma~\ref{lem:nu-impulse} bounds the initial spatial density
uniformly in \(J\). On every fixed interval \([\tau,U_1]\) with
\(0<\tau<U_1\), \eqref{eq:nu-impulse} gives a bound independent
of \(J\). Finally, \eqref{eq:finite-beam-mass} follows from
\eqref{eq:nu-mass} and \eqref{eq:nu-beam-mass-lower}.

\emph{Step 2. Vanishing initial difference.}
The last packet accounts for the entire difference at time zero.
Spatial translation leaves the weight \(1+|v|^k\) invariant. Using
the mass \(M_J\) of \(g_J\) and its velocity support
\(\{|v|\le d_{\rm p}D_J/T_J\}\),
\begin{equation*}
 \|\mathring{f}_J^{2}-\mathring{f}_J^{1}\|_{L^1_k}
 \le2\|g_J\|_{L^1_k}
 \le2M_J\bigl(1+(d_{\rm p}D_J/T_J)^k\bigr)
 \longrightarrow0
\end{equation*}
for every fixed \(k\ge2\), as required in
\eqref{eq:nu-initial-difference}.

\emph{Step 3. A test supported near the first packet.}
The passive center \(B\) starts from rest at zero and has bounded
acceleration. For each inactive beam, Lemma~\ref{lem:nu-impulse}
gives distance \(\gtrsim T_iP_i\) from \(B\).
All packet fields are bounded in sum by \eqref{eq:nu-tail-field}
at \(n=1\). Hence by \eqref{eq:nu-mass},
\begin{equation*}
 \|B''\|_{L^\infty(0,U_1)}
 \lesssim F_1^{\rm tail}+\sum_i m_{J,i}^{\rm tr}/(T_iP_i)^2
 \lesssim Q_1^2\poly(r_1)=o(D_1).
\end{equation*}
Thus \(\sup_{t\le U_1}|B(t)|=o(D_1)\). At \(t_1^*\),
Lemmas~\ref{lem:postcycle-dipole} and~\ref{lem:explicit-seed}
place both copies of packet \(i\) within \(O(\kappa_1D_1)+o(D_1)\)
of \(c_i\). Since \(|c_i-c_1|\ge D_1\) for \(i>1\), choose smooth
cutoffs \(\chi_x,\chi_v\) equal to one on \(B(c_1,D_1/4)\) and
\(B(0,1)\), supported in \(B(c_1,D_1/2)\) and \(B(0,2)\),
respectively. Slow packets have \(|V|<1\) and beams have \(|V|>2\) by
Lemma~\ref{lem:nu-impulse}. Hence
\(\phi(x,v)=\chi_x(x)\chi_v(v)\,e_3\cdot v\) tests only the first
packet. Pulling back by the two flows gives
\begin{equation}\label{eq:nu-split}
 \iint \phi(f_J^2-f_J^1)(t_1^*)\dz
 =\int g_1(z)\,e_3\cdot\delta V(t_1^*,z)\dd z .
\end{equation}
By \eqref{eq:nu-first} this is at least \(cM_1p_1\varepsilon_1\),
proving \eqref{eq:nu-fixed-test} with a test and a positive gap
independent of \(J\).
\end{proof}

\medskip

\noindent\textbf{Acknowledgement.}
Feimin Huang is partially supported by the National Key
R\&D Program of China (Grant No.~2021YFA1000800), and the National Natural Science Foundation
of China (Grant No.~12288201). Jingpeng Wu is supported by the National Natural Science
Foundation of China (Grant No.~12501282). Hang Xiong is supported by the National Natural Science Foundation of China (Grant No.~12601438).

\medskip
\noindent\textbf{AI Disclosure.}
The mathematical ideas and arguments presented in this paper were developed
through discussions between the authors and ChatGPT (including GPT-5.6 and GPT-6), with the authors
taking the leading role in directing the research and critically evaluating
the arguments. ChatGPT provided auxiliary assistance with mathematical
calculations, manuscript drafting, and literature searches. The authors
take full responsibility for the validity of the mathematical results,
the accuracy of the references, and the final version of the manuscript.

\end{document}